\pdfoutput=1
\documentclass[a4paper,leqno,12pt]{amsart}
\usepackage[utf8]{inputenc}

\usepackage[top=25mm, bottom=25mm, left=20mm, right=20mm]{geometry}

\usepackage{amsmath, amstext, amssymb, enumitem, mathtools}

\usepackage{graphicx, array, float}

\usepackage{hyperref}
\hypersetup{
    pdftitle   = {Dry or wet? A model study of the effect of a water film on a skipping stone},
    pdfauthor  = {Dawid Hanrahan, Marcin Waryszak},
    colorlinks = true,
    urlcolor   = blue,
    linkcolor  = blue,
    citecolor  = red
}

\newcommand{\dint}{\,\mathrm{d}}

\DeclarePairedDelimiter{\abs}{\lvert}{\rvert}

\newcommand{\um}{\,\mu\mathrm{m}}                 %
\newcommand{\bv}{\mathbf{v}}
\newcommand{\bn}{\mathbf{n}}
\newcommand{\bL}{\mathbf{L}}
\newcommand{\bF}{\mathbf{F}}
\newcommand{\Nbar}{\overline{N}}
\newcommand{\We}{\mathrm{We}}
\newcommand{\Rey}{\mathrm{Re}}
\newcommand{\us}{\,\mu\mathrm{s}}                 %
\newcolumntype{L}[1]{>{\raggedright\arraybackslash}p{#1}}

\numberwithin{equation}{section}

\theoremstyle{plain}

\newtheorem{proposition}[equation]{Proposition}

\theoremstyle{definition}

\newtheorem{remark}[equation]{Remark}

\begin{document}

\title[Dry or wet skipping stone]{Dry or wet? A model study of the effect\\ of a water film on a skipping stone}

\author[Dawid Hanrahan]{Dawid Hanrahan$^{*}$}
\author[Marcin Waryszak]{Marcin Waryszak}

\thanks{$^{*}$Corresponding author: Dawid Hanrahan, Faculty of Pure and Applied
Mathematics, Wroc{\l}aw University of Science and Technology, Wybrze\.ze
Wyspia\'nskiego~27, 50-370 Wroc{\l}aw, Poland; e-mail:
\texttt{dawid.hanrahan@pwr.edu.pl}; ORCID:
\href{https://orcid.org/0009-0000-0534-0408}{0009-0000-0534-0408}.}
\thanks{Marcin Waryszak, Independent Researcher, 00-061 Warsaw, Poland; ORCID:
\href{https://orcid.org/0009-0001-1860-9514}{0009-0001-1860-9514}.}
\thanks{All authors have accepted responsibility for the entire content of this
manuscript and approved its submission.}


\begin{abstract}
We ask whether a stone that is wet when it leaves the hand skips on water
better or worse than an identical dry one. We found no published study that
addresses it directly, so we combine a literature review,
order-of-magnitude estimates and Monte Carlo simulations of a simplified model
of a spinning disc striking water. In the idealised description,
spin thins a continuous film during the flight to at most about $18\,\mu\mathrm{m}$, or
$0.2\%$ of the stone's mass; the collision is inertial; and a dry stone
is wetted within its first few collisions. With a fixed attitude, a wet stone
gains $0.010\pm0.001$ skips out of $11$ at equal launch speed and loses $0.009$
at equal momentum. When the spin axis may precess, wetting often changes the number of
skips in individual throws, but increases and decreases largely cancel. In the
original runs, the $90\%$ confidence interval for the mean wet--dry difference
lay within a margin of $\pm0.1$ skips in all six
configurations tested for equivalence. An independent implementation confirmed
this in eleven of twelve comparisons, and a confirmatory run planned in
advance confirmed it for the twelfth, with a small difference from zero ($-0.026\pm0.010$). The sign of the difference depends on the model variant
and the comparison convention. The model underestimates the number
of skips and has not been validated quantitatively, so for a real stone the
equivalence remains a hypothesis. Moisture is more
likely to matter through friction between the fingers and the stone.

\end{abstract}

\maketitle

\section{Introduction}
\label{sec:introduction}

Imagine standing on the shore of a lake, looking for the perfect skipping
stone. Should you pick a dry one from the shore or a wet one from the water?
Whether a dry or a wet stone skips better sounds like a question with a quick
answer. We did not find one. Natural stones from the two places may differ in
more than wetness, for instance in what they have soaked up or in what has
settled on them. We isolate one difference: water on the surface of a stone
whose other properties are held fixed.

The physics of the bounce itself is well understood. Bocquet
\cite{Bocquet2003} modelled the collision of a flat stone with water as motion
under a lift force proportional to the immersed area, and Clanet, Hersen and
Bocquet \cite{Clanet2004} measured, with a catapult and a fast camera, the
``magic angle'' of about $20^\circ$ at which a spinning disc bounces most
easily. Wettability is known to matter in a neighbouring problem, the vertical
entry of a sphere into water \cite{Worthington1908}, \cite{Duez2007}, and the friction
of a wet fingertip has been measured in several settings
\cite{Tomlinson2010}, \cite{Andre2011}, \cite{Yamaguchi2022}. None of the works that we
found, however, treats the wetness of a skipping stone as a variable.

In this paper we study the question with the means that are available without
a laboratory: a review of the literature, order-of-magnitude estimates of the
mechanisms by which a water film could act, a simplified mathematical model of
the collision of a spinning disc with water, and Monte Carlo simulations of
that model. We stress from the outset that every number reported in
Sections~\ref{sec:wetting} and~\ref{sec:numerics} is a result of a simplified
model and not of a measurement. The model reproduces the qualitative findings
of the catapult experiments, but it underestimates the number of skips by
about a factor of two and has not been validated quantitatively.

Our findings can be summarised as follows.
\begin{enumerate}[label=(\alph*)]
    \item \emph{Little water arrives.} On a smooth, flat, spinning surface a
    continuous film thins during the flight. For the baseline throw
    ($0.27$~s of flight at $15$~Hz) its thickness at impact is bounded by
    $17.7\um$ whatever the thickness at launch, which corresponds to
    $0.2\%$ of the mass of the stone. Films that are thinner at launch stay
    below this value, and roughness or the rim of the stone may change it.
    \item \emph{The collision is inertial.} The Weber number is of order
    $10^5$, and capillary forces are weaker than hydrodynamic ones by more
    than three orders of magnitude.
    \item \emph{A dry stone gets wet too.} It is wetted within its first few
    collisions, so the difference in surface state disappears quickly.
    \item \emph{With a fixed attitude the effect is a hundredth of a skip.}
    A stone of $6$~cm $\times$ $1$~cm thrown at $15$~m/s skips $11$ times;
    the wet stone gains $0.010\pm0.001$ skips and $36$~mm of range at the same
    launch speed, and loses $0.009$ skips at the same momentum.
    \item \emph{With a precessing axis, individual throws are sensitive to
    small perturbations, while the mean changes very little.} Depending on the
    model parameters and the distance measure, trajectories diverge by an
    estimated factor of $2.4$ to $4.6$ per skip. Wetting often changes the
    outcome of an individual throw, as do the small changes in speed that we
    tested. In all six configurations tested for equivalence, the mean numbers
    of skips for wet and dry stones were equivalent within a margin of
    $\pm0.1$ skips in the original runs. An independent implementation
    confirmed this in eleven comparisons of twelve, and a confirmatory run
    planned in advance settled the twelfth (Section~\ref{sec:reproduction}):
    it gave $-0.026\pm0.010$, a difference that is distinguishable from zero and lies within the margin.
    \item \emph{The throw matters far more.} In the model, an error of
    $1^\circ$ in the tilt of the stone costs $0.43$ skips, and the scatter of
    a hand throw is about $2$ skips. Moisture may matter mainly through the
    friction between the fingers and the stone, of which we know no
    measurement for stones.
\end{enumerate}
We do not force a conclusion where the available knowledge does not support
one. The sign of the effect is not determined: it depends on the variant of
the model, on the unknown position of the centre of pressure and on what one
agrees to call ``the same throw''. For a real stone the equivalence of the two
surface states is a hypothesis that is well motivated by the balance of mass
and forces, but it is not confirmed by any measurement.

Throughout the paper, a number of the form $a\pm b$ reported for a simulation
denotes an estimate together with one standard error.

The paper is organised as follows. Section~\ref{sec:problem} states the
problem and fixes the notation. Section~\ref{sec:literature} reviews the
literature. Section~\ref{sec:mechanisms} estimates the orders of magnitude of
the mechanisms through which a water film could act.
Section~\ref{sec:model} introduces the mathematical model,
Section~\ref{sec:wetting} discusses how quickly the dry stone gets wet and
whether a small difference can be amplified, and Section~\ref{sec:numerics}
contains the numerical results. Section~\ref{sec:human} deals with a throw
made by a person, and Section~\ref{sec:experiment} proposes an experiment.
Section~\ref{sec:limitations} lists the limitations of the study, and
Section~\ref{sec:conclusions} gives the conclusions.
Appendix~\ref{app:rayleigh} derives the friction impulse on a wall that
carries a layer of fluid moving with it.

Where the paper refers to an earlier version of this text, it means the
unpublished drafts that preceded the statistical and numerical audit of
Section~\ref{sec:reproduction}; we keep these remarks because they record
what the audit changed.

\section{Statement of the problem}
\label{sec:problem}

We compare two identical disc-shaped stones: a dry one, and one covered at the
moment of release with a water film of thickness $h_0$ between $1$ and
$500\um$. At the moment of first contact with the water both have the same
speed, the same angular velocity, the same tilt and the same trajectory angle.
The question is whether the wetness of the surface alone changes the course of
the throw; other differences between natural stones found on the shore and in
the water are outside its scope. The notation used throughout the paper is
collected in Table~\ref{tab:notation}.

\begin{table}[ht]
    \centering
    \caption{Notation and the baseline throw.}
    \label{tab:notation}
    \renewcommand{\arraystretch}{1.25}
    \begin{tabular}{lcc}
        Quantity & Symbol & Baseline value \\
        \hline
        Radius and thickness of the disc & $R$, $e$ & $3$ cm, $1$ cm \\
        Density and mass of the stone & $\rho_s$, $m$ & $2600$ kg/m$^3$, $73.5$ g \\
        Speed at first contact & $V$ & $15$ m/s \\
        Spin frequency & $f=\omega/2\pi$ & $15$ Hz \\
        Tilt of the disc relative to the water surface & $\theta$ & $20^\circ$ \\
        Trajectory angle relative to the water surface (downwards) & $\beta$ & $10^\circ$ \\
        Thickness of the water film at launch and at impact & $h_0$, $h$ & $1$--$500\um$ \\
        Density of fresh water at $20^\circ$C (see text) & $\rho_w$ & $998.2$ kg/m$^3$ \\
        Kinematic viscosity of water & $\nu$ & $10^{-6}$ m$^2$/s \\
        Dynamic viscosity of water & $\mu_w$ & $10^{-3}$ Pa\,s \\
        Surface tension of water & $\gamma$ & $0.0728$ N/m
    \end{tabular}
\end{table}

\paragraph{Water.} Throughout, the water, on the stone and in the lake, is
fresh water at $20^\circ$C. The original code sets the density
$\rho_w=998.2$~kg/m$^3$, the kinematic viscosity
$\nu=1.004\times10^{-6}$~m$^2$/s, the dynamic viscosity
$\mu_w=1.002\times10^{-3}$~Pa\,s, and the surface tension
$\gamma=0.0728$~N/m. The density enters every hydrodynamic force and the mass
of the film, and the kinematic viscosity enters the thinning of the film
(Proposition~\ref{prop:film}); the dynamic viscosity and the surface tension
enter only the dimensionless numbers and the estimates of
Section~\ref{sec:mechanisms}, which were computed with the values of the original
code. The independent implementation (Section~\ref{sec:reproduction}) uses the
rounded values $\rho_w=1000$~kg/m$^3$ and $\nu=1.0\times10^{-6}$~m$^2$/s, and
the text quotes $\nu=10^{-6}$~m$^2$/s. The two densities differ by $0.18\%$,
and the bound $h_\infty$ is $17.72\um$ with one viscosity and $17.68\um$ with
the other; the film thicknesses and the film masses printed in this paper are the same, to the digits shown, for either choice
(Section~\ref{subsec:differences}). We did not consider sea water, which is
denser by a few percent.

The main criterion is the number of skips $N$, understood as the number of
complete exits of the stone from the water. Auxiliary criteria are the range,
the probability of the first bounce, and the loss of speed and energy in
consecutive collisions.

We separate two questions that are easily confused. The first is purely
hydrodynamic: what happens when identically thrown stones differ only in
wetness. The second concerns the thrower: can a wet stone be thrown as well as
a dry one. Sections~\ref{sec:mechanisms}--\ref{sec:numerics} answer the first
question and Section~\ref{sec:human} the second.

Three facts organise the whole analysis. A trajectory angle of $10^\circ$ at
$15$~m/s corresponds to a horizontal release from a height of about $35$~cm
and to a flight lasting $0.27$~s. During that time the spin of the stone
throws water off, so a thick film does not arrive at the water surface whole.
Finally, the dry stone gets wet at the first contact, so the difference
between the stones exists in full only once.

\section{Related work}
\label{sec:literature}

We found no study that directly compares a wet and a dry stone in stone
skipping. A search of the OpenAlex index for ``stone skipping'' and ``skipping
stones'' ($113$ works) and web searches returned neither an experiment nor a
model in which the wetness of the surface is a variable. The closest results
concern spheres falling vertically into water and the friction of wet skin.
Both authors have read in full all the works cited here.
While the study was prepared, the AI tool that carried out the literature
search had direct access to the full text of only three of them; what it saw
of the others is described in Section~\ref{sec:limitations} and in the
Acknowledgments.

\subsection{Physics of the bounce}

The bounce is an inertial phenomenon: the lift grows as $\rho_w V^2$ times the
immersed area, and surface tension plays no role in it. Bocquet
\cite{Bocquet2003} described the collision as motion in a force field
proportional to the immersed area, with lift and friction coefficients of
order one. In his model the number of skips is $V^2/(2g\tilde\mu\ell)$, where
$\tilde\mu$ is a dimensionless friction parameter of the model and
$\ell\propto\sqrt m$ is the distance travelled in the water, and the stability
of the tilt requires a spin much larger than $\sqrt{g/R}$. The paper mentions
neither wetting nor the state of the surface of the stone.

Catapult experiments confirmed this picture and added the ``magic angle''.
Clanet, Hersen and Bocquet \cite{Clanet2004} showed that the minimal speed
needed for a bounce and the collision time are smallest at a tilt of about
$20^\circ$, that no bounce is possible for a trajectory angle above
$45^\circ$, and that the collision time scales as
$\sqrt{\rho_s/\rho_w}\,\sqrt{eR}/V$. Their analysis was carried out in the
limit of large spin, in which the tilt of the disc does not change during the
collision. A full account of the experiments and of the dissipation model is
given by Rosellini et al.\ \cite{Rosellini2005}.

A popular account by the same researchers gives numbers that are useful for
calibration. According to Bocquet and Clanet \cite{BocquetClanet2006}, an
aluminium disc of mass $15$~g at $3.5$~m/s spent $32$~ms in the water, a
catapult throw at $10$~m/s gave $20$ skips, the number of skips grew roughly
in proportion to the speed, and stability required at least one turn of the
disc during the collision. The Guinness record is $88$ skips (Kurt Steiner,
2013) \cite{Guinness}.

More recent work extends the model to attitude, shape and mass. A
smoothed-particle simulation reproduced the magic angle
\cite{Nagahiro2005}. A model with the gyroscopic and Magnus effects,
together with measurements of the attitude of the disc, was presented by Tang
et al.\ \cite{Tang2021}; according to the abstract, spin stabilises the
angle of attack, and above about $18$ revolutions per second it is the
gyroscopic effect that curves the trajectory. Bounces of non-spinning discs
were studied by Tsai et al.\ \cite{Tsai2022}, and the role of shape and mass by Palmer and Smith
\cite{Palmer2023}; skimming impacts and rebounds on shallow liquid layers
were modelled by Hicks and Smith \cite{HicksSmith2010}. An overview for a broad audience is given by
Truscott, Belden and Hurd \cite{TruscottPT2014}. As far as their abstracts
show, in none of these works is the wetting state of the disc a variable.

\subsection{Wettability in water entry}

For spheres, the state of the surface decides whether an air cavity forms
behind the body, and this has been known for more than a hundred years.
Worthington described how a polished, dry sphere enters water almost without a
splash, whereas the same sphere taken out of the water and dropped again
without being wiped produces an entirely different, ``rough'' splash with a
cavity (\cite[Chapters~VII--IX]{Worthington1908}; originally
\cite{WorthingtonCole1900}). His explanation was that the thin sheet of
liquid running up from under the sphere adheres to a clean, dry surface, but
detaches from a surface that is dusty, rough, or covered with a thicker,
easily sheared layer of liquid.

The modern description ties the phenomenon to the motion of the contact line.
Duez et al.\ \cite{Duez2007} showed that a cavity forms above a threshold
impact speed: for wettable surfaces the threshold is about
$0.1\,\gamma/\mu_w$, which for water is about $7$~m/s, almost independently of
the contact angle $\theta_0$, while for hydrophobic surfaces it decreases as
$(\pi-\theta_0)^3$ and vanishes for superhydrophobic ones. Here $\gamma$ is
the surface tension and $\mu_w$ the dynamic viscosity of water. The threshold
did not depend on the diameter of the sphere ($7$--$25$~mm). The spheres were
cleaned and dried before each run, so the case of a pre-wetted surface was not
examined. Reviews of this field are given by Truscott, Epps and Belden
\cite{TruscottARFM2014} and, for the early stage of impact, by Korobkin
and Pukhnachov \cite{Korobkin1988}.

A second channel through which wettability acts is the detachment of a jet
from a rounded edge. Duez et al.\ \cite{Duez2010} measured that the more
wettable the edge, the more strongly the jet adheres to it, and that the
deviation of the ejection angle scales as the square root of
$(1+\cos\theta_0)/\We$ times a geometric factor that depends on the radius of
the edge and the thickness of the jet; the measurements concerned a steady jet
with a speed of $1$--$5$~m/s. For a stone this means that the water flowing
around its rounded rim may pull it slightly towards the water, the more
strongly the better the surface is wetted.

\subsection{Air cushion and thin films}

Just before contact, a thin layer of air can be trapped between a body and
the water. For a drop that approaches a solid wall, the theory of air
cushioning balances the viscous pressure in the thin layer of air against the
inertia of the liquid and gives the thickness scale
$R\,(\mu_a/(\rho_w V R))^{2/3}$ of the layer \cite{HicksPurvis2010}. Here
$\mu_a$ is the dynamic viscosity of air, $V$ is the speed of approach, and
$R$ is the radius of the drop or, for a drop that is not spherical, the radius
of curvature at its lowest point; the scale assumes incompressible air and
neglects surface tension. Mandre, Mani and Brenner \cite{Mandre2009} showed
theoretically that, when intermolecular forces are left out, a fast drop does
not touch the wall but spreads on a very thin film of air. Experiments with a
blunt, locally spherical body that enters water agree with the theory and
confirm the radius that it predicts for the trapped pocket of air
\cite{Hicks2012}. The same theory finds that no bubble is trapped when the
impact is oblique, with sufficient horizontal motion \cite{HicksPurvis2010}.

The shape of the body matters. Under a flat disc that strikes the water
parallel to its surface, the trapped layer is far thicker, of the order of
$100\um$ for a disc of radius $4$~cm. It is shaped mainly by the inertia of
the air and not by its viscosity; it is thickest under the centre, and the first contact
is made at the edge \cite{Jain2021}. In experiments with cones, air was
trapped when the face made an angle of $1^\circ$ with the water surface and
was not trapped at $2^\circ$. For a cone, the inertia of the air acts on the
scale of the whole body, whereas its viscosity matters only near the tip, on
the scale of the local radius of curvature, which is much smaller than the
radius of the cone \cite{Jain2022}. All these results concern drops, spheres,
cones and horizontal discs. None of them treats a flat disc that meets the
water tilted and with a large horizontal velocity, as a skipping stone does.

A liquid film on a spinning disc thins according to the classical
spin-coating result of Emslie, Bonner and Peck \cite{Emslie1958}, which we
derive independently in Section~\ref{sec:model}.

\subsection{Friction of wet skin}

Moisture changes the friction of fingers non-monotonically, and this is the
best documented element of the whole problem. Tomlinson et al.\
\cite{Tomlinson2010} measured that a small amount of water increases the
friction of a finger up to several times (on PVC the friction force rose from
$3$ to $9$~N), and that beyond a critical amount of water, when a continuous
film forms, the friction decreases. Andr\'e et al.\ \cite{Andre2011} showed
that dry skin is closer to slipping: a disturbance of the tangential force of
about $10\%$ is enough to break the contact, against about $40\%$ for
well-hydrated skin. For a fingertip on the leather of a baseball, Yamaguchi,
Nasu and Masani \cite{Yamaguchi2022} obtained friction coefficients of
$0.65$--$1.03$ without grip-enhancing agents, a positive correlation with skin
hydration ($r=0.83$) and a scatter between subjects of about $23\%$. Broader
background is given in the reviews by Adams, Briscoe and Johnson
\cite{Adams2007} and by Derler and Gerhardt \cite{Derler2011}.

\section{Physical mechanisms}
\label{sec:mechanisms}

None of the mechanisms through which wetness can act on the collision itself
exceeds a few thousandths of the momentum or of the force, and most are
smaller by further orders of magnitude. The numbers below refer to the
baseline stone and to the first, strongest collision: in the model of
Section~\ref{sec:model} it lasts $14$~ms, immerses $48\%$ of the lower face,
produces a mean normal force of $25$~N ($35$ weights of the stone) and takes
$1.95$~J of the $8.27$~J of kinetic energy.

\subsection{How much water arrives at the surface}

A thick film does not survive the flight. At $15$~Hz the centrifugal
acceleration at the rim is $27g$, a film on a flat surface thins, and its
thickness is bounded from above by
\[
    h_\infty(t)=\sqrt{\frac{3\nu}{4\omega^2 t}},
\]
independently of the initial thickness (Proposition~\ref{prop:film}); here
$\nu$ is the kinematic viscosity of water. After $0.27$~s of flight this gives
$17.7\um$. A film of $1\um$ arrives untouched, a film of $10\um$ thins to
$8.7\um$, and everything above $100\um$ ends between $17.4$ and $17.7\um$. The range
$1$--$500\um$ of the problem therefore collapses to $1$--$18\um$ on a smooth
stone.

A film of $500\um$ is in any case unrealistic already at release. It would
weigh $3.8$~g, that is $5\%$ of the mass of the stone, and gravitational
drainage from a vertical wall leaves about $80\um$ after one second. Only a
rough or porous stone can hold more water, which we discuss separately.

The value $17.7\um$ is a result of an idealised model and not a universal
physical bound. The formula assumes a smooth, flat surface, a continuous and
uniform film, and steady rotation. A natural stone holds water in its
roughness, and a thin film may break up into drops. On the rim the centrifugal
force acts perpendicularly to the surface and not along it, so the formula
does not hold there, and assuming the same thickness on the rim is a
simplification. For scale: if the rim kept $100\um$ instead of $17.7\um$, its
water would amount to $0.26\%$ of the mass of the stone instead of $0.05\%$.

\subsection{Table of mechanisms}

Table~\ref{tab:mechanisms} lists the mechanisms together with their relative
scale and the direction in which they act for the wet stone.

\begin{table}[ht]
    \centering
    \caption{Mechanisms through which a water film can act on the collision.
    The film thickness at impact is $h=17.7\um$ unless stated otherwise.}
    \label{tab:mechanisms}
    \renewcommand{\arraystretch}{1.25}
    \small
    \begin{tabular}{L{0.27\textwidth}L{0.27\textwidth}L{0.17\textwidth}L{0.17\textwidth}}
        Mechanism & Relative scale & Direction for the wet stone & Significance \\
        \hline
        Additional mass of the film (top, bottom, rim)
            & $\delta m/m=1.8\cdot10^{-3}$
            & more momentum and energy at the same speed
            & main effect, order $10^{-3}$ \\
        Momentum needed by the dry stone to accelerate its own film
            & $1.1\cdot10^{-3}$ of the momentum of the stone, spread over the first few collisions
            & in favour of the wet stone
            & main effect, order $10^{-3}$ \\
        Moment of inertia and loss of spin when water is thrown off
            & $\delta I/I=2.3\cdot10^{-3}$; spin loss $0.85\%$ for $h_0=100\um$
            & depends on the convention
            & $10^{-3}$--$10^{-2}$ of the spin \\
        Adhesion of the jet to the rounded edge (scaling of \cite{Duez2010})
            & $4$--$7\cdot10^{-3}$ of the normal force, at the first contact only
            & against the wet stone
            & a few thousandths, uncertain \\
        Contact line and cavity at entry
            & no quantitative model for a disc
            & unknown
            & limited by the geometry, see below \\
        Viscous friction in the boundary layer
            & friction impulse $3.2$~Pa\,s against a film momentum of $0.27$~Pa\,s per unit area
            & in favour of the wet stone, included in the second row
            & $8\%$ of a friction that is small anyway \\
        Capillary forces on the perimeter
            & $5\cdot10^{-4}$ of the mean hydrodynamic force
            & negligible
            & $10^{-4}$ \\
        Surface energy of wetting and coalescence
            & $7\cdot10^{-5}$ of the kinetic energy, $3\cdot10^{-4}$ of the loss in the first collision
            & negligible
            & $10^{-4}$ \\
        Air between the stone and the water
            & no quantitative estimate for a tilted disc
            & unknown
            & neglected in the model; not shown to be negligible, see below \\
        Imbalance caused by drops
            & a drop of $0.05$~g on the rim shifts the centre of mass by $20\um$
            & negligible
            & tilt of the axis $5\cdot10^{-4}$~rad
    \end{tabular}
\end{table}

\subsection{What the dimensionless numbers rule out}

The collision of the stone with the water is purely inertial. On the scale of
the stone, $\Rey=9\cdot10^5$, $\We=1.9\cdot10^5$, the Froude number is $20$,
the Bond number is $480$ and the Ohnesorge number is $5\cdot10^{-4}$, so
viscosity, surface tension and gravity are corrections during the collision
itself. The only number of order one is the capillary number
$\mathrm{Ca}=\mu_w V/\gamma=0.21$, which governs the motion of the contact
line, and it is this number that indicates where wetness could matter at all.

\subsection{Contact line, cavity, and why a disc is not a sphere}

For spheres the state of the surface decides whether a cavity forms, but for a
disc with an edge this mechanism is largely switched off. The threshold of
Duez et al.\ for wettable surfaces, $0.1\,\gamma/\mu_w=7.3$~m/s, lies right
next to the normal component of the velocity in the first collision
($7.5$~m/s), so a sphere under these conditions would be exactly at the
boundary, and Worthington's wet sphere would give a different splash from a
dry one. A disc differs in that the separation of the flow is forced by the
geometry: the water separates at the trailing edge irrespective of
wettability, and the upper face of the stone stays inside the cavity.
Wettability can therefore change only details in the thin jet near the wetting
front and at the rounded rim.

The latter contribution can be estimated from the scaling in Eq.~(1) of
\cite{Duez2010},
\[
    \delta\psi_0=\mathcal F\,\sqrt{\frac{1+\cos\theta_0}{\We}},
\]
where $\delta\psi_0$ is the deflection of the jet, $\We$ is the Weber number
built on the thickness $e_0$ of the jet, and $\mathcal F$ is a geometric
factor that depends on the radius $r_i$ of the edge and on $e_0$. With a jet thickness of $1$~mm and an edge radius of
$2$~mm (both assumed), the Weber number of the jet is $3100$, and the
additional deflection of the jet on a perfectly wetted surface relative to dry
rock with a contact angle of $60^\circ$ is $0.4$--$0.8^\circ$, depending on an
unknown constant of order one. This corresponds to a force of
$0.10$--$0.18$~N directed towards the water, that is $4$--$7\cdot10^{-3}$ of
the mean normal force. The effect acts against the wet stone and disappears
after the first wetting.

The magnitude of this estimate depends on the assumed jet thickness and edge
radius, and on the geometric factor, whose form is given in \cite{Duez2010}
for a jet that is thin compared with the edge radius, whereas here the ratio
of the two is $0.5$. The measurements of \cite{Duez2010} concern a
steady flow around an edge, whereas here we have an unsteady collision lasting
$14$~ms, so transferring the scaling is an extrapolation.

Worthington's observation and the result of Duez et al.\ point, moreover, in
opposite directions: a thick layer on a sphere makes separation easier, while
good wettability of an edge makes it harder. The sign of the total correction
to the force at the first contact cannot be established today from the
literature. In the computations we therefore treat it as a free parameter
$\varepsilon$ of unknown sign.

\subsection{Air between the stone and the water}

The model contains no air between the stone and the water: contact begins
when the disc reaches the undisturbed surface, for the wet stone and for the
dry one alike. We have no estimate of the thickness or of the lifetime of a
layer of air under the stone. The scale quoted in
Section~\ref{sec:literature} holds for a curved body and contains the radius
of curvature at the point of contact, so it cannot be used with the radius of
a flat disc; and the measurements for horizontal discs and for cones were made
in normal impact and do not carry over to a disc that is tilted and moves
mainly horizontally.

The physical reason for leaving the air out is geometric. The stone meets the
water at a tilt of $20^\circ$, so its lowest point, on the trailing edge,
touches first, and the gap between the face and the water opens at that angle
away from the line of contact. The air displaced as the contact advances can
leave through the open side of this wedge. It is not enclosed, as it is under
a face that arrives parallel to the surface. The argument agrees in direction
with two results for other shapes: no bubble is trapped under a drop in
oblique impact with sufficiently large horizontal motion
\cite{HicksPurvis2010}, and in the experiments of Jain et al.\
\cite{Jain2022}, made with cones in normal impact at $1$~m/s, air was
trapped under a cone whose face made $1^\circ$ with the water surface and
not under one whose face made $2^\circ$. Neither result concerns a tilted
disc, and the second is an observation under those conditions, not a general
threshold angle. We take the geometric argument as a justification of the
approximation, not as a proof.

In particular, we have not shown quantitatively that the differences
between a wet and a dry stone that are due to the air are negligible. The dry
stone meets the water with a solid surface, possibly rough, and the wet one
with a liquid film, so the last stage of the approach, in which a thin layer
of air is squeezed out and broken, may differ between them. Within the model
such a difference could enter only through the parameter $\varepsilon$ of
unknown sign, which stands for what the model does not resolve at the first
contact of a dry surface with the water.

\subsection{Gyroscopic stability}

Spin is the least well described part of the problem, and at the same time the
one on which the water film acts most indirectly. Bocquet's criterion (a spin
much larger than $\sqrt{g/R}$, here $2.9$~Hz) is satisfied with a margin. The
criterion of Bocquet and Clanet, at least one turn during the collision, would
require $72$~Hz at the first collision, and the baseline stone makes
$0.21$ of a turn. If the force acts at the centroid of the immersed segment of
the disc, the precession angle in the first collision of the model is
$5.4$~rad, which means that the model stone tumbles immediately. Real stones
spinning a dozen or so times per second do bounce. Within the model this
requires a force that acts much closer to the centre of mass than the
centroid. This is an inference from the model and not an observation: the
same fact could mean that the force law overestimates the torque in another
way, for instance because the pressure is not uniform over the wetted area,
because the impulse of a real collision is smaller, or because a torque is
missing. Bocquet's estimate \cite{Bocquet2003} does place the force at the
centroid of the immersed area, but it takes the mean vertical force during a
collision to be of the order of the weight; in the first collision of our
baseline throw the mean vertical force is about thirty times the weight
($0.32$~N\,s delivered in $14$~ms), which is why his criterion is met with a
margin while the model stone with $\chi=1$ tumbles. We are not aware of a
measurement of the centre of pressure, or of the hydrodynamic torque, on a
skipping stone; we could not check whether \cite{Rosellini2005} and
\cite{Tang2021}, which we know from their abstracts only, contain one.
We return to this in Sections~\ref{sec:numerics}
and~\ref{sec:limitations}.

For the question of wetness only the difference in angular momentum counts.
The film increases the moment of inertia by $0.23\%$, and the water thrown off
a film of $100\um$ takes away $0.85\%$ of the angular momentum. Both numbers
are small compared with the scatter of spin in a hand throw.

\subsection{Rough and porous stones}

The only scenario in which water changes anything by more than a fraction of a
per cent is soaking. A rock with a porosity of $10\%$ is heavier by $3.8\%$
after full saturation, and by $7.7\%$ at $20\%$ porosity. A short dip does not
achieve this, but a stone taken from the bottom of a lake may already be
saturated. This is an effect of mass, not of the surface.

\section{Mathematical model}
\label{sec:model}

The model is a version of the description of Bocquet and Clanet
\cite{Bocquet2003}, \cite{Clanet2004} with one change: the normal force depends on the
instantaneous angle of attack, which produces an inelastic bounce in the
vertical direction without additional parameters. The stone is a rigid disc of
radius $R$, thickness $e$ and mass $m$, with unit normal $\bn$ pointing
upwards; the water surface is the plane $z=0$, and $\bv$ denotes the velocity
of the centre of mass.

\subsection{Motion in the air}

Between collisions the stone is subject to its weight and to the aerodynamic
force of a flat plate, namely a normal component proportional to the angle of
attack and a small edge drag:
\begin{equation*}
    m\,\dot{\bv}
    = -mg\,\hat{\mathbf z}
      - \tfrac12\,\rho_a\,\pi R^2\,\abs{\bv}\,
        \bigl[\,C_{Na}\,(\bv\cdot\bn)\,\bn + C_{D0}\,\bv\,\bigr],
\end{equation*}
where $\rho_a$ is the density of air. We take $C_{Na}=1.8$ (the lift slope of
a circular plate of small aspect ratio) and $C_{D0}=0.15$. The aerodynamics is
identical for both stones, but it is not negligible: switching it off changes
the baseline result from $11$ to $12$ skips.

\subsection{Hydrodynamic force}

The immersed part of the lower face is a circular segment of height $s$,
measured along the disc from its lowest point. With $z$ the height of the
centre of the disc above the water surface,
\begin{equation}
    \label{eq:area}
    s = R - \frac{z}{\sin\theta},
    \qquad
    A(s) = R^2\biggl[\arccos\Bigl(1-\frac{s}{R}\Bigr)
           - \Bigl(1-\frac{s}{R}\Bigr)\sqrt{1-\Bigl(1-\frac{s}{R}\Bigr)^{2}}\,\biggr].
\end{equation}
A normal force and a small tangential force act on the immersed area:
\begin{equation*}
    \bF_n = \tfrac12\,\rho_w\,C_n\,A(s)\,\abs{\bv}\,u\;\bn,
    \qquad
    \bF_t = -\tfrac12\,\rho_w\,C_f\,A(s)\,\abs{\bv_t}\,\bv_t,
\end{equation*}
where $u=\max\{0,\,-\bv\cdot\bn\}=\abs{\bv}\sin\alpha$, $\alpha$ is the angle
of attack and $\bv_t$ is the component of the velocity tangent to the disc. At
a fixed tilt, $\alpha=\theta+\beta$ with $\beta$ the instantaneous trajectory
angle. The form $F\propto\rho_w V^2A$ comes from the works of Bocquet and
Clanet; the factor $\sin\alpha$ is our choice, based on the quasi-steady
theory of planing. The simplifications are justified as follows: $\We$ and
$\Rey$ are of order $10^5$--$10^6$, so we neglect surface tension, and
viscosity apart from $C_f$; the Froude number is $20$, so we neglect
hydrostatic buoyancy; the pile-up of water in front of the stone (the Wagner
factor) and the added-mass forces are absorbed in the coefficient $C_n=1$. The
value $C_f=0.01$ is an upper estimate of the friction; a laminar boundary
layer would give $0.002$.

\subsection{Momentum, impulse and energy in one collision}

At a fixed tilt the horizontal component of the normal force is rigidly tied
to the vertical one, so the cost of a bounce follows from the geometry. With
$\tau$ the duration of the collision and the superscripts ``in'' and ``out''
denoting the entry into and the exit from the water,
\begin{equation*}
    J_z=\int F_z\dint t = m\,\bigl(v_z^{\rm out}-v_z^{\rm in}\bigr)+mg\tau,
    \qquad
    \Delta v_x = -\tan\theta\,\frac{J_z}{m} - \frac{1}{m}\int F_{t,x}\dint t,
\end{equation*}
\begin{equation*}
    \Delta E \simeq -\,m\,V\tan\theta\,
    \bigl(\abs{v_z^{\rm in}}+v_z^{\rm out}+g\tau\bigr).
\end{equation*}
Every metre per second of reversed vertical velocity costs
$\tan\theta=0.36$~m/s of horizontal velocity. This is why low bounces are
cheap, and why the throw ends not for lack of energy but when the vertical
velocity dies out and the stone passes into sliding.

\subsection{Shallow immersion and conditions for a bounce}

For shallow immersion the area of the circular segment grows as $s^{3/2}$ and
has zero derivative at the moment of first contact, so the restoring force is
not linear in the depth. Let $\zeta=s\sin\theta$ denote the depth of the
lowest point of the disc. Then
\begin{equation}
    \label{eq:shallow}
    A(s)=\frac{4\sqrt{2R}}{3}\,s^{3/2}
         +O\biggl(\frac{s^{5/2}}{\sqrt R}\biggr),
    \qquad
    m\,\ddot\zeta \simeq mg-K\,\zeta^{3/2},
    \qquad
    K=\frac{2\sqrt2}{3}\,
      \frac{C_n\,\rho_w\,V^{2}\sqrt R\,\cos\theta}{\sqrt{\sin\theta}}.
\end{equation}
Indeed, in the fixed-attitude variant $u=v_x\sin\theta-v_z\cos\theta$, and
\eqref{eq:shallow} keeps the first term with $v_x\simeq\abs{\bv}\simeq V$; the
second term is proportional to $\dot\zeta$ and acts as damping. After
neglecting the weight and the damping this is the same system as a Hertz
contact, and conservation of energy gives the maximal depth and the collision
time in closed form.

\begin{proposition}
\label{prop:hertz}
Let $m,K,w>0$ and let $\zeta$ be the solution of
$m\,\ddot\zeta=-K\zeta^{3/2}$ with $\zeta(0)=0$ and $\dot\zeta(0)=w$,
considered as long as $\zeta\ge0$. Then $\zeta$ attains the maximal value
\begin{equation}
    \label{eq:zetamax}
    \zeta_{\max}=\biggl(\frac{5\,m\,w^{2}}{4K}\biggr)^{2/5}
\end{equation}
and returns to $\zeta=0$ with velocity $-w$ at the time
\begin{equation}
    \label{eq:tau}
    \tau=\frac45\,B\bigl(\tfrac25,\tfrac12\bigr)\,\frac{\zeta_{\max}}{w}
    \approx 2.94\,\frac{\zeta_{\max}}{w},
\end{equation}
where $B$ denotes the Euler beta function.
\end{proposition}

\begin{proof}
The quantity $\tfrac12 m\dot\zeta^2+\tfrac25K\zeta^{5/2}$ is conserved and
equals $\tfrac12mw^2$, which gives \eqref{eq:zetamax} at the turning point
$\dot\zeta=0$. On the way down
$\dot\zeta=w\,\bigl(1-(\zeta/\zeta_{\max})^{5/2}\bigr)^{1/2}$, and the motion
is symmetric about the turning point, so
\[
    \tau=\frac{2\,\zeta_{\max}}{w}\int_0^1\frac{\dint r}{\sqrt{1-r^{5/2}}}
        =\frac{2\,\zeta_{\max}}{w}\cdot\frac25
         \int_0^1 q^{-3/5}(1-q)^{-1/2}\dint q
        =\frac45\,B\bigl(\tfrac25,\tfrac12\bigr)\,\frac{\zeta_{\max}}{w},
\]
where we substituted $q=r^{5/2}$.
\end{proof}

For the baseline stone, with $w=\abs{v_z}$ at the first entry, the formulas
\eqref{eq:zetamax} and \eqref{eq:tau} give a depth of $10.2$~mm and a time of
$11.6$~ms, against $10.0$~mm and $14.0$~ms in the full simulation, which
includes the damping, the weight and the decrease of speed during the
collision. At a fixed trajectory angle the collision time scales as
$\rho_s^{0.4}\,e^{0.4}\,R^{0.6}/V$, close to the dependence $\sqrt{eR}/V$
that \cite{Clanet2004} reports for the minimal collision time at fixed
attack and impact angles. Bocquet's linear
oscillator corresponds to a square stone, whose immersed area grows linearly
with the depth; for a disc it would be correct only as a linearisation around
the positive equilibrium depth of planing. For a circular stone
\cite{Bocquet2003} works with the exact area and also gives the
leading term of \eqref{eq:shallow} as a small-depth expansion of the
potential (Section~IV\,B of the arXiv version), without the closed formulas
\eqref{eq:zetamax} and \eqref{eq:tau}. The simulations use the exact formula
\eqref{eq:area} for the area of the segment, so the remarks of this
subsection concern the analytical description only.

\subsection{Range of validity of the Hertz-type formula}
\label{subsec:hertzrange}

The word ``shallow'' in the previous subsection needs a qualification. In
the first collision of the baseline throw the disc reaches
$s/R=\zeta/(R\sin\theta)=0.98$: at the deepest point almost half of the face
is under water. The expansion of the area of the segment follows from
$\dint A/\dint s=2\sqrt{2Rs-s^{2}}$:
\begin{equation}
    \label{eq:areaseries}
    A(s)=\frac{4\sqrt{2R}}{3}\,s^{3/2}
    \biggl[1-\frac{3}{20}\,\frac sR-\frac{3}{224}\,\frac{s^{2}}{R^{2}}
    -\dots\biggr].
\end{equation}
Table~\ref{tab:areaerror} gives the error of the truncated series. At the
deepest point the leading term overestimates the area by $19\%$; two terms
are accurate to $2\%$ over the whole collision.

\begin{table}[ht]
    \centering
    \caption{Relative error of the truncated expansion
    \eqref{eq:areaseries} of the area of the segment.}
    \label{tab:areaerror}
    \renewcommand{\arraystretch}{1.2}
    \begin{tabular}{cccc}
        $s/R$ & One term & Two terms & Three terms \\
        \hline
        $0.10$ & $+1.5\%$ & $+0.01\%$ & $<0.01\%$ \\
        $0.25$ & $+4.0\%$ & $+0.09\%$ & $<0.01\%$ \\
        $0.50$ & $+8.5\%$ & $+0.40\%$ & $+0.04\%$ \\
        $0.75$ & $+13.8\%$ & $+1.0\%$ & $+0.16\%$ \\
        $0.98$ & $+19.4\%$ & $+1.9\%$ & $+0.39\%$ \\
        $1.00$ & $+20.0\%$ & $+2.0\%$ & $+0.43\%$
    \end{tabular}
\end{table}

The formulas \eqref{eq:zetamax} and \eqref{eq:tau} rest on six
simplifications, and the full equations of model~A in the water are recovered
when they are removed one after another. Table~\ref{tab:hertzbudget} shows
what each step does to the maximal depth and to the duration of the first
collision of the baseline throw; every row is a numerical integration of the
corresponding equation of motion (script \texttt{hertz\_audit.py}). The
order of the steps is a choice, and the individual contributions would differ
somewhat in another order; the first and the last rows would not.

\begin{table}[ht]
    \centering
    \caption{From the Hertz-type formula to the full model: the first
    collision of the baseline throw. Each row removes one more simplification.
    The last row reproduces the full simulation ($10.0$~mm, $14.0$~ms).}
    \label{tab:hertzbudget}
    \renewcommand{\arraystretch}{1.25}
    \small
    \begin{tabular}{L{0.42\textwidth}cccc}
        Equation of motion & Depth, mm & Change & Time, ms & Change \\
        \hline
        Formulas \eqref{eq:zetamax}, \eqref{eq:tau}: leading term of the area,
        $\abs{\bv}=v_x=V$, no weight, no damping
            & $10.22$ & & $11.55$ & \\
        $+$ exact area of the segment & $10.77$ & $+0.55$ & $12.36$ & $+0.81$ \\
        $+$ weight & $10.91$ & $+0.14$ & $12.45$ & $+0.09$ \\
        $+$ damping: $u=V\sin\theta+\dot\zeta\cos\theta$ & $9.72$ & $-1.19$ & $12.80$ & $+0.36$ \\
        $+$ true speeds: $v_x=V\cos\beta$, $\abs{\bv}=(v_x^{2}+\dot\zeta^{2})^{1/2}$
            & $9.80$ & $+0.08$ & $12.97$ & $+0.16$ \\
        $+$ loss of horizontal speed during the collision & $9.98$ & $+0.18$ & $13.88$ & $+0.91$ \\
        $+$ tangential friction (full model~A) & $10.02$ & $+0.04$ & $14.01$ & $+0.13$
    \end{tabular}
\end{table}

Three conclusions follow. First, the close agreement in depth ($10.2$~mm
against $10.0$~mm) is a cancellation and not a sign of robustness: the
geometric approximation makes the depth $5\%$ too small and the neglect of
the weight another $1\%$, whereas the damping, once included, lowers the
depth by $11\%$; the remaining steps raise it by $3\%$. The geometric error is much smaller
than the $19\%$ error of the area, because the depth depends on the integral
of the force over the whole path, where the average error is smaller, and
scales with the stiffness to the power $-2/5$. Second, in the collision time
nothing cancels: every step lengthens the collision, and the two largest
contributions, of about $0.8$ and $0.9$~ms, are the exact area and the loss of
horizontal speed, which lowers the force on the way out. This is why the
formula is $18\%$ short ($11.6$ against $14.0$~ms). Third, the geometric part
can be repaired at little cost. With two terms of \eqref{eq:areaseries} the
energy balance becomes
$\tfrac12mw^{2}=\tfrac25K\zeta_{\max}^{5/2}\bigl[1-\tfrac{3}{28}\,
\zeta_{\max}/(R\sin\theta)\bigr]$,
whose solution, $10.72$~mm, is within $0.5\%$ of the value for the exact area
($10.77$~mm); and inside the full model the leading term alone would give
$9.55$~mm and $13.2$~ms instead of $10.02$~mm and $14.01$~ms. The exponents
of the scaling laws quoted above come from the leading term and are therefore
approximate as well. We keep \eqref{eq:zetamax} and \eqref{eq:tau} as
estimates and scaling laws for an order-of-magnitude argument, not as precise
formulas; all numerical results of this work use the exact area.

A bounce requires three things at once: the lift at full immersion must exceed
the weight, the maximal depth of the collision must be larger than the
equilibrium depth of planing $\zeta_{\rm eq}$, and the angle of attack must
not drop to zero before the stone emerges:
\begin{equation*}
    V > V_c=\sqrt{\frac{2mg}{\rho_w C_n\,\pi R^{2}\sin\theta\cos\theta}},
    \qquad
    \zeta_{\max}(V,v_z) \gtrsim \zeta_{\rm eq}(V),
    \qquad
    \alpha=\theta+\beta>0.
\end{equation*}

\subsection{Angular momentum and attitude}

In \emph{model~A} the attitude is fixed (the limit of large spin, as in
\cite{Clanet2004}). In \emph{model~B} the stone is a symmetric top, and the
hydrodynamic force acts at the distance $\chi c$ from the centre, where $c$ is
the position of the centroid of the immersed segment and $\chi\in[0,1]$ is an
unknown parameter. With $\bL$ the angular momentum and $\mathbf r_{cp}$ the
position of the centre of pressure relative to the centre of mass,
\begin{equation*}
    \dot{\bL}=\mathbf r_{cp}\times(\bF_n+\bF_t),
    \qquad
    \dot{\bn}=\frac{\bL\times\bn}{I_1},
    \qquad
    I_3=\tfrac12 mR^{2},
    \quad
    I_1=\tfrac14 mR^{2}+\tfrac1{12}me^{2}.
\end{equation*}
A measure of gyroscopic stiffness is the angle by which the spin axis moves in
one collision,
\begin{equation*}
    \Gamma=\frac{1}{I_3\,\omega\,\sin\theta}\int \chi\,c\,F_n\dint t
    \;\approx\;
    \frac{2\,\chi\,c\,J_z}{m\,R^{2}\,\omega\,\sin\theta\cos\theta}.
\end{equation*}
The attitude is stable when $\Gamma\ll1$. Since $\Gamma$ is inversely
proportional to $I_3\omega$, the water film changes it, in relative terms, by
as much as it changes the angular momentum.

\subsection{Water film on a spinning stone}

A thin film on a flat surface rotating with angular velocity $\omega$ is
described by the balance of viscosity and the centrifugal force. In the
lubrication approximation the radial velocity $u_r(r,z)$ in a film of
thickness $h$ satisfies $\nu\,\partial_{zz}u_r=-\omega^{2}r$ with no slip at
the wall and no shear at the free surface. Integrating the velocity profile
across the film gives the radial flux $q$, and conservation of mass gives an
equation for the thickness of a spatially uniform film:
\begin{equation}
    \label{eq:film-pde}
    q=\frac{\omega^{2}r\,h^{3}}{3\nu},
    \qquad
    \partial_t h=-\frac1r\,\partial_r(rq)=-\frac{2\omega^{2}}{3\nu}\,h^{3}.
\end{equation}
A uniform film stays uniform, so its mass is determined by the single number
$h$.

\begin{proposition}
\label{prop:film}
Let $\nu,\omega,h_0>0$. The solution of the second equation in
\eqref{eq:film-pde} with $h(0)=h_0$ is
\begin{equation}
    \label{eq:film}
    h(t)=\frac{h_0}{\sqrt{1+\dfrac{4\omega^{2}h_0^{2}\,t}{3\nu}}},
    \qquad t\ge0.
\end{equation}
In particular, for every $t>0$ and every $h_0>0$,
\[
    h(t)<h_\infty(t):=\sqrt{\frac{3\nu}{4\omega^{2}t}},
    \qquad\text{and}\qquad
    h(t)\to h_\infty(t)\quad\text{as } h_0\to\infty.
\]
\end{proposition}

\begin{proof}
The equation is equivalent to $\tfrac{\mathrm d}{\mathrm dt}\,h^{-2}
=4\omega^2/(3\nu)$, hence $h(t)^{-2}=h_0^{-2}+4\omega^2t/(3\nu)$, which is
\eqref{eq:film}. Dropping the positive term $h_0^{-2}$ gives the bound, and
letting $h_0\to\infty$ gives the limit.
\end{proof}

Formula \eqref{eq:film} is the classical spin-coating result
\cite{Emslie1958}. With $\nu=10^{-6}$~m$^2$/s, $\omega=2\pi\cdot15$~s$^{-1}$
and $t=0.27$~s one obtains $h_\infty=17.7\um$. If the film covers both faces
and the rim, its mass relative to that of the stone is
\begin{equation*}
    \frac{\delta m}{m}
    =\frac{\rho_w h\,(2\pi R^{2}+2\pi Re)}{\rho_s\,\pi R^{2}e}
    =\frac{2\rho_w h}{\rho_s e}\Bigl(1+\frac{e}{R}\Bigr),
\end{equation*}
which is $1.8\cdot10^{-3}$ for $h=17.7\um$. Water that is thrown off leaves at
the rim with an angular momentum of $\omega R^{2}$ per unit mass, twice the
mean value that it carried while spread over a face. To first order, the
relative loss of spin is therefore equal to the ratio of the shed mass to the
mass of the stone; in the model the film on the rim is taken to thin like the
film on the faces, which gives a loss of $0.85\%$ for $h_0=100\um$ and of
$0.15\%$ for $h_0=30\um$.

\subsection{The difference between the wet and the dry stone in the model}

After leaving the water, the wetted part of the lower face carries a film of
thickness $h_{\rm ret}$ (we take $h_{\rm ret}=h_\infty=17.7\um$). The dry
stone has to accelerate this water from rest, the wet stone only the missing
difference $h_{\rm ret}-h$. For the Rayleigh problem (a wall set in motion at the
speed $V$ in a fluid at rest) the corresponding statement holds as a limit
and as a bound. A layer of thickness $h$ that already moves with the wall
reduces the friction impulse per unit area accumulated up to the time $T$ by
\begin{equation}
    \label{eq:rayleighmain}
    \Delta I(T)=\rho_w V\int_0^{h}
    \operatorname{erfc}\Bigl(\frac{y}{2\sqrt{\nu T}}\Bigr)\dint y
    =\rho_w hV\Bigl[1-\frac{h}{2\sqrt{\pi\nu T}}
    +O\bigl((h/\sqrt{\nu T}\,)^{3}\bigr)\Bigr]
\end{equation}
(Appendix~\ref{app:rayleigh}). This is smaller than the momentum
$\rho_w hV$ of the layer for every finite $T$ and tends to it as
$T\to\infty$ or as $h\to0$; for $h=17.7\um$ the ratio
$\Delta I/(\rho_w hV)$ is $0.96$ at $T=14$~ms and $0.84$ at $T=1$~ms. In
the real flow, moreover, a given part of the surface is in contact with the
water for less than the duration of the collision, the boundary layer under a
planing disc is not that of the Rayleigh problem, and some of this water may
be washed away. The model nevertheless credits the wet stone with the full
momentum of the layer, so the following is an upper estimate of its
advantage:
\begin{equation}
    \label{eq:wetdry}
    \Delta p_{\rm dry}-\Delta p_{\rm wet}
    = \rho_w\,\min(h,h_{\rm ret})\,V\,A_{\rm new},
\end{equation}
where $A_{\rm new}$ is the area wetted for the first time. In addition, we
multiply the coefficients $C_n$ and $C_f$ of the dry stone by $1+\varepsilon$
on that part of the surface which has not yet been in contact with water. The
parameter $\varepsilon$ represents everything that the model does not resolve:
the contact line, the adhesion to the edge, the details of the jet.

\subsection{Asymptotics for a thin film}
\label{subsec:asymptotics}

The number of skips of a single throw is an integer-valued function of the
initial conditions $\xi$: it is locally constant, with discontinuities on the
boundaries of the regions $\Omega_k(h)$ in which $N=k$. Its derivatives with
respect to parameters vanish or do not exist, so an expansion in small $h$
makes sense only for the expectation with respect to a distribution of initial
conditions with density $p$,
\begin{equation}
    \label{eq:mean}
    \Nbar(h)=\int N(\xi,h)\,p(\xi)\dint\xi
            =\sum_{k\ge 1}k\int_{\Omega_k(h)}p(\xi)\dint\xi.
\end{equation}
Suppose that the number of skips is bounded, so that the sum in
\eqref{eq:mean} is finite; that for $h$ in some interval $[0,h_1]$ the
regions $\Omega_k(h)$ have piecewise smooth boundaries which move with $h$ at
a bounded normal velocity $v_n$, measured along the outward normal of
$\Omega_k$; and that the density $p$ is continuous. Then the transport
theorem applies to each term of the sum, and the mean is differentiable on
$[0,h_1]$, one-sidedly at $h=0$ because a thickness cannot be negative:
\begin{equation*}
    \frac{\mathrm d\Nbar}{\mathrm dh}
    =\sum_{k\ge 1}k\int_{\partial\Omega_k(h)}p\,v_n\dint S.
\end{equation*}
A boundary shared by $\Omega_j$ and $\Omega_k$ enters this sum twice, with
opposite normals, and contributes $k-j$ times the flux of probability across
it. Differentiability yields a first-order expansion and nothing more,
\begin{equation}
    \label{eq:firstorder}
    \Nbar(h)-\Nbar(0)=h\,\Nbar'(0^{+})+o(h),\qquad h\to0^{+};
\end{equation}
it does not make the difference linear over a finite range of $h$, and it
does not identify the coefficient. The coefficient comes from a separate,
physical approximation: a thin film is taken to act on the mean only through
the momentum and the mass that it adds. The dry stone has to give the film on
its lower face and on its rim the momentum
$\rho_w hV(\pi R^{2}+2\pi Re)$ (Eq.~\eqref{eq:wetdry}), which we treat as
a relative change of the launch speed, although the dry stone pays it during
its first few collisions; the film on the upper face adds mass at a fixed
speed. If the mean is differentiable with respect to the speed and to the
mass as well, the chain rule gives
\begin{equation}
    \label{eq:linear}
    \Nbar(h)-\Nbar(0)
    \;\simeq\;
    \frac{\partial \Nbar}{\partial\ln V}\,
    \frac{\rho_w h\,(\pi R^{2}+2\pi Re)}{m}
    \;+\;
    \frac{\partial \Nbar}{\partial\ln m}\bigg|_{V}
    \frac{\rho_w h\,\pi R^{2}}{m},
    \qquad h\le h_\infty,
\end{equation}
with the two derivatives determined numerically. The first term comes from
the momentum of the film on the lower face and on the rim, and the second
from the mass of the film on the upper face. The first is positive; the
second is negative and about fifteen times smaller. Above $h_\infty$ the
formula saturates, because the excess water does not arrive at the surface.
Numerical values are given in Section~\ref{sec:numerics}.

Three things should be kept apart here. The differentiability of the mean is
an \emph{assumption}: we do not prove that the boundaries are regular. That a
thin film acts only through the momentum and the mass it adds, and that this
momentum is the full $\rho_w hV$ per unit area, is a physical
\emph{approximation}. The finite duration of the contact lowers the first
term by the factor derived in Appendix~\ref{app:rayleigh}; the relative
correction, $h/(2\sqrt{\pi\nu T})$, vanishes with $h$, so it leaves the
first-order coefficient unchanged and matters only at the upper end of the
range of $h$. The comparison of \eqref{eq:linear} with the direct Monte
Carlo difference is a numerical \emph{check} of the assumption and of the
approximation together (Section~\ref{sec:numerics}); it supports them and
does not prove them.

The numerical results provide a consistency check for the assumed
regularity, but do not establish it. In model~A the fraction of throws in
which a perturbation $\delta$ of the speed changes the number of skips grows
as $\delta^{1.16}$ (three points), which is consistent with smooth boundaries
and with a first-order expansion. In model~B the same fraction grows as
$\delta^{0.08}$. Measured directly with respect to the film thickness $h$, in
the range $0.1$--$10\um$, it grows as $h^{0.09}$ (four points, the same for
$\chi=0.02$ and $\chi=0.05$). Such a small exponent, known as the
uncertainty exponent, is characteristic of fractal basin boundaries
\cite{Grebogi1983}, so in model~B the smoothness of the boundaries must not
be assumed.

\begin{remark}
\label{rem:trivial}
Since the number of skips is bounded by some $N_{\max}$, one always has
\begin{equation*}
    \bigl|\Nbar(h)-\Nbar(0)\bigr|
    \;\le\;
    N_{\max}\,\mathbb P\bigl[N(X,h)\ne N(X,0)\bigr],
\end{equation*}
where $X$ is the random initial condition. In model~B this inequality is
useless. A film of $0.1\um$ changes the number of skips in $48\%$ of the
throws at $\chi=0.02$ and in $56\%$ at $\chi=0.05$, and a film of $10\um$ in
$70\%$ and $80\%$, so the right-hand side is comparable with the number of
skips itself for every physically sensible thickness. The mean difference is
small for another reason: increases and decreases are almost equally frequent
and cancel (Section~\ref{sec:numerics}). An estimate of the mean through the
probability of a change does not see this cancellation.
\end{remark}

We therefore have neither a proof nor a useful estimate of the regularity of
the mean with respect to $h$ in model~B. Whether the difference quotient of
the mean has a limit there as $h\to0$ remains an open question. The
conclusions for this variant rest exclusively on direct measurements of the
mean difference at selected points, with their standard errors.

\section{A dry stone gets wet too}
\label{sec:wetting}

The difference between the stones arises in the first three collisions and
afterwards no longer changes in order of magnitude: in the fixed-attitude
model there is no mechanism that would amplify it. The first collision wets
$48\%$ of the lower face, and since the stone rotates between collisions, the
next ones hit other sectors, so after three bounces most of the lower face and
of the rim is wet. The upper face of the dry stone stays dry, because during
the whole collision it is inside the cavity.

\subsection{Is the difference confined to the first bounce?}

Almost. In the pair of baseline throws the wet stone is faster horizontally by
$7.0$~mm/s ($0.05\%$) after the first bounce, by $8.7$~mm/s after the third
and by $7.0$~mm/s after the eleventh. The difference in vertical velocity does
not exceed $1$~mm/s. The wet stone is ahead of the dry one by $0.5$~mm at the
first bounce and by $26$~mm at the eleventh, and it ends $36$--$37$~mm further
over a distance of $22.7$~m.

\subsection{Are the two systems equivalent after the first bounce?}

With respect to the state of the lower face they are; with respect to the
state of motion, not entirely. Two lasting differences remain: the wet stone
carries a film on its upper face ($0.07\%$ of the mass), and the dry stone has
lost $0.11\%$ of its momentum in accelerating its own film. Both are of order
$10^{-3}$, and both behave like an ordinary small change of initial
conditions.

\subsection{Can a small difference be amplified?}

This depends on whether the attitude of the stone is rigid, and here the two
variants of the model give qualitatively different answers. In model~A the map
from one bounce to the next is smooth: the distance between two trajectories
that initially differ by $10^{-6}$ grows by a factor of $1.06$--$1.2$ per
bounce, depending on the direction of the perturbation and on the norm. A
perturbation of the speed by $10^{-3}$ changes the number of skips in $1.2\%$
of the throws, one of $10^{-2}$ in $10.5\%$, and one of $10^{-6}$ in none of
$2000$. Let $D$ denote the number of skips after the perturbation minus the number
before it. Since $D$ is integer-valued, $\mathbf 1_{\{D\ne0\}}\le\abs{D}$ and
hence $\mathbb P(D\ne 0)\le\mathbb E\abs{D}$. If every change is an increase of
exactly one skip, then $\mathbb P(D\ne 0)=\mathbb E D$. In general, increases
and decreases can cancel in the mean, and a single throw can gain or lose more
than one skip.

In model~B, with a precessing spin axis, the model is strongly sensitive to
initial conditions. We measure the distance between two trajectories in the
full state at the exit from the water (velocity, axis of the disc and angular
momentum, nine components) for a fixed cohort of throws that have at least
eight bounces. On average it grows by a factor of $3.1$ per bounce for
$\chi=0.02$ and of $4.6$ for $\chi=0.05$. This is an empirical divergence rate
and not a Lyapunov exponent in the strict sense: it depends on the norm, on
the direction of the perturbation and on the choice of throws (from $2.4$ to
$3.1$, and from $3.5$ to $4.6$), and it decreases with the number of the
bounce. With the time step halved the result is the same ($3.0$ and $4.6$), so
it is not an artefact of the integration. A perturbation of the speed by
$10^{-6}$ changes the number of skips in about $40\%$ of the throws. Refining
the time step also changes it: in $21$--$23\%$ of the throws between the
basic step and a quarter of it, and in $11$--$15\%$ between half the step and
a quarter (an earlier version of this paper attributed the first figure to a
single halving). In the independent implementation of
Section~\ref{sec:reproduction} each halving changes $39$--$52\%$ of the
throws. The number of skips of an individual throw is therefore not
numerically converged.

The statistics of the ensemble, on the other hand, are stable across the
discretisations that were tried, within their statistical errors. For
$\chi=0.05$ the mean number of skips at the basic step, at half and at a
quarter of it is $10.57$, $10.53$ and $10.54$ ($12\,000$ throws, standard
error $0.04$), and the mean range agrees to within $1$~mm. The basic step
overestimates the mean by $0.03\pm0.01$ relative to the finest one; halving
the step shifts the difference between the wet and the dry stone by
$+0.007\pm0.007$ (Section~\ref{sec:numerics}). Agreement between a few
discretisations is not a proof of convergence, and the statement is made
separately for each quantity in Section~\ref{subsec:convergence}.

All of these are properties of the model. The fast divergence may result from
the real dynamics of precession, but also from the discontinuities of the
force law and of the condition that ends the throw, and we did not study the
structure of the boundaries between regions with different numbers of skips.
The chaoticity of a real stone remains a hypothesis. In the model itself the
consequence is that a wet throw gives a different number of skips from the
identical dry one in $73$--$87\%$ of the pairs, upwards and downwards almost equally often, so in the model wetness acts like the other small perturbations that we tested. A
film of $0.1\um$ does the same ($48$--$56\%$ of the pairs), and so does a
perturbation of the speed by $10^{-6}$ (about $40\%$); this is therefore not a
property of water but of the sensitivity of the model.

\subsection{Threshold conditions}

Thresholds exist because $N$ is an integer and the throw ends with a
discontinuous transition from bouncing to sliding. In model~A the narrow band
of initial conditions in which the last bounce barely succeeds or barely fails
occupies, for the effect of a wet surface, about $1\%$ of the space of throws.
The same applies to the first bounce: near the critical speed ($1.26$~m/s for
the baseline stone) or the limiting trajectory angle a difference of order
$10^{-3}$ may decide whether the stone bounces, but only for throws that lie
in a band of exactly this relative width. With the scatter around the baseline
throw, $0.06\%$ of the throws end without any bounce, so the first contact is
almost never a threshold situation.

\subsection{Expected total number of skips}

At the same initial speed a thickly wetted stone gains on average
$0.010\pm0.001$ skips in model~A, that is, one additional skip per hundred
throws. In model~B with the same spin at impact the difference is
$+0.002\pm0.020$ ($\chi=0.05$) and $+0.014\pm0.017$ ($\chi=0.02$), and after
the spin lost with the water thrown off is taken into account it is
$-0.024\pm0.015$ (two samples pooled) and $-0.023\pm0.020$ in the original
code, and $-0.026\pm0.010$ at $\chi=0.05$ in the confirmatory run of the independent
implementation (Section~\ref{subsec:confirmatory}). At $\chi=0.01$ the
same convention gives $+0.033\pm0.009$. The sign of the estimate therefore
depends on the variant of the model and on the convention of comparison, and
in most configurations the difference is indistinguishable from zero
(Sections~\ref{sec:numerics} and~\ref{sec:reproduction}).

\section{Numerical results}
\label{sec:numerics}

At the same initial speed, a thickly wetted stone gives in model~A on average
$0.010\pm0.001$ more skips and travels $36$~mm further than a dry one, at a
mean of $10.8$ skips and a range of $22.8$~m. This is a relative difference of
$0.1$--$0.2\%$, and its sign depends on what is regarded as ``the same
throw''. All numbers in this section are results of the simplified model, not
of measurements.

\subsection{Check of the input parameters}

The parameters of the problem are realistic, with one reservation and one
correction. A stone of $73.5$~g is lighter and thicker than the stones used by
the record holder (according to a press report, $85$--$227$~g at a thickness
of $6$--$8$~mm \cite{UPI2015}), but typical of an amateur throw. A speed of
$15$~m/s and a spin of $15$~Hz agree with Bocquet's estimate for a throw with
$38$ skips ($12$~m/s, $14$ revolutions per second) \cite{Bocquet2003}. The
reservation: $15$~Hz does not satisfy the criterion of one turn during the
first collision ($72$~Hz would be needed), so the assumption of a fixed
attitude is an idealisation. The correction: the range of thickness
$1$--$500\um$ at launch corresponds to $1$--$17.7\um$ at impact.

\subsection{Check of the model against the catapult data}

The model reproduces the qualitative results of the experiments and
underestimates the number of skips roughly by a factor of two. For an
aluminium disc of $15$~g at $3.5$~m/s the collision time is $37$~ms
(measured: $32$~ms \cite{BocquetClanet2006}). The minimal speed for a bounce
has a minimum at a tilt of $20^\circ$ ($2.32$~m/s, against $2.51$~m/s at
$10^\circ$ and $2.57$~m/s at $30^\circ$), the bounce disappears above a
trajectory angle of $40^\circ$ (measured: $45^\circ$ \cite{Clanet2004}), and
the mean number of skips grows as $V^{0.93}$ (observed: roughly in proportion
\cite{BocquetClanet2006}). At $10$~m/s, however, the model gives $7$--$9$
skips where the catapult gave $20$. The most likely cause is the final phase
of the throw: a real stone performs a series of small bounces, whereas in the
fixed-attitude model it passes into smooth sliding.

\subsection{The baseline throw}

\begin{figure}[ht]
    \centering
    \includegraphics[width=0.93\textwidth]{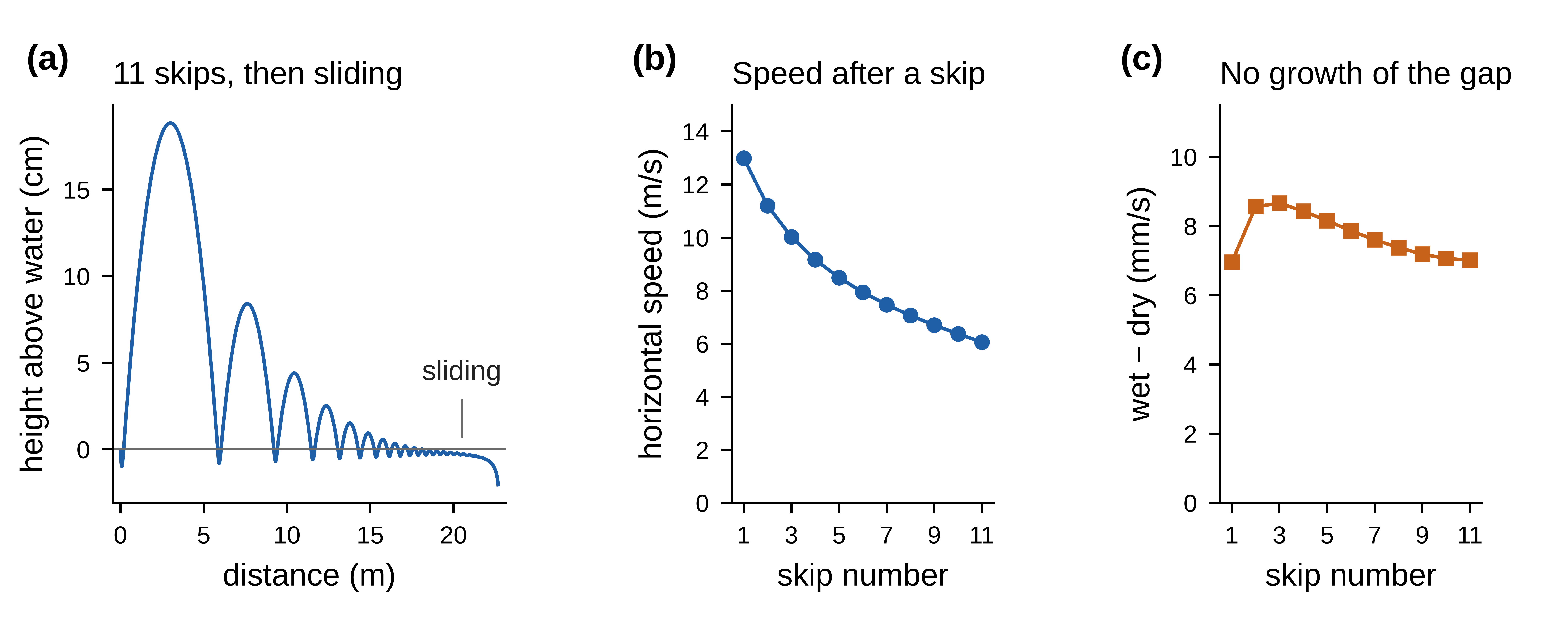}
    \caption{The baseline throw in model~A. (a) Trajectory of the lowest point
    of the stone. (b) Horizontal velocity at the moment of leaving the water.
    (c) Difference in horizontal velocity between the wet stone ($100\um$ at
    launch) and the dry one; a single throw, without scatter.}
    \label{fig:baseline}
\end{figure}

The baseline throw in model~A is summarised in Table~\ref{tab:baseline} and
shown in Figure~\ref{fig:baseline}.

\begin{table}[ht]
    \centering
    \caption{The baseline throw in model~A.}
    \label{tab:baseline}
    \renewcommand{\arraystretch}{1.25}
    \begin{tabular}{lc}
        Quantity & Value in model~A \\
        \hline
        Number of skips & $11$ \\
        Total range (last bounce at $18.1$~m, then sliding) & $22.7$ m \\
        Duration of the first collision & $14.0$ ms \\
        Immersion depth of the lowest point & $10$ mm \\
        Mean normal force in the first collision & $25$ N \\
        Horizontal velocity before and after the first bounce & $14.8$ and $13.0$ m/s \\
        Vertical velocity before and after the first bounce & $-2.60$ and $+1.75$ m/s \\
        Loss of energy in the first collision & $1.95$ J ($24\%$) \\
        Duration of the last collision & $58$ ms
    \end{tabular}
\end{table}

\subsection{Dependence on the film thickness}

\begin{figure}[ht]
    \centering
    \includegraphics[width=0.93\textwidth]{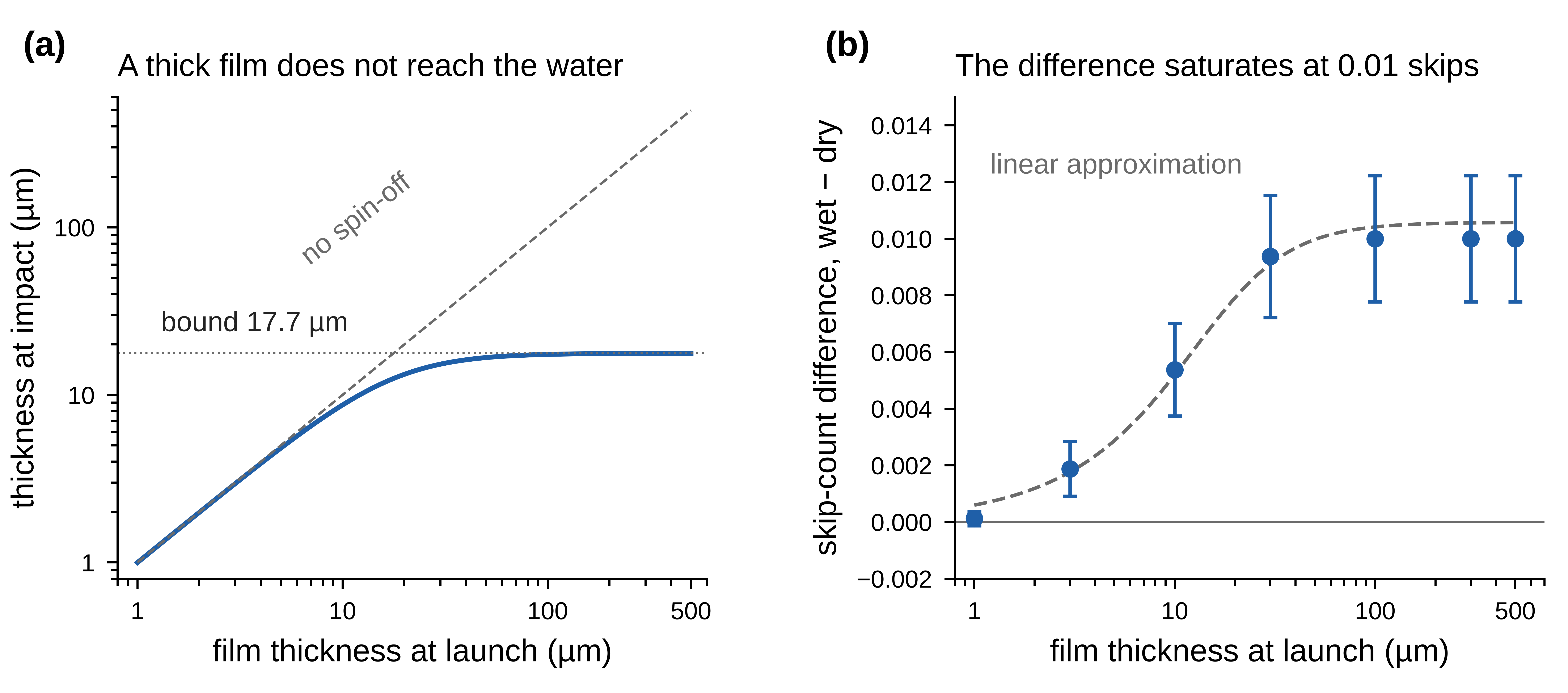}
    \caption{(a) Film thickness at impact after $0.27$~s of flight at
    $15$~Hz. (b) Mean difference in the number of skips in model~A; the bars
    are $\pm2$ standard errors, and the dashed line is the linear
    approximation \eqref{eq:linear}.}
    \label{fig:film}
\end{figure}

The effect grows linearly with the thickness up to about $10\um$ and saturates
above $30\um$, because the excess water is thrown off during the flight
(Table~\ref{tab:film} and Figure~\ref{fig:film}). The values come from $8000$
pairs of throws with common random numbers and a scatter typical of a hand
throw (speed $\pm7\%$, tilt $\pm4^\circ$, trajectory angle $\pm2^\circ$, spin
$\pm13\%$).

\begin{table}[ht]
    \centering
    \caption{Model~A: effect of the film thickness at equal launch speed
    ($8000$ pairs of throws).}
    \label{tab:film}
    \renewcommand{\arraystretch}{1.25}
    \begin{tabular}{cccc}
        Thickness at launch & Thickness at impact
        & Skips, wet $-$ dry & Range, wet $-$ dry \\
        \hline
        $1\um$   & $1.0\um$  & $+0.0001\pm0.0001$ & $+2$ mm \\
        $3\um$   & $3.0\um$  & $+0.002\pm0.0005$  & $+6$ mm \\
        $10\um$  & $8.7\um$  & $+0.005\pm0.001$   & $+18$ mm \\
        $30\um$  & $15.3\um$ & $+0.009\pm0.001$   & $+32$ mm \\
        $100\um$ & $17.4\um$ & $+0.010\pm0.001$   & $+36$ mm \\
        $500\um$ & $17.7\um$ & $+0.010\pm0.001$   & $+36$ mm
    \end{tabular}
\end{table}

The first-order estimate is consistent with the simulation. The derivatives
of the mean number of skips with respect to $\ln V$ ($10.0$) and with respect
to $\ln m$ ($-1.11$) give, through \eqref{eq:linear}, a difference of means
of $6.0\cdot10^{-4}$ per micrometre of film at impact, that is $0.0106$ at
saturation, against $0.0100\pm0.0011$ from the Monte Carlo simulation; the
two differ by about half a standard error. This is a consistency check, at
one thickness, of the assumed differentiability and of the approximation
that the film acts through its momentum and its mass; it proves neither. It
does not test the finite-contact correction of Appendix~\ref{app:rayleigh}
either, because the simulation and the estimate share the rule
\eqref{eq:wetdry}. Applied to the first term of \eqref{eq:linear}, a factor
between $0.84$ and $0.96$ would give $0.009$ to $0.010$ skip at saturation,
a change comparable to the Monte Carlo standard error.

\subsection{What ``the same throw'' means}

The sign of the effect depends on the convention, because the wet stone is
heavier by $0.18\%$. Table~\ref{tab:convention} refers to a film of $100\um$
at launch.

\begin{table}[ht]
    \centering
    \caption{Model~A: wet stone ($100\um$ at launch) against dry stone under
    three conventions of comparison.}
    \label{tab:convention}
    \renewcommand{\arraystretch}{1.25}
    \begin{tabular}{lcc}
        Quantity equal for both stones
        & Skips, wet $-$ dry & Range, wet $-$ dry \\
        \hline
        Speed (as in the statement of the problem) & $+0.010\pm0.001$ & $+36$ mm \\
        Kinetic energy & $+0.001\pm0.0005$ & $-3$ mm \\
        Momentum (the same impulse of the hand) & $-0.009\pm0.001$ & $-41$ mm
    \end{tabular}
\end{table}

The whole ``advantage'' of the wet stone at the same speed is the momentum of
its own film, which somebody had to give it beforehand. At equal kinetic
energy the estimated effect is reduced to about one thousandth of a skip
($+0.001\pm0.0005$), and at the same momentum it changes sign.

\subsection{Limiting variants and corrections to the forces}

Table~\ref{tab:variants} collects variants in which water does not drain, and
variants with a correction $\varepsilon$ to the forces on the dry stone at the
first contact.

\begin{table}[ht]
    \centering
    \caption{Model~A: limiting variants and corrections to the forces.}
    \label{tab:variants}
    \renewcommand{\arraystretch}{1.25}
    \begin{tabular}{L{0.7\textwidth}c}
        Scenario & Skips, wet $-$ dry \\
        \hline
        Water does not drain, $100\um$ at impact (rough stone) & $+0.001\pm0.0006$ \\
        Water does not drain, $500\um$ at impact (formal upper limit) & $-0.048\pm0.004$ \\
        Normal force of the dry stone at the first contact larger by $1\%$ & $+0.005\pm0.001$ \\
        Normal force of the dry stone at the first contact smaller by $1\%$ & $+0.015\pm0.001$ \\
        The same, larger by $10\%$ & $-0.042\pm0.003$ \\
        The same, smaller by $10\%$ & $+0.066\pm0.005$ \\
        Friction of the dry stone at the first contact larger by $10\%$ & $+0.033\pm0.002$ \\
        Friction of the dry stone at the first contact smaller by $10\%$ & $-0.013\pm0.001$
    \end{tabular}
\end{table}

Even a ten per cent difference in the force at the first contact, more than
ten times the largest estimate of Section~\ref{sec:mechanisms}
($4$--$7\cdot10^{-3}$ of the normal force), shifts the mean by about $0.05$
skips. The reason is simple: the correction acts in
one collision out of eleven, and only on the part of the surface that is still
dry.

\subsection{Sensitivity analysis}

\begin{figure}[ht]
    \centering
    \includegraphics[width=0.9\textwidth]{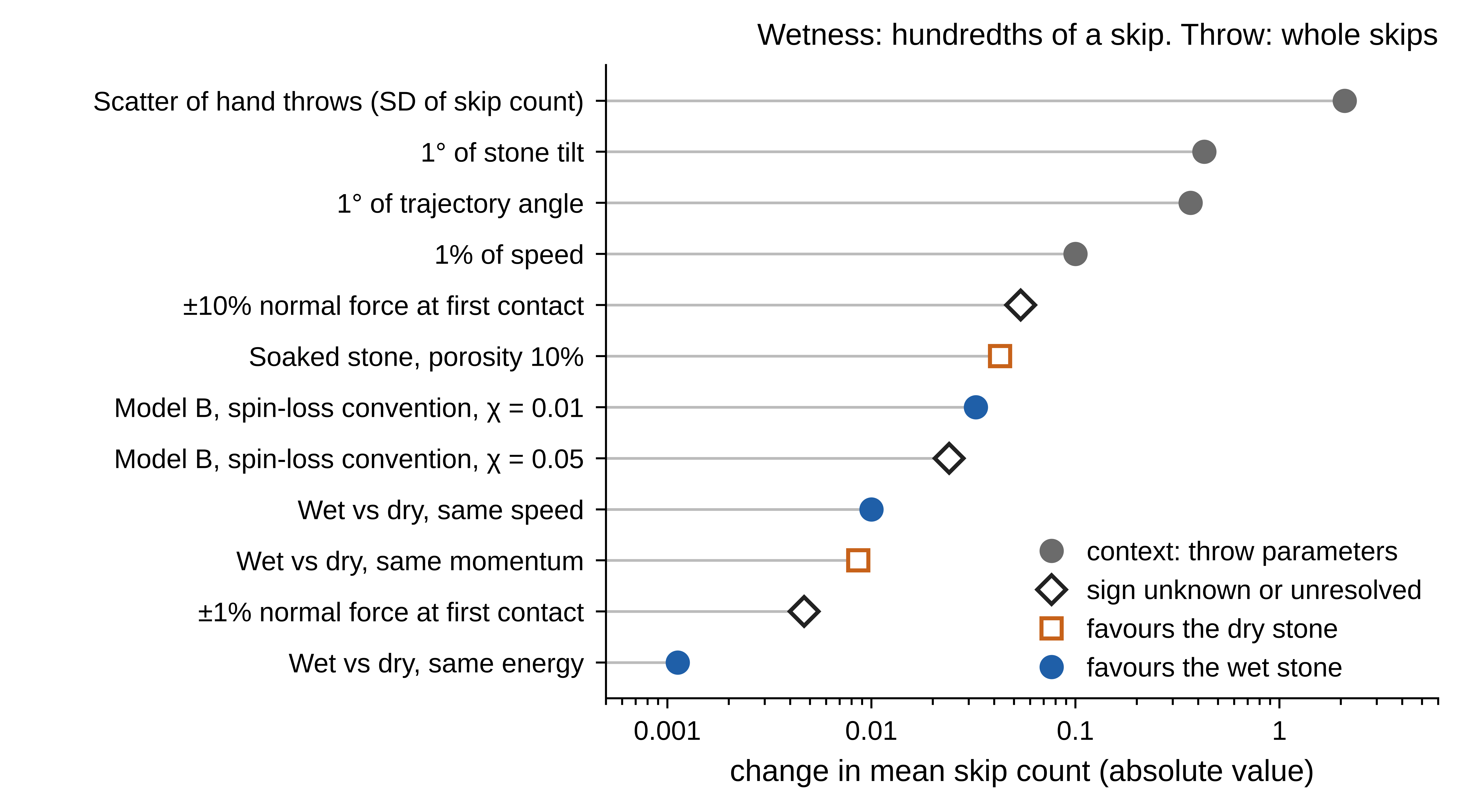}
    \caption{Scale of the effects, expressed in skips (logarithmic axis,
    absolute values). The shape of the marker says which stone the effect
    favours, or that its sign is unknown or unresolved. The two rows for
    model~B show the pooled differences in the convention with spin loss
    (Section~\ref{subsec:modelB}); the remaining rows come from model~A.}
    \label{fig:scale}
\end{figure}

The outcome of a throw depends on the parameters of the release more than an
order of magnitude more strongly than on wetness: a tilt error of one degree
is worth forty times the effect of wetness in model~A, and the scatter of a
hand throw two hundred times
(Table~\ref{tab:sensitivity} and Figure~\ref{fig:scale}). The derivatives of
the mean number of skips were determined by central differences on $8000$
pairs of throws.

\begin{table}[ht]
    \centering
    \caption{Model~A: sensitivity of the mean number of skips and of the
    range to the parameters of the throw.}
    \label{tab:sensitivity}
    \renewcommand{\arraystretch}{1.25}
    \begin{tabular}{lccc}
        Parameter & Change & Change in mean skips & Change in range \\
        \hline
        Speed & $+1\%$ & $+0.100$ & $+0.42$ m \\
        Tilt of the stone & $+1^\circ$ & $-0.43$ & $-0.91$ m \\
        Trajectory angle & $+1^\circ$ & $-0.37$ & $-0.43$ m \\
        Mass (at the same speed) & $+1\%$ & $-0.011$ & $+0.01$ m \\
        Normal-force coefficient $C_n$ & $+1\%$ & $+0.034$ & $+0.02$ m \\
        Friction coefficient $C_f$ & $+10\%$ & $-0.065$ & $-0.15$ m
    \end{tabular}
\end{table}

\subsection{The model with attitude dynamics (model~B)}
\label{subsec:modelB}

Once precession is switched on, the outcome depends on the arm of the
hydrodynamic force. An earlier version of this material stated that at
$15$~Hz the baseline stone bounces repeatedly only for $\chi$ not larger
than about $0.05$, that is, for an arm below $1$~mm. The independent
implementation does not support a threshold in the number of skips
(Section~\ref{subsec:chi}): the mean over hand throws is $10.8$ at $\chi=0$,
rises to $12.3$ at $\chi=0.01$--$0.02$, and then declines gradually, to
$10.5$ at $\chi=0.05$, $9.1$ at $0.1$, $7.4$ at $0.2$, $4.6$ at $0.3$ and
$0.3$ at $\chi=1$; at $\chi=0.1$ more than $85\%$ of the throws still make
five skips or more. What does change near $\chi=0.05$ is the way a throw
ends: for $\chi\le0.02$ almost every throw ends in sliding, as in model~A,
and for $\chi\ge0.075$ almost every throw ends earlier, when the tilted
stone digs in and is fully immersed; at $\chi=0.05$ the two endings are about
equally frequent. The number of skips of the single baseline throw is an
irregular function of $\chi$ and defines no threshold at all. We do not
restore the earlier statement. The original code ends a throw as overturned
when the vertical component of the normal falls below $0.3$, the independent
one only below $0.05$; the earlier threshold may have reflected this stricter
rule, but we have not tested that. At $\chi=1$ the baseline
stone does not bounce at all, and even at $100$~Hz its range does not exceed
$10$~m; both statements hold in the independent implementation as well. For $\chi=0.02$ the mean number of skips is
$12.3$ and for $\chi=0.05$ it is $10.5$, and the trajectory curves sideways by
$2$--$3$~m.

We compare the wet and the dry stone in two conventions: with the \emph{same
spin} at impact, and with the \emph{spin loss} that accompanies the water
thrown off during the flight. A first series of comparisons, for a film of
$100\um$ at launch, is given in Table~\ref{tab:B-first}.

\begin{table}[ht]
    \centering
    \caption{Model~B, first series: wet $-$ dry for a film of $100\um$ at
    launch. The $p$-values are corrected by the Holm method for the four tests
    of this series only (Table~\ref{tab:holm12} gives the correction for all
    twelve comparisons);
    the last column is the fraction of pairs with a different number of
    skips.}
    \label{tab:B-first}
    \renewcommand{\arraystretch}{1.25}
    \begin{tabular}{cclcccc}
        $\chi$ & Pairs & Convention & Wet $-$ dry & $95\%$ CI & $p$ (Holm) & Changed \\
        \hline
        $0.02$ & $30\,000$ & same spin & $+0.014\pm0.017$ & $[-0.020,\,+0.048]$ & $0.85$ & $73\%$ \\
               &           & spin loss $0.85\%$ & $-0.023\pm0.020$ & $[-0.062,\,+0.016]$ & $0.76$ & $81\%$ \\
        $0.05$ & $58\,000$ & same spin & $+0.002\pm0.020$ & $[-0.036,\,+0.041]$ & $0.91$ & $83\%$ \\
               &           & spin loss $0.85\%$ & $-0.054\pm0.021$ & $[-0.096,\,-0.012]$ & $0.04$ & $87\%$
    \end{tabular}
\end{table}

These comparisons were made on random draws independent of an exploratory
analysis. That analysis, on $3000$ pairs, gave for $\chi=0.05$ the differences
$-0.14\pm0.09$ and $-0.19\pm0.09$; with such a standard error it could neither
establish a difference nor exclude one, and we draw no conclusion from it.

We repeated the same comparisons at four additional points, with $40\,000$
pairs at each (Table~\ref{tab:B-second}). The spin loss is $0.85\%$ for a film
of $100\um$ and $0.15\%$ for $30\um$.

\begin{table}[ht]
    \centering
    \caption{Model~B, second series: wet $-$ dry at four additional points
    ($40\,000$ pairs each). The $p$-values are corrected by the Holm method
    for the eight tests of this series only; Table~\ref{tab:holm12} gives the
    correction for all twelve comparisons.}
    \label{tab:B-second}
    \renewcommand{\arraystretch}{1.25}
    \begin{tabular}{cclcccc}
        $\chi$ & $h_0$ & Convention & Wet $-$ dry & $90\%$ CI & $p$ (Holm) & Changed \\
        \hline
        $0.01$  & $100\um$ & same spin & $+0.017\pm0.011$ & $[\phantom{+}0.000,\,+0.035]$ & $0.56$ & $59\%$ \\
                &          & spin loss & $+0.037\pm0.013$ & $[+0.016,\,+0.059]$ & $0.04$ & $70\%$ \\
        $0.035$ & $100\um$ & same spin & $+0.021\pm0.021$ & $[-0.013,\,+0.055]$ & $1.00$ & $80\%$ \\
                &          & spin loss & $-0.043\pm0.023$ & $[-0.081,\,-0.006]$ & $0.41$ & $85\%$ \\
        $0.02$  & $30\um$  & same spin & $+0.010\pm0.015$ & $[-0.014,\,+0.035]$ & $1.00$ & $73\%$ \\
                &          & spin loss & $+0.024\pm0.014$ & $[\phantom{+}0.000,\,+0.047]$ & $0.56$ & $71\%$ \\
        $0.05$  & $30\um$  & same spin & $-0.012\pm0.023$ & $[-0.050,\,+0.027]$ & $1.00$ & $82\%$ \\
                &          & spin loss & $+0.019\pm0.023$ & $[-0.018,\,+0.056]$ & $1.00$ & $79\%$
    \end{tabular}
\end{table}

Numerical checks of model~B are collected in Table~\ref{tab:B-numerics}.

\begin{table}[ht]
    \centering
    \caption{Numerical checks of model~B. Where two values are given for
    wet $-$ dry, the first refers to the same spin and the second to the
    convention with spin loss; n.c.\ means ``not computed''.}
    \label{tab:B-numerics}
    \renewcommand{\arraystretch}{1.25}
    \small
    \begin{tabular}{L{0.46\textwidth}L{0.2\textwidth}L{0.24\textwidth}}
        Check & $\chi=0.02$ & $\chi=0.05$ \\
        \hline
        Mean number of skips at the basic step, at half and at a quarter of it
            & $12.30$; $12.30$; $12.29$ ($\pm0.05$)
            & $10.57$; $10.53$; $10.54$ ($\pm0.04$) \\
        Paired difference: basic step minus quarter step
            & $+0.017\pm0.016$ & $+0.028\pm0.012$ \\
        Divergence rate of trajectories per bounce, full state, fixed cohort (basic step and half step)
            & $3.07$ and $3.03$ & $4.62$ and $4.61$ \\
        Wet $-$ dry at the basic step, new draws ($58\,000$ pairs)
            & n.c. & $+0.000\pm0.020$ and $+0.006\pm0.021$ \\
        Wet $-$ dry at half the step, the same draws
            & n.c. & $+0.003\pm0.020$ and $+0.012\pm0.021$ \\
        Change of wet $-$ dry after halving the step, paired
            & n.c. & $+0.003\pm0.007$ and $+0.007\pm0.007$ \\
        Derivative of the mean number of skips with respect to $\ln\omega$
            & $0.5\pm0.7$ ($3000$ pairs) & $6.8\pm0.4$ ($20\,000$ pairs)
    \end{tabular}
\end{table}

We compute the divergence rate from the median distance between two
trajectories that initially differ by $10^{-6}$ in speed, for $1000$ throws,
of which those with at least eight bounces enter the cohort ($97\%$ at
$\chi=0.02$ and $76\%$ at $\chi=0.05$). The $95\%$ bootstrap intervals over
throws are $2.98$--$3.18$ and $4.46$--$4.78$. In model~A the same rate is
$1.11$. The result depends on the definition: computed from the two
components of the velocity only, it is $2.64$ and $3.50$, and with a
perturbation of the tilt instead of the speed, $2.86$ and $4.35$. Nor does the
distance grow evenly: at $\chi=0.05$ the factor falls from about $6$ in the
first three bounces to about $3$ between the fifth and the seventh. This is
why we do not call this quantity a Lyapunov exponent.

In all seventeen comparisons the $90\%$ confidence interval lies within
$\pm0.1$ skips: in four from the first series, in eight from the second, in
the repetition for $\chi=0.05$ on new draws at the basic step and at half the
step (two each), and in the repetition for $\chi=0.01$. In the original
runs the equivalence test with this margin (two one-sided tests) is therefore
passed at every point examined. The independent rerun of
Section~\ref{subsec:rerun} confirms this for eleven of the twelve comparisons
and not for the twelfth ($\chi=0.05$, $100\um$, spin loss), where its
interval reaches $-0.109$; that comparison was then tested in a confirmatory
run of $255\,000$ pairs, which gave $-0.026\pm0.010$ (Section~\ref{subsec:confirmatory}: equivalence confirmed; a small difference from zero detected). The
margin was adopted after the exploratory analysis and was not registered
anywhere outside the project. Its use was recorded before the second series;
for the first series no record made at the time shows when it was set
(Section~\ref{subsec:tost}). Equivalence in this sense does not mean that the
difference is exactly zero. In the configuration examined ($\chi=0.05$, film of $100\um$),
halving the step, computed on the same draws, did not change the result of the
equivalence test. The estimated change of the difference of means was
$+0.003\pm0.007$ with the same spin and $+0.007\pm0.007$ with spin loss, and
both $95\%$ confidence intervals contain zero. This is a comparison of two
discretisations, and not an estimate of the error relative to the limit of
the step tending to zero.

Two of the twelve differences have unadjusted two-sided $p$-values below
$0.05$, and their fate under repetition differs. The spin loss at
$\chi=0.05$ gave $-0.054\pm0.021$ in the first series (unadjusted
$p=0.011$) and $+0.006\pm0.021$ on $58\,000$ new pairs; the two samples
together give $-0.024\pm0.015$ ($p=0.11$). We therefore do not regard this
difference as established, and the prediction from the derivative with
respect to the spin ($6.8$ times $0.85\%$, that is $-0.057$) was not
confirmed by these two samples. For $\chi=0.01$ and an initial film of $100\um$, the variant with
spin loss gave $+0.037\pm0.013$ in the first sample (unadjusted $p=0.005$)
and $+0.028\pm0.013$ in the repetition, which was a single test planned after
the first sample and has $p=0.03$ on its own. The two samples together give
$+0.033\pm0.009$; the corresponding $p$-value of $0.0005$ overstates the
evidence, because the first sample entered the pool as the most extreme of
twelve, and only the repetition is free of that selection. Whether either
value counts as ``different from zero after a correction for multiple
comparisons'' depends on the family of tests; this is examined in
Section~\ref{subsec:families}.

The independent implementation of Section~\ref{subsec:rerun} adds a third
sample to each of the two cases. For $\chi=0.01$ it gave $+0.030\pm0.013$:
the three estimates agree, and the two that are free of selection give
$+0.029\pm0.009$. A small advantage of the wet stone in this configuration,
of about $0.03$ skip, is therefore reproduced. For $\chi=0.05$ it gave
$-0.075\pm0.021$, close to the first sample and unlike the repetition. The
three estimates, $-0.054$, $+0.006$ and $-0.075$, each $\pm0.021$, are
mutually inconsistent at about the $2\%$ level (heterogeneity statistic
$8.0$ on two degrees of freedom), and their mean is $-0.041\pm0.012$, where
the first value carries a selection bias away from zero. This mean is close
to the prediction of $-0.057$ from the derivative with respect to the spin,
which an earlier version of this text called unconfirmed. On these three
samples alone the effect of the spin loss at $\chi=0.05$ was unsettled. A
confirmatory run in the independent implementation, planned in advance, then
gave $-0.026\pm0.010$ for this comparison and $-0.027\pm0.010$ for the contrast with the wet stone of
the same spin (Section~\ref{subsec:confirmatory}); at two finer time steps the same sample gave $-0.031\pm0.010$ and $-0.039\pm0.010$ (Section~\ref{subsec:steprefinement}). The original code has not
been rerun at that size.

These comparisons do not settle what part of this advantage results from the
change of spin itself, nor whether the influence of that change reverses its
sign with $\chi$. The influence of the spin loss alone is isolated by a
different contrast: the wet stone with spin loss minus the wet stone with the
same spin, on the same draws. We computed it from the recorded numbers of
skips in the individual pairs (Table~\ref{tab:B-contrast}).

\begin{table}[ht]
    \centering
    \caption{Model~B: the wet stone with spin loss minus the wet stone with
    the same spin, on the same draws.}
    \label{tab:B-contrast}
    \renewcommand{\arraystretch}{1.25}
    \begin{tabular}{cclcc}
        $\chi$ & $h_0$ & Pairs & Contrast & $95\%$ CI \\
        \hline
        $0.01$  & $100\um$ & $40\,000$ & $+0.020\pm0.013$ & $[-0.006,\,+0.046]$ \\
        $0.035$ & $100\um$ & $40\,000$ & $-0.064\pm0.023$ & $[-0.109,\,-0.019]$ \\
        $0.035$ & $100\um$ & $40\,000$ (repetition, new seed) & $-0.026\pm0.023$ & $[-0.070,\,+0.018]$ \\
        $0.05$  & $100\um$ & $58\,000$ & $+0.005\pm0.021$ & $[-0.036,\,+0.047]$ \\
        $0.02$  & $30\um$  & $40\,000$ & $+0.013\pm0.015$ & $[-0.017,\,+0.043]$ \\
        $0.05$  & $30\um$  & $40\,000$ & $+0.031\pm0.025$ & $[-0.018,\,+0.079]$
    \end{tabular}
\end{table}

For $\chi=0.01$ the contrast is not distinguishable from zero in the
original runs, so on that evidence the advantage of the wet stone over the
dry one in this configuration could not be attributed to the loss of spin.
The independent rerun gave $+0.029\pm0.014$ for the same contrast
(Table~\ref{tab:rerun-contrast}), and the two samples together give
$+0.024\pm0.010$, so an effect of the spin loss of this size is not
excluded either. After the Holm correction for five contrasts,
only the result for $\chi=0.035$ is distinguishable from zero ($p=0.03$). Its
repetition has the same sign but is not, on its own, distinguishable from
zero; the two samples together give $-0.045\pm0.016$. We do not regard this
effect as established either. In every case the matter concerns a few
hundredths of a skip.

An unrealistic film of $500\um$ (spin loss $4.9\%$) gave $-0.55\pm0.10$ in the
exploratory analysis and lies outside the range to which the conclusion about
equivalence applies.

Equivalence within $\pm0.1$ is a statement about the model at the six points
examined: $\chi=0.01$, $0.02$, $0.035$ and $0.05$ with a film of $100\um$, and
$\chi=0.02$ and $0.05$ with a film of $30\um$. We did not show that the effect
is monotone in $\chi$ or in the film thickness, so nothing follows from it
between these points or outside them; with a model this sensitive, a larger
difference at intermediate values cannot be excluded. Nor does the conclusion
carry over automatically to a real stone, whose centre of pressure we do not
know.

\begin{figure}[ht]
    \centering
    \includegraphics[width=0.5\textwidth]{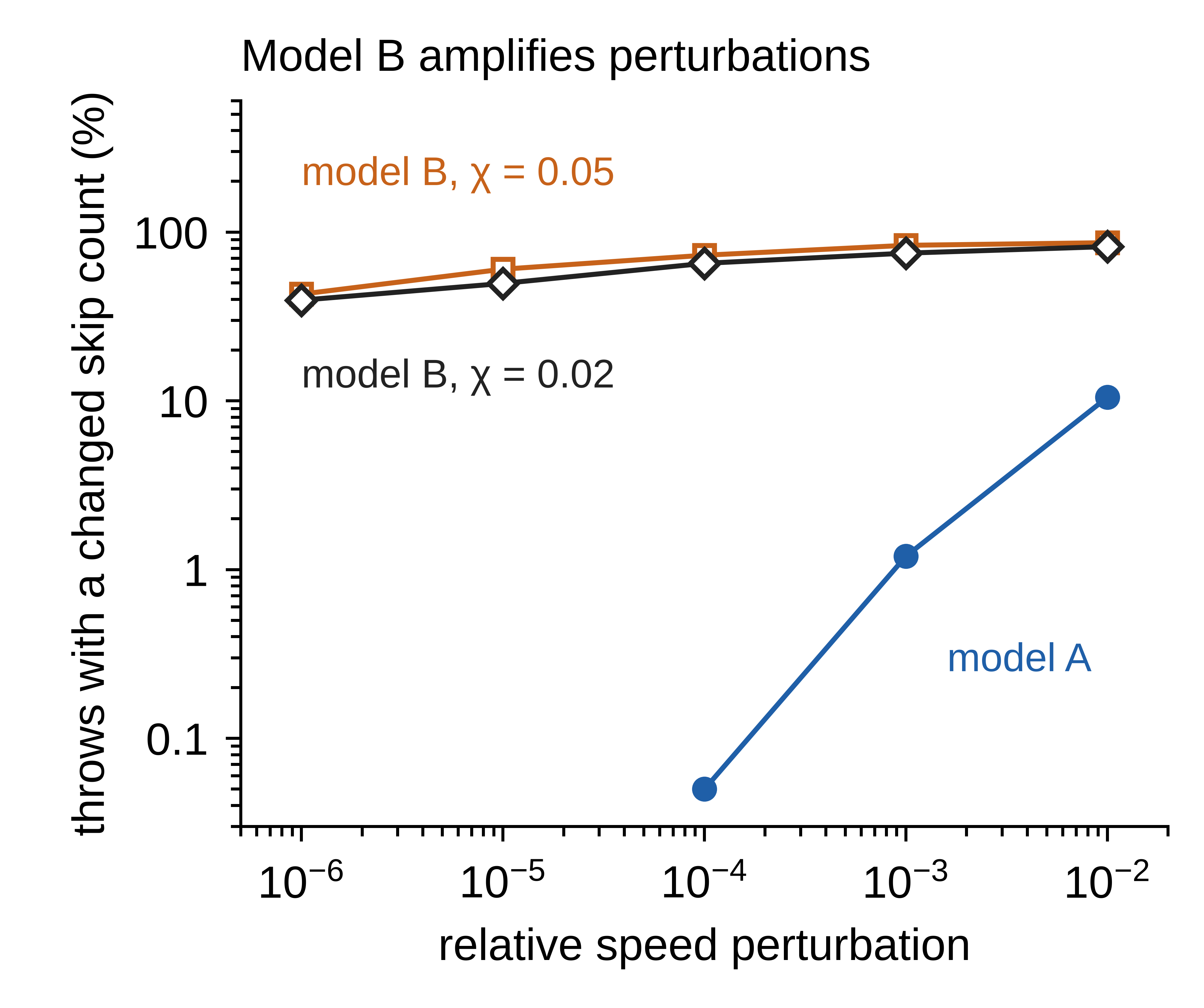}
    \caption{Fraction of throws in which a perturbation of the speed changes
    the number of skips ($2000$ pairs). In model~A the fraction grows roughly
    in proportion to the perturbation; in model~B a perturbation of $10^{-6}$
    already changes the outcome of about $40\%$ of the throws.}
    \label{fig:sensitivity}
\end{figure}

\subsection{Multiple comparisons: which family of tests?}
\label{subsec:families}

Tables~\ref{tab:B-first} and~\ref{tab:B-second} give $p$-values corrected by
Holm's method within each series, that is, for families of four and of eight
tests. This split follows the order in which the runs were made and does not
rest on a scientific distinction between the hypotheses. The notebook of the
second series states that its family was written down, in comments of the
code, before the computation: eight tests, Holm's correction for eight, and
the equivalence test with a margin of $0.1$ for each. For the first series
the correction for four tests appears in the analysis itself, and we found no
record that it was fixed beforehand. The second family was thus specified in
advance, but only after the first series had been seen. Read together,
the two tables hold twelve comparisons, and a statement that some entry of
them differs from zero is a statement about a family of twelve.
Table~\ref{tab:holm12} therefore gives the test of zero difference for all
twelve comparisons (two-sided normal tests computed from the unrounded
estimates and standard errors of the original result files; script
\texttt{holm\_unrounded.py}) with Holm's correction for three family
structures. Holm's procedure orders the $m$ $p$-values, compares the $k$-th
smallest with $0.05/(m-k+1)$, and stops at the first failure; the adjusted
value is the running maximum of $(m-k+1)\,p_{(k)}$, capped at one.

\begin{table}[ht]
    \centering
    \caption{Test of zero difference for the twelve comparisons of model~B.
    Rank and threshold refer to Holm's procedure for one family of twelve.
    The last three columns are Holm-adjusted $p$-values for one family of
    twelve, for two families of six (one for each convention), and for the
    families of the original analysis (four and eight, by series). The film
    thickness $h_0$ is in micrometres.}
    \label{tab:holm12}
    \renewcommand{\arraystretch}{1.2}
    \setlength{\tabcolsep}{2.3pt}
    \footnotesize
    \begin{tabular}{cclcccccccc}
        $\chi$ & $h_0$ & Convention & Wet $-$ dry & $z$ & $p$ & Rank & Threshold
        & Adj.\ ($12$) & Adj.\ ($6+6$) & Adj.\ ($4+8$) \\
        \hline
        $0.01$ & $100$ & same spin & $+0.017\pm0.011$ & $+1.64$ & $0.1012$ & $5$ & $0.0063$ & $0.844$ & $0.607$ & $0.563$ \\
        $0.01$ & $100$ & spin loss & $+0.037\pm0.013$ & $+2.84$ & $0.0045$ & $1$ & $0.0042$ & $0.054$ & $0.027$ & $0.036$ \\
        $0.02$ & $100$ & same spin & $+0.014\pm0.017$ & $+0.80$ & $0.4238$ & $9$ & $0.0125$ & $1.000$ & $1.000$ & $0.848$ \\
        $0.02$ & $100$ & spin loss & $-0.023\pm0.020$ & $-1.14$ & $0.2549$ & $6$ & $0.0071$ & $1.000$ & $0.510$ & $0.765$ \\
        $0.035$ & $100$ & same spin & $+0.021\pm0.021$ & $+1.01$ & $0.3146$ & $7$ & $0.0083$ & $1.000$ & $1.000$ & $1.000$ \\
        $0.035$ & $100$ & spin loss & $-0.043\pm0.023$ & $-1.89$ & $0.0584$ & $3$ & $0.0050$ & $0.584$ & $0.233$ & $0.409$ \\
        $0.05$ & $100$ & same spin & $+0.002\pm0.020$ & $+0.11$ & $0.9096$ & $12$ & $0.0500$ & $1.000$ & $1.000$ & $0.910$ \\
        $0.05$ & $100$ & spin loss & $-0.054\pm0.021$ & $-2.55$ & $0.0109$ & $2$ & $0.0045$ & $0.119$ & $0.054$ & $0.043$ \\
        $0.02$ & $30$ & same spin & $+0.010\pm0.015$ & $+0.70$ & $0.4857$ & $10$ & $0.0167$ & $1.000$ & $1.000$ & $1.000$ \\
        $0.02$ & $30$ & spin loss & $+0.024\pm0.014$ & $+1.68$ & $0.0938$ & $4$ & $0.0056$ & $0.844$ & $0.281$ & $0.563$ \\
        $0.05$ & $30$ & same spin & $-0.012\pm0.023$ & $-0.50$ & $0.6191$ & $11$ & $0.0250$ & $1.000$ & $1.000$ & $1.000$ \\
        $0.05$ & $30$ & spin loss & $+0.019\pm0.023$ & $+0.84$ & $0.4020$ & $8$ & $0.0100$ & $1.000$ & $0.510$ & $1.000$
    \end{tabular}
\end{table}

With one family of twelve no comparison passes: the smallest $p$-value,
$0.0045$ ($z=2.84$), has to be below $0.05/12=0.0042$ and is not, and the
procedure stops there (adjusted values $0.054$ and $0.12$ for the two
smallest). With two families of six one comparison passes ($+0.037\pm0.013$,
adjusted $p=0.027$) and the other narrowly fails ($0.054$). With the families
of the original analysis both pass ($0.036$ and $0.043$). The number of
``significant'' entries is thus $0$, $1$ or $2$, depending on a choice that
the data cannot make. An earlier version of this table was computed from the
printed, rounded values ($z=2.85$, adjusted $p=0.053$), and the decision for
the smallest $p$-value then hinged on the last printed digit; the unrounded
results settle it, on the same side.

On the strength of the original runs we therefore do not claim that any of
the twelve differences is distinguishable from zero. The independent rerun
changes the picture for one of them: there the difference for $\chi=0.05$,
$100\um$ and spin loss is $-0.075\pm0.021$ ($p=0.0004$), which passes Holm's
correction under each of the three family structures (adjusted $p=0.005$ for
twelve tests), while no other entry of the rerun does
(Section~\ref{subsec:rerun}). That entry was then the subject of the
confirmatory run of Section~\ref{subsec:confirmatory}, which is a single
pre-specified test and needs no correction of this kind. We did not adopt the split by convention, although
it can be defended, since the two conventions are different hypotheses about
the stone: it was not specified in advance, and adopting it now would mean
choosing a family after seeing which one preserves a significant result. The
same Holm routine was checked against an independent step-by-step
implementation and against a library routine (\texttt{statsmodels}); the
three agree to machine precision. The reproduction script of an earlier
version of this material recomputed the corrections within the original
families only, so it confirmed the arithmetic of Tables~\ref{tab:B-first}
and~\ref{tab:B-second} but not the choice of the family.

\subsection{Structure of the equivalence statement}
\label{subsec:tost}

A test of zero difference and a test of equivalence answer different
questions. In the first, the null hypothesis is that the mean difference
$\mu$ is zero, and a failure to reject it is not evidence that the two stones
are alike. In the second, the null hypothesis is that the difference is at
least as large as the margin, $\abs\mu\ge\Delta$. It is split into
$H_{0}^{-}\colon\mu\le-\Delta$ and $H_{0}^{+}\colon\mu\ge+\Delta$, each
tested one-sided at the $5\%$ level, and equivalence is declared when both
are rejected, which happens exactly when the $90\%$ confidence interval lies
inside $(-\Delta,+\Delta)$. Table~\ref{tab:tost} gives the two tests for all
seventeen comparisons, recomputed from the printed estimates and standard
errors with $\Delta=0.1$ skip. (Table~\ref{tab:B-first} shows $95\%$
intervals; the intervals used for the test are the $90\%$ ones given here.)

\begin{table}[ht]
    \centering
    \caption{Two one-sided tests with a margin of $0.1$ skip for the
    seventeen comparisons of model~B: the twelve of
    Tables~\ref{tab:B-first} and~\ref{tab:B-second} and five repetitions.
    Normal approximation, from the printed estimates and standard errors.}
    \label{tab:tost}
    \renewcommand{\arraystretch}{1.15}
    \footnotesize
    \begin{tabular}{lcccc}
        $\chi$, $h_0$, convention & Wet $-$ dry & $90\%$ CI & $p$ for $H_0^-$ & $p$ for $H_0^+$ \\
        \hline
        $0.01$, $100\um$, same spin & $+0.017\pm0.011$ & $[-0.001,\,+0.035]$ & $1.0\times10^{-26}$ & $2.3\times10^{-14}$ \\
        $0.01$, $100\um$, spin loss & $+0.037\pm0.013$ & $[+0.016,\,+0.058]$ & $2.9\times10^{-26}$ & $6.3\times10^{-7}$ \\
        $0.02$, $100\um$, same spin & $+0.014\pm0.017$ & $[-0.014,\,+0.042]$ & $1.0\times10^{-11}$ & $2.1\times10^{-7}$ \\
        $0.02$, $100\um$, spin loss & $-0.023\pm0.020$ & $[-0.056,\,+0.010]$ & $5.9\times10^{-5}$ & $3.9\times10^{-10}$ \\
        $0.035$, $100\um$, same spin & $+0.021\pm0.021$ & $[-0.014,\,+0.056]$ & $4.2\times10^{-9}$ & $8.4\times10^{-5}$ \\
        $0.035$, $100\um$, spin loss & $-0.043\pm0.023$ & $[-0.081,\,-0.005]$ & $6.6\times10^{-3}$ & $2.5\times10^{-10}$ \\
        $0.05$, $100\um$, same spin & $+0.002\pm0.020$ & $[-0.031,\,+0.035]$ & $1.7\times10^{-7}$ & $4.8\times10^{-7}$ \\
        $0.05$, $100\um$, spin loss & $-0.054\pm0.021$ & $[-0.089,\,-0.019]$ & $1.4\times10^{-2}$ & $1.1\times10^{-13}$ \\
        $0.02$, $30\um$, same spin & $+0.010\pm0.015$ & $[-0.015,\,+0.035]$ & $1.1\times10^{-13}$ & $9.9\times10^{-10}$ \\
        $0.02$, $30\um$, spin loss & $+0.024\pm0.014$ & $[+0.001,\,+0.047]$ & $4.1\times10^{-19}$ & $2.8\times10^{-8}$ \\
        $0.05$, $30\um$, same spin & $-0.012\pm0.023$ & $[-0.050,\,+0.026]$ & $6.5\times10^{-5}$ & $5.6\times10^{-7}$ \\
        $0.05$, $30\um$, spin loss & $+0.019\pm0.023$ & $[-0.019,\,+0.057]$ & $1.1\times10^{-7}$ & $2.1\times10^{-4}$ \\
        $0.05$, $100\um$, same spin, new draws & $+0.000\pm0.020$ & $[-0.033,\,+0.033]$ & $2.9\times10^{-7}$ & $2.9\times10^{-7}$ \\
        $0.05$, $100\um$, spin loss, new draws & $+0.006\pm0.021$ & $[-0.029,\,+0.041]$ & $2.2\times10^{-7}$ & $3.8\times10^{-6}$ \\
        $0.05$, $100\um$, same spin, half step & $+0.003\pm0.020$ & $[-0.030,\,+0.036]$ & $1.3\times10^{-7}$ & $6.2\times10^{-7}$ \\
        $0.05$, $100\um$, spin loss, half step & $+0.012\pm0.021$ & $[-0.023,\,+0.047]$ & $4.8\times10^{-8}$ & $1.4\times10^{-5}$ \\
        $0.01$, $100\um$, spin loss, repetition & $+0.028\pm0.013$ & $[+0.007,\,+0.049]$ & $3.6\times10^{-23}$ & $1.5\times10^{-8}$
    \end{tabular}
\end{table}

Three kinds of statement have to be kept apart.
\begin{enumerate}[label=(\roman*)]
    \item \emph{Individual statements}: ``at this point the two stones are
    equivalent within $\Delta$.'' Each is made at the $5\%$ level and needs
    no correction as long as it is read on its own.
    \item \emph{The joint statement}: ``the two stones are equivalent within
    $\Delta$ at all six points and in both conventions.'' This is a
    conjunction. Its null hypothesis is that at least one of the differences
    is at least $\Delta$ in size, and the test rejects it only when every
    individual test rejects. If some difference is in fact at least $\Delta$,
    the probability that all tests reject is no larger than the probability
    that the test of that one difference rejects, which is at most $5\%$. The
    joint statement therefore holds at the $5\%$ level without any correction
    for multiplicity (this is the intersection--union principle), and its
    $p$-value is the largest of the individual ones, $0.014$. The price is
    conservatism: the test is not powerful when many points are examined. A
    Bonferroni factor is not required here; had one been demanded for every
    individual statement, the two weakest comparisons would not pass
    ($17\times0.014=0.24$ and $17\times0.0066=0.11$).
    \item \emph{Selective reporting.} A correction, or a complete account,
    would be needed if only the comparisons that passed were shown, or if the
    margin were the most favourable of several that were tried. All
    comparisons that were run are reported here, including those that do not
    support equivalence: the exploratory analysis on $3000$ pairs
    ($-0.14\pm0.09$ and $-0.19\pm0.09$, inconclusive) and the film of
    $500\um$ ($-0.55\pm0.10$), which fails the test and lies outside the
    range of the statement.
\end{enumerate}

Two limits remain. The margin of $0.1$ skip was fixed after the exploratory
analysis, and it was not registered anywhere outside the project. For the
second series the notebook records it in a comment written before the
computation (``equivalence test, $\pm0.1$, for each''); for the first series
we found no record made before the analysis. The value itself goes back to
the first version of the research report, which stated that the wet and the dry
stone are equivalent to better than $0.1$ skip. The first internal review
quotes that sentence and found it contradicted by the exploratory simulations,
and the equivalence test introduced afterwards took over that tolerance. No
file of the project gives a further reason for the value. After the fact the value can be defended: it is $1\%$
of the mean number of skips, it equals the effect of a $1\%$ change of the
launch speed in model~A (Table~\ref{tab:sensitivity}), and it is twenty
times smaller than the scatter of a hand throw. A justification after the
fact is weaker than a registered one, so we add the sensitivity to the
margin: all seventeen intervals lie within $\pm0.089$, so the result holds
for any margin of at least $0.089$ skip, and with a margin of $0.05$ skip
only eleven of the seventeen comparisons would pass. Second, the joint
statement concerns the examined points only.

\subsection{A single throw versus the mean}

In model~B, wetting can substantially change the outcome of an individual
throw while having little effect on the mean. Table~\ref{tab:single} shows how
both quantities vary with film thickness at launch for the same spin at impact
($6000$ pairs per point). Figure~\ref{fig:sensitivity} shows the sensitivity
of the number of skips to perturbations of the initial speed.

\begin{table}[ht]
    \centering
    \caption{Model~B: effect of a perturbation on single throws and on the
    mean ($6000$ pairs per point). Here $\Delta N$ is the change in the number
    of skips relative to the dry throw of the same pair. In the second and
    third columns the first value refers to $\chi=0.02$ and the second to
    $\chi=0.05$.}
    \label{tab:single}
    \renewcommand{\arraystretch}{1.25}
    \small
    \begin{tabular}{lcccc}
        Perturbation & Pairs changed & Mean $\abs{\Delta N}$
        & Mean $\Delta N$, $\chi=0.02$ & Mean $\Delta N$, $\chi=0.05$ \\
        \hline
        Film of $0\um$ (control) & $0\%$, $0\%$ & $0$, $0$ & $0$ & $0$ \\
        Film of $0.1\um$ & $48\%$, $56\%$ & $1.09$, $1.66$ & $+0.007\pm0.027$ & $+0.015\pm0.039$ \\
        Film of $1\um$   & $60\%$, $70\%$ & $1.40$, $2.39$ & $-0.005\pm0.031$ & $+0.024\pm0.049$ \\
        Film of $3\um$   & $64\%$, $77\%$ & $1.58$, $2.77$ & $-0.029\pm0.033$ & $+0.030\pm0.055$ \\
        Film of $10\um$  & $70\%$, $80\%$ & $1.81$, $3.02$ & $+0.042\pm0.037$ & $+0.035\pm0.058$ \\
        Film of $30\um$  & $73\%$, $83\%$ & $1.92$, $3.24$ & $-0.017\pm0.038$ & $+0.064\pm0.061$ \\
        Film of $100\um$ & $73\%$, $83\%$ & $1.94$, $3.25$ & $-0.011\pm0.038$ & $+0.027\pm0.062$ \\
        Speed $\times(1+10^{-6})$ & $39\%$, $44\%$ & $0.84$, $1.15$ & $+0.003\pm0.023$ & $+0.042\pm0.031$ \\
        Speed $\times(1+10^{-3})$ & $75\%$, $83\%$ & $1.99$, $3.27$ & $+0.007\pm0.039$ & $-0.022\pm0.062$
    \end{tabular}
\end{table}

A film of zero thickness changes no throw, so the changes are not an artefact
of the way the comparison is made. The fraction grows slowly with the
thickness, as $h^{0.09}$, and saturates above $30\um$, because almost the same
film ($15$--$18\um$) then arrives at the water. Already $0.1\um$ is enough to
change the outcome of every second throw.

This is not a property of water. A perturbation of the speed by $10^{-6}$
changes $39$--$44\%$ of the throws, and one of $10^{-3}$ as many as a film of
$100\um$. In this model wetness behaves like the other small perturbations that we
tested, of the speed and of the integration step: the sensitive dynamics
amplifies them to full scale, and the mean absolute change of a single throw
is $2$--$3$ skips.

The mean difference nevertheless stays small, because the changes largely cancel and not because they are rare. For a film of $100\um$ at $\chi=0.05$ the number of
skips increases in $41.7\%$ of the pairs and decreases in $41.0\%$. This is
why the mean difference cannot be estimated through the probability of a
change (Remark~\ref{rem:trivial}) and has to be measured directly, on tens of
thousands of pairs. The standard errors of Table~\ref{tab:single} correspond
to a standard deviation of the paired difference of about $4.8$ skips for
$\chi=0.05$ ($0.062\sqrt{6000}$), against about $0.1$ in model~A. A standard
error of $0.02$ skips therefore takes $(4.8/0.02)^2\approx6\times10^{4}$
pairs, and detecting a mean difference of $0.02$ skips with a two-sided test
at the $5\%$ level and a power of $80\%$ takes
$[(1.96+0.84)\times4.8/0.02]^2\approx4.5\times10^{5}$ pairs. Apart from the confirmatory run of $255\,000$ pairs
(Section~\ref{subsec:confirmatory}) and the time-step check made on the same
throws, the full-size runs of this study have $30\,000$--$58\,000$ pairs.
They were therefore sized for estimation and for the equivalence test with a
margin of $\pm0.1$, not for detecting differences of a few hundredths of a
skip.

All this is a property of the model. Refining the integration step
changes the number of skips in a fifth to a half of the throws
(Section~\ref{subsec:convergence}), so about a single throw the model says
nothing certain. Whether a real stone is equally sensitive can only be settled
by a measurement.

\subsection{Extrapolation to long throws}

If the relative size of the effect (about $0.1\%$) carries over to record
throws, then at $88$ skips it means less than $0.1$ of a skip. This is an
extrapolation beyond the range in which the model was checked, and we give it
as an order of magnitude only.

\subsection{Computational details}

The original simulations ran as Python~3.10 code compiled with Numba, with
NumPy and Matplotlib. The large runs of the independent implementation
(Sections~\ref{subsec:rerun}--\ref{subsec:convergence}) ran as a C routine
called from Python, and the statistical analysis was done in Python. The
equations of motion are integrated by the fourth-order Runge--Kutta method,
with a step checked for convergence in model~A (the range is stable to within
$0.1$~mm when the step is halved). All comparisons between the wet and the dry
stone are paired: the two throws of a pair share their random initial
conditions (common random numbers), and the standard errors refer to the mean
of the paired differences.

\section{Independent reimplementation, audit and confirmatory run}
\label{sec:reproduction}
\sloppy

The Monte Carlo tables of Section~\ref{sec:numerics} were produced by the
original simulation code of the study. For the final revision a second
implementation of models~A and~B (\texttt{stone\_model.py}) was written from
the equations printed in this paper, without access to
the original code, and with different random numbers. The script
\texttt{reproduce.py} runs it and compares the outcome with the printed
values; it also checks the physical dimensions of the formulas, recomputes the
analytical numbers, and recomputes the confidence intervals, the equivalence
tests, the Holm corrections, and the sample sizes from the printed estimates.
The scripts and data files referenced in this section are available from
the authors upon request. The report of the script, \texttt{REPRODUCTION\_REPORT.md}, lists every check, every choice
that the printed text leaves open, and what was not reproduced.

In the full run ($8000$ pairs for model~A and $6000$ for model~B), the script
made $355$ checks (run repeated on 29~December 2026, after the checks of
the confirmatory run, of the time-step refinement, and of the files of the
original code had been added). One
ended in a disagreement: the total range of the
baseline throw, $22.88$~m against the printed $22.7$~m. The position of the
last bounce agrees ($18.12$~m against $18.1$~m), so the difference lies in the
final sliding phase, whose end the printed text does not define. The main
results were recovered as follows. A number of the form $a\pm b$ is again an
estimate with one standard error.
\begin{enumerate}[label=(\arabic*)]
    \item \emph{Baseline throw, model~A.} $11$ skips; first collision of
    $14.02$~ms, depth $10.0$~mm, mean normal force $25$~N; vertical velocity
    $-2.60\to+1.755$~m/s; energy loss $1.945$~J; $12$ skips without the
    aerodynamic force. All agree with Table~\ref{tab:baseline}.
    \item \emph{Wet against dry, model~A.} At equal speed and a film of
    $100\um$ at launch: $+0.0089\pm0.0010$ skips and $+36$~mm (printed:
    $+0.010\pm0.001$ and $+36$~mm). At equal kinetic energy:
    $+0.0011\pm0.0005$. At equal momentum: $-0.0074\pm0.0010$ and $-41$~mm.
    \item \emph{Linear response.} The derivatives measured in this
    implementation, $9.9\pm0.3$ and $-1.27\pm0.19$, give $0.0104\pm0.0004$
    skips at saturation, against the direct difference of $0.0089\pm0.0010$
    from the same run.
    \item \emph{Model~B.} Mean numbers of skips $12.23\pm0.05$ for
    $\chi=0.02$ and $10.44\pm0.05$ for $\chi=0.05$ (printed: $12.3$ and
    $10.5$). For a film of $100\um$ and the same spin, wetting changed the
    number of skips in $74\%$ and $82\%$ of the pairs, with a mean absolute
    change of $1.98$ and $3.30$ skips and a mean change of $+0.040\pm0.039$
    and $-0.096\pm0.063$ skips. The mean absolute change exceeded the upper
    $95\%$ limit of the absolute mean change by factors of $17$ and $15$.
\end{enumerate}
With $6000$ pairs the mean change in model~B is known to about $\pm0.1$ skips
($90\%$ interval), so this run confirms that the mean change is small compared
with the mean absolute change, but it is too small to test equivalence within
the margin of $\pm0.1$. That test needs the full sample sizes and is the
subject of Section~\ref{subsec:rerun}.

\subsection{Independent rerun of the twelve comparisons of model~B}
\label{subsec:rerun}

The reproduction script uses $6000$ pairs for model~B, which is too few to
test equivalence within $0.1$ skip. The twelve comparisons of
Tables~\ref{tab:B-first} and~\ref{tab:B-second} were therefore rerun in full
with the independent implementation, translated into C for speed
(\texttt{stone\_c.c}; with a fixed step it reproduces the Python version bit
for bit). The plan was written down before the run
(\texttt{TABLE1\_PLAN.md}): the sample sizes of the original runs ($40\,000$
instead of $30\,000$ pairs at $\chi=0.02$), the seeds, the numerical
settings, and the analysis. The run was made once; nothing was repeated,
extended or dropped afterwards, and the number of skips of every throw is
stored (\texttt{table1\_runs/}). The step was $20\us$ in the water and
$200\us$ in the air, and a throw was ended after $0.4$~s of uninterrupted
contact; in tests on $6000$ throws neither choice changed a mean beyond its
error, and the shorter contact limit changed no number of skips. The results
are in Table~\ref{tab:rerun}.

\begin{table}[ht]
    \centering
    \caption{Independent rerun of the twelve comparisons of model~B: mean
    difference in the number of skips, wet $-$ dry, with one standard error,
    the $90\%$ confidence interval, and the outcome of the equivalence test
    with a margin of $0.1$ skip. The next two columns give the value printed
    in Tables~\ref{tab:B-first} and~\ref{tab:B-second} and the difference
    between the two implementations divided by its standard error. The last
    column is the share of pairs with a different number of skips.}
    \label{tab:rerun}
    \renewcommand{\arraystretch}{1.2}
    \setlength{\tabcolsep}{3pt}
    \scriptsize
    \begin{tabular}{cclccccccc}
        $\chi$ & $h_0$, $\mu$m & Convention & Pairs & Wet $-$ dry & $90\%$ CI & Equivalent & Original & Diff. & Changed \\
        \hline
        $0.01$ & $100$ & same spin & $40\,000$ & $+0.001\pm0.011$ & $[-0.017,\,+0.019]$ & yes & $+0.017\pm0.011$ & $-1.02$ & $60\%$ \\
        $0.01$ & $100$ & spin loss & $40\,000$ & $+0.030\pm0.013$ & $[+0.008,\,+0.052]$ & yes & $+0.037\pm0.013$ & $-0.40$ & $72\%$ \\
        $0.02$ & $100$ & same spin & $40\,000$ & $+0.007\pm0.015$ & $[-0.017,\,+0.031]$ & yes & $+0.014\pm0.017$ & $-0.30$ & $74\%$ \\
        $0.02$ & $100$ & spin loss & $40\,000$ & $-0.003\pm0.017$ & $[-0.031,\,+0.025]$ & yes & $-0.023\pm0.020$ & $+0.77$ & $81\%$ \\
        $0.035$ & $100$ & same spin & $40\,000$ & $-0.005\pm0.021$ & $[-0.039,\,+0.029]$ & yes & $+0.021\pm0.021$ & $-0.88$ & $80\%$ \\
        $0.035$ & $100$ & spin loss & $40\,000$ & $-0.029\pm0.022$ & $[-0.066,\,+0.007]$ & yes & $-0.043\pm0.023$ & $+0.42$ & $85\%$ \\
        $0.05$ & $100$ & same spin & $58\,000$ & $+0.002\pm0.020$ & $[-0.031,\,+0.034]$ & yes & $+0.002\pm0.020$ & $\phantom{+}0.00$ & $83\%$ \\
        $0.05$ & $100$ & spin loss & $58\,000$ & $-0.075\pm0.021$ & $[-0.109,\,-0.040]$ & not confirmed & $-0.054\pm0.021$ & $-0.70$ & $86\%$ \\
        $0.02$ & $30$ & same spin & $40\,000$ & $+0.012\pm0.015$ & $[-0.012,\,+0.036]$ & yes & $+0.010\pm0.015$ & $+0.09$ & $74\%$ \\
        $0.02$ & $30$ & spin loss & $40\,000$ & $+0.021\pm0.014$ & $[-0.002,\,+0.044]$ & yes & $+0.024\pm0.014$ & $-0.16$ & $71\%$ \\
        $0.05$ & $30$ & same spin & $40\,000$ & $+0.010\pm0.024$ & $[-0.029,\,+0.049]$ & yes & $-0.012\pm0.023$ & $+0.66$ & $83\%$ \\
        $0.05$ & $30$ & spin loss & $40\,000$ & $-0.041\pm0.023$ & $[-0.078,\,-0.004]$ & yes & $+0.019\pm0.023$ & $-1.85$ & $79\%$
    \end{tabular}
\end{table}

\emph{Agreement of the two implementations.} No entry differs from its
counterpart by more than two combined standard errors (the largest
difference is $1.85$), and the sum of the squared standardised differences is
$7.2$ for twelve comparisons, against an expected value of about twelve. The
mean numbers of skips of the dry stone are $12.14$, $12.26$, $11.34$ and
$10.47$ for $\chi=0.01$, $0.02$, $0.035$ and $0.05$ (each $\pm0.02$; printed:
$12.3$ and $10.5$ for $\chi=0.02$ and $0.05$), and the shares of changed
pairs agree with the printed ones to within two percentage points.

\emph{Equivalence.} Eleven of the twelve comparisons are equivalent within
$0.1$ skip. For the twelfth, $\chi=0.05$ with a film of $100\um$ and spin
loss, the estimate is $-0.075\pm0.021$ and the interval, from $-0.109$ to
$-0.040$, reaches beyond the margin ($p=0.12$ for the one-sided test against
$-0.1$). This is a failure to confirm equivalence. It is not a demonstration
that the two stones are not equivalent, which would require the whole
interval to lie beyond the margin. The joint statement, equivalence at all
six points in both conventions, is thus supported by the original runs
($p=0.015$) and not by the independent rerun alone ($p=0.12$); the
confirmatory run of Section~\ref{subsec:confirmatory} was made to decide this
point.

\emph{Difference from zero.} In the rerun, the same entry is the only one
that differs from zero after Holm's correction, under each of the three
family structures of Section~\ref{subsec:families} ($z=-3.55$, unadjusted
$p=0.0004$, adjusted $p=0.005$ for twelve tests). The entry for $\chi=0.01$,
$100\um$ and spin loss has $z=+2.21$ and an unadjusted $p=0.027$, and does
not pass any of the corrections on its own.

\begin{table}[ht]
    \centering
    \caption{Independent rerun: the wet stone with spin loss minus the wet
    stone with the same spin, on the same draws; to be compared with
    Table~\ref{tab:B-contrast}.}
    \label{tab:rerun-contrast}
    \renewcommand{\arraystretch}{1.2}
    \begin{tabular}{ccccc}
        $\chi$ & $h_0$ & Pairs & Contrast & $95\%$ CI \\
        \hline
        $0.01$  & $100\um$ & $40\,000$ & $+0.029\pm0.014$ & $[+0.002,\,+0.055]$ \\
        $0.02$  & $100\um$ & $40\,000$ & $-0.010\pm0.017$ & $[-0.043,\,+0.023]$ \\
        $0.035$ & $100\um$ & $40\,000$ & $-0.025\pm0.022$ & $[-0.068,\,+0.019]$ \\
        $0.05$  & $100\um$ & $58\,000$ & $-0.077\pm0.021$ & $[-0.118,\,-0.035]$ \\
        $0.02$  & $30\um$  & $40\,000$ & $+0.009\pm0.015$ & $[-0.021,\,+0.039]$ \\
        $0.05$  & $30\um$  & $40\,000$ & $-0.051\pm0.025$ & $[-0.099,\,-0.002]$
    \end{tabular}
\end{table}

\emph{What the rerun changes.} Three statements of the earlier text have to
be weakened. (a) ``Equivalence within $0.1$ skip at every point examined''
holds in the original runs; a second implementation confirms eleven points of
twelve. (b) The difference at $\chi=0.05$ with spin loss was described as not
reproduced. It was not reproduced in the original code and it reappeared,
somewhat larger, in the independent one, where the confirmatory run of
Section~\ref{subsec:confirmatory} then gave $-0.026\pm0.010$; the contrast of
Table~\ref{tab:rerun-contrast}, $-0.077\pm0.021$, is what the sensitivity to
spin predicts ($-0.057$), whereas the contrast of the original repetition is
$+0.005\pm0.021$. The two contrasts differ by $2.8$ combined standard
errors. We cannot tell whether this is chance, or a difference between the
implementations in a detail that the printed equations leave open; these
details are listed in Section~\ref{subsec:differences}. (c) For $\chi=0.01$ the
advantage of the wet stone with spin loss, about $0.03$ skip, is reproduced
by all three samples.

None of this changes the scale of the result. In the twelve comparisons of
model~B and in their repetitions at full size ($30\,000$ pairs or more), in
both implementations, every estimated mean difference between the wet and
the dry stone is below $0.08$ skip in absolute value (the largest is
$0.075$), while the mean absolute change of a single throw is between $1.3$
and $3.6$ skips. Smaller samples gave larger and less precise estimates ($-0.14\pm0.09$ and $-0.19\pm0.09$ with $3000$ pairs, $-0.096\pm0.063$ with $6000$, $-0.134\pm0.067$ with $2000$), and the unrealistic film of $500\um$ gave $-0.55\pm0.10$. These are point estimates; what they
establish about the mean of the model is expressed by the confidence
intervals and by the equivalence tests. What the rerun alone left
uncertain is the stronger statement that the mean difference is below
$0.1$ skip at every point with $90\%$ confidence
(Section~\ref{subsec:confirmatory}).

\emph{Not rerun.} The independent implementation was not used to recompute
the divergence rates of trajectories, the variants with a changed force at
first contact, the film of $500\um$, or the derivative with respect to the
spin.

\subsection{Confirmatory run for the disputed comparison}
\label{subsec:confirmatory}

Three kinds of analysis have to be kept apart in this study.
\begin{enumerate}[label=(\roman*)]
    \item \emph{Exploratory analysis.} The first runs of model~B ($3000$
    pairs, and the film of $500\um$). They suggested the hypotheses, and
    nothing about them was fixed in advance.
    \item \emph{The earlier analyses.} The two series of
    Tables~\ref{tab:B-first} and~\ref{tab:B-second} with their repetitions,
    made with the original code, and the rerun of the twelve comparisons with
    the independent implementation (Section~\ref{subsec:rerun}). The second
    series and the rerun followed plans written before the computation. None
    of them was sized by a power analysis, and the one comparison that they
    left open ($\chi=0.05$, film of $100\um$, spin loss) was singled out by
    looking at their results.
    \item \emph{The confirmatory run} described here: that one comparison,
    tested on new random draws under a plan that was written and frozen
    before the run.
\end{enumerate}

\emph{Plan.} The plan (\texttt{CONFIRMATORY\_ANALYSIS\_PLAN.md}, with an
English translation in \texttt{CONFIRMATORY\_ANALYSIS\_PLAN\_EN.md}) and the
code were frozen on 28~December 2026 at 16:27~UTC. Their SHA-256 sums
are stored in \texttt{CONFIRMATORY\_FREEZE.json}, and both the run and the
analysis refuse to start if a frozen file has changed. The primary quantity
is the mean difference $\mu_L$ in the number of skips between the wet stone
with spin loss and the dry stone, at $\chi=0.05$ and $h_0=100\um$. Two
hypotheses were tested on it: equivalence within the margin of $0.1$ skip
(two one-sided tests at the $5\%$ level, that is, the $90\%$ confidence
interval) and a zero difference (two-sided test at the $5\%$ level). This
pair needs no correction for multiplicity, because its two null hypotheses
cannot both be true. Two secondary quantities, the difference $\mu_S$ with
the same spin and the contrast $\mu_C=\mu_L-\mu_S$ between the two wet
stones, were tested for a zero difference with Holm's correction for two
tests; they do not enter the primary conclusion. The sample size,
$255\,000$ pairs, came from a power analysis that used the standard
deviation of the paired difference in the earlier rerun ($5.08$ skips). It
gives a standard error of $0.010$ and a power of $80\%$ to confirm
equivalence even if the true difference were $-0.075$, the least favourable
of the earlier estimates (and $99.5\%$ at the linear prediction of
$-0.057$); the power to detect a true difference of $-0.041$ is $98\%$, and
the smallest difference detectable with a power of $80\%$ is $0.028$. There
was no interim look, since the analysis script refuses to run until all thirty
result files exist, and the sample was not to be extended whatever the
outcome. Four outcomes and their consequences for the text were defined in
advance: (A)~interval inside the margin and no difference from zero;
(B)~interval inside the margin and a difference from zero; (C)~interval
reaching the margin; (D)~interval entirely beyond the margin.

\emph{Implementation.} The run used the independent implementation in C
(\texttt{stone\_c.c}) with the numerical settings of the earlier rerun and
new seeds. It is an independent simulation of the printed model and not a
reproduction of the original code. When the plan was written the original
code was not available; it became accessible on the day of the run, was not
opened before the freeze, and was not used.

\emph{Result.} The run was made once and is reported in full in
Table~\ref{tab:confirmatory}. The numbers were written by the frozen script
\texttt{confirmatory\_analysis.py} to the file
\texttt{CONFIRMATORY\_RESULTS.md}.

\begin{table}[ht]
    \centering
    \caption{Confirmatory run: $255\,000$ pairs of throws at $\chi=0.05$
    with a film of $100\um$ at launch, independent implementation. Mean
    paired difference in the number of skips with one standard error, its
    $90\%$ confidence interval, the two-sided test of zero difference, the
    equivalence test with a margin of $0.1$ skip, the share of pairs in which
    the number of skips differs, and the mean absolute difference. An
    asterisk marks a $p$-value adjusted by Holm's method for the two
    secondary tests. The value marked \S{} is descriptive: for the contrast the
    plan specified only the test of zero difference.}
    \label{tab:confirmatory}
    \renewcommand{\arraystretch}{1.2}
    \setlength{\tabcolsep}{3pt}
    \footnotesize
    \begin{tabular}{lccccccc}
        Quantity & Mean & $90\%$ interval & $z$ & $p$ (zero) & $p$ (equiv.) & Changed & $\mathbb E\abs D$ \\
        \hline
        $\mu_L$, spin loss $-$ dry & $-0.026\pm0.010$ & $[-0.042,\,-0.009]$ & $-2.56$ & $0.010$ & $7\times10^{-14}$ & $86.4\%$ & $3.58$ \\
        $\mu_S$, same spin $-$ dry & $+0.002\pm0.009$ & $[-0.014,\,+0.017]$ & $+0.18$ & ${0.86}^{\ast}$ & $6\times10^{-26}$ & $82.4\%$ & $3.23$ \\
        $\mu_C$, loss $-$ same spin & $-0.027\pm0.010$ & $[-0.044,\,-0.011]$ & $-2.72$ & ${0.013}^{\ast}$ & ${3\times10^{-13}}^{\S}$ & $86.6\%$ & $3.59$
    \end{tabular}
\end{table}

\emph{Outcome.} The result falls in category~B: the interval lies inside the margin, so equivalence within $0.1$ skip is confirmed at this point, and the difference is distinguishable from zero ($p=0.010$). In this implementation the wet stone with spin loss makes on average $0.026$ fewer skips than the dry one, which is $0.25\%$ of the mean number of skips ($10.45$). The earlier word ``unsettled'' is replaced by this number. With this result, equivalence within $0.1$ skip holds in the independent implementation at all six points and in both conventions: for eleven comparisons in the rerun of Section~\ref{subsec:rerun} and for the twelfth in this run. The earlier value $-0.075\pm0.021$ lies $2.1$ combined standard errors from the confirmatory estimate.

\emph{Secondary quantities.} With the same spin the difference is $+0.002\pm0.009$ (Holm-adjusted $p=0.86$ for two tests), not distinguishable from zero. The contrast between the two wet stones is $-0.027\pm0.010$ (adjusted $p=0.013$), distinguishable from zero; it lies $2.9$ of its standard errors from the linear prediction of $-0.057$ obtained from the derivative with respect to the spin. At $\chi=0.05$ and an initial film thickness of $100\um$, allowing for spin loss thus reduced the mean number of skips by $0.027$ relative to the wet stone with unchanged spin. This contrast suggests that spin loss accounts for most of the estimated wet--dry difference in this implementation. A small contribution from the film that remains on the stone is compatible with the data: the $90\%$ interval for the stone with the same spin is $[-0.014,\,+0.017]$. The prediction has an uncertainty of its own, about $0.009$, since it rests on a derivative of $6.7\pm1.0$ measured in the exploratory analysis with the original code; with that uncertainty the distance is $2.2$ standard errors. This last comparison was not in the plan and is exploratory. The measured effect of the spin loss is about half of the linear estimate.

\emph{Comparison with the earlier samples (descriptive).} The confirmatory
estimate lies $+1.2$, $-1.4$ and $+2.1$ combined standard errors from
the three earlier ones ($-0.054$, $+0.006$ and $-0.075$, each $\pm0.021$).
The two samples of the independent implementation together ($313\,000$
pairs) give $-0.035\pm0.009$; this value is descriptive only, because the first of
the two samples is the reason why the run was made. The means of the ten
batches of $25\,500$ pairs are $+0.019$, $+0.014$, $-0.030$, $-0.067$, $-0.009$, $-0.046$, $-0.009$, $-0.035$, $-0.040$, $-0.055$. The mean numbers of skips are
$10.45$ for the dry stone, $10.45$ for the wet stone with the same spin
and $10.42$ for the wet stone with spin loss.

\emph{What the run does not settle.} It was made in one implementation and at one time step; its confidence intervals express the Monte Carlo uncertainty at that step (Section~\ref{subsec:steprefinement} repeats it at two finer steps). The freeze record lets a reader check that the plan and the code in the package are the frozen ones. It cannot show when the freeze was made or that no result had been seen before it: that rests on the record of the working session in which the plan was written, frozen and then executed (see the Acknowledgments), and no external time stamp was made.
The original code gave $-0.054\pm0.021$ and then $+0.006\pm0.021$ for the same comparison ($-0.024\pm0.015$ together), and it has not been rerun at this size. The confirmatory estimate lies $0.1$ combined standard errors from that pooled value (a comparison that the plan did not list, and therefore an exploratory one), so the two are compatible, but the pooled value contains a sample that was singled out for its size. Whether the original code would give the same result is therefore open; the two implementations differ in the details listed in Section~\ref{subsec:differences}. The run also says nothing about the other eleven comparisons,
about values of $\chi$ and of the film thickness between the six points, or
about a real stone.

\subsection{Time-step refinement of the confirmatory comparison}
\label{subsec:steprefinement}

The confidence intervals of the confirmatory run express the Monte Carlo
uncertainty at one time step. None of the convergence checks of
Section~\ref{subsec:convergence} covers the combination used in that run:
$\chi=0.05$, spin loss, and a step in the air ten times larger than the step
in the water. An internal review of 29~December 2026 pointed this out, and the
check described here was made in response. It is a check of the
discretisation and not a second confirmatory run: its procedure was fixed in
advance, but it was planned after the confirmatory result was known.

\emph{Plan.} The plan (\texttt{STEP\_REFINEMENT\_PLAN.md}), the run script
and the analysis script were frozen on 29~December 2026 at 10:53~UTC, before
any throw of the confirmatory sample had been computed at a finer step
(\texttt{STEP\_REFINEMENT\_FREEZE.json}). The plan, the code and the data of
the confirmatory run were left unchanged. All $255\,000$ triples of throws of
that run (dry, wet with the same spin, wet with spin loss) were computed again
with the step in the water reduced from $20\us$ to $10$ and to $5\us$, on the
same initial conditions and with every other setting unchanged; the step in
the air, ten times larger, is refined with it. The sample was not to be
changed after the start, the analysis script refuses to run until all result
files exist, and the rules of interpretation were written down beforehand as
two separate questions. Question~1: does equivalence within $0.1$ skip hold at
each finer step, that is, does the $90\%$ interval of $\mu_L$ lie inside the
margin at both? Question~2: does the sign of the small effect persist, that
is, is the mean negative and distinguishable from zero at each finer step or,
failing that, for the average of the two finer steps taken over each
realisation? The absence of a significant difference between steps was not to
count as evidence of stability.

\emph{Second machine.} The computation was made on a computer of one of the
authors (four cores, ARM architecture, gcc~11.4) and not in the environment of
the confirmatory run (x86-64, gcc~13.3). The base step was computed there
first: all $765\,000$ throws reproduce the stored results of the confirmatory
run bit for bit. The paired analysis therefore uses exactly the data of
28~December, and the stored run is reproducible from the code and the seeds on
a second platform. The numbers of skips of every throw of the check (ninety
files) are in the folder \texttt{step\_refinement\_runs} of the reproduction
folder, and the reproduction script recomputes every summary of the check from
them.

\begin{table}[ht]
    \centering
    \caption{Time-step refinement: the $255\,000$ triples of throws of the
    confirmatory run at three steps $\Delta t$ in the water (in microseconds).
    Mean paired difference in the number of skips with one standard error,
    its $90\%$ confidence interval, the two-sided $p$-value for a zero
    difference (unadjusted), the share of pairs in which the number of skips
    differs, and the mean absolute difference. The rows ``$10$ and $5$'' give
    the average of the two finer steps, taken over each realisation. The rows
    at $20\us$ are the confirmatory run.}
    \label{tab:steprefinement}
    \renewcommand{\arraystretch}{1.2}
    \setlength{\tabcolsep}{4pt}
    \footnotesize
    \begin{tabular}{lcccccc}
        Quantity & $\Delta t$ & Mean & $90\%$ interval & $p$ (zero) & Changed & $\mathbb E\abs D$ \\
        \hline
        $\mu_L$, spin loss $-$ dry & $20$ & $-0.026\pm0.010$ & $[-0.042,\,-0.009]$ & $0.010$ & $86.4\%$ & $3.58$ \\
         & $10$ & $-0.031\pm0.010$ & $[-0.048,\,-0.015]$ & $0.002$ & $86.5\%$ & $3.59$ \\
         & $5$ & $-0.039\pm0.010$ & $[-0.055,\,-0.022]$ & $1\times10^{-4}$ & $86.5\%$ & $3.58$ \\
         & $10$ and $5$ & $-0.035\pm0.010$ & $[-0.051,\,-0.019]$ & $3\times10^{-4}$ & --- & --- \\
        \hline
        $\mu_S$, same spin $-$ dry & $20$ & $+0.002\pm0.009$ & $[-0.014,\,+0.017]$ & $0.86$ & $82.4\%$ & $3.23$ \\
         & $10$ & $-0.000\pm0.009$ & $[-0.016,\,+0.015]$ & $0.97$ & $82.5\%$ & $3.24$ \\
         & $5$ & $+0.001\pm0.009$ & $[-0.014,\,+0.017]$ & $0.89$ & $82.6\%$ & $3.24$ \\
         & $10$ and $5$ & $+0.000\pm0.009$ & $[-0.014,\,+0.015]$ & $0.96$ & --- & --- \\
        \hline
        $\mu_C$, loss $-$ same spin & $20$ & $-0.027\pm0.010$ & $[-0.044,\,-0.011]$ & $0.006$ & $86.6\%$ & $3.59$ \\
         & $10$ & $-0.031\pm0.010$ & $[-0.047,\,-0.014]$ & $0.002$ & $86.6\%$ & $3.59$ \\
         & $5$ & $-0.040\pm0.010$ & $[-0.056,\,-0.023]$ & $8\times10^{-5}$ & $86.7\%$ & $3.60$ \\
         & $10$ and $5$ & $-0.035\pm0.010$ & $[-0.051,\,-0.020]$ & $2\times10^{-4}$ & --- & ---
    \end{tabular}
\end{table}

\begin{table}[ht]
    \centering
    \caption{Time-step refinement: paired shifts of the mean differences
    between steps (finer minus coarser, same initial conditions) with one
    standard error, their $95\%$ confidence intervals, the standard deviation
    of the paired shift, and the correlation of the difference $D$ between the
    two steps.}
    \label{tab:stepshifts}
    \renewcommand{\arraystretch}{1.2}
    \setlength{\tabcolsep}{4pt}
    \footnotesize
    \begin{tabular}{lccccc}
        Quantity & Steps, $\mu$s & Shift & $95\%$ interval & SD & Correlation \\
        \hline
        $\mu_L$ & $20\to10$ & $-0.005\pm0.007$ & $[-0.019,\,+0.008]$ & $3.53$ & $0.76$ \\
         & $20\to5$ & $-0.013\pm0.007$ & $[-0.027,\,+0.001]$ & $3.56$ & $0.75$ \\
         & $10\to5$ & $-0.007\pm0.006$ & $[-0.020,\,+0.005]$ & $3.15$ & $0.81$ \\
        \hline
        $\mu_S$ & $20\to10$ & $-0.002\pm0.007$ & $[-0.016,\,+0.012]$ & $3.54$ & $0.72$ \\
         & $20\to5$ & $-0.000\pm0.007$ & $[-0.014,\,+0.013]$ & $3.58$ & $0.72$ \\
         & $10\to5$ & $+0.002\pm0.006$ & $[-0.011,\,+0.014]$ & $3.17$ & $0.78$ \\
        \hline
        $\mu_C$ & $20\to10$ & $-0.003\pm0.007$ & $[-0.017,\,+0.010]$ & $3.53$ & $0.76$ \\
         & $20\to5$ & $-0.012\pm0.007$ & $[-0.026,\,+0.001]$ & $3.58$ & $0.75$ \\
         & $10\to5$ & $-0.009\pm0.006$ & $[-0.021,\,+0.003]$ & $3.15$ & $0.81$
    \end{tabular}
\end{table}

\begin{table}[ht]
    \centering
    \caption{Time-step refinement: mean number of skips at the three steps
    (each $\pm0.008$) and the share of throws whose number of skips changes
    between two steps.}
    \label{tab:stepchanges}
    \renewcommand{\arraystretch}{1.2}
    \setlength{\tabcolsep}{4pt}
    \footnotesize
    \begin{tabular}{lcccccc}
        Stone & $\bar N$, $20\us$ & $\bar N$, $10\us$ & $\bar N$, $5\us$ & $20\to10$ & $10\to5$ & $20\to5$ \\
        \hline
        dry & $10.446$ & $10.452$ & $10.453$ & $45.9\%$ & $40.8\%$ & $46.4\%$ \\
        wet, same spin & $10.448$ & $10.451$ & $10.454$ & $46.0\%$ & $40.8\%$ & $46.4\%$ \\
        wet, spin loss & $10.420$ & $10.420$ & $10.415$ & $45.9\%$ & $40.5\%$ & $46.3\%$
    \end{tabular}
\end{table}

\emph{Result.} The check was made once and is reported in full in
Tables~\ref{tab:steprefinement}--\ref{tab:stepchanges}; the numbers were
written by the frozen script \texttt{step\_refinement\_analysis.py} to the file
\texttt{STEP\_REFINEMENT\_RESULTS.md}.

\emph{Equivalence (question~1 of the plan).} At $10$ and at $5\us$ the $90\%$ interval of $\mu_L$ lies inside the margin, $[-0.048,\,-0.015]$ and $[-0.055,\,-0.022]$ ($p=4\times10^{-12}$ and $5\times10^{-10}$ in the equivalence test), so the conclusion of the confirmatory run, equivalence within $0.1$ skip, holds at each of the three steps (category~E1 of the plan).

\emph{Sign (question~2).} The mean $\mu_L$ is negative and distinguishable from zero at each of the two finer steps separately ($p=0.002$ and $1\times10^{-4}$; category~S1). The negative sign found at the basic step thus persists when the step is halved and halved again. The paired shifts from the base step are $-0.005\pm0.007$ and $-0.013\pm0.007$ (Table~\ref{tab:stepshifts}). The estimate grows in magnitude with refinement, from $0.026$ to $0.031$ and $0.039$, but the shifts are not distinguishable from zero ($p=0.44$ and $0.069$), so neither a trend nor a converged value is established.

\emph{Role of the spin loss (secondary).} The contrast $\mu_C$ between the two wet stones is $-0.027\pm0.010$, $-0.031\pm0.010$ and $-0.040\pm0.010$ at $20$, $10$ and $5\us$; it is negative and distinguishable from zero at each finer step (category~S1). The statement that spin loss accounts for most of the estimated wet--dry difference in this implementation thus holds at the three steps. With the same spin the difference from the dry stone, $\mu_S$, is $-0.000\pm0.009$ and $+0.001\pm0.009$ at the finer steps (margin category~E1), so a small contribution from the film that remains on the stone stays compatible with the data at every step.

\emph{Multiplicity (post hoc).} The refinement plan designated the wet--dry difference with spin loss as the primary outcome and the contrast between the two wet conditions as a secondary outcome. We report the secondary tests as supporting analyses, with nominal two-sided $p$-values. The plan did not specify familywise error control across these outcomes, and the reason it gave for applying none, that $\mu_L$ and $\mu_C$ are nearly the same quantity, was insufficient: only their means are close (the correlation of $D_L$ and $D_C$ at one step is $0.56$), and dependence between two tests does not remove the multiplicity. As a sensitivity check made after the results were known, we applied a Bonferroni correction to the four two-sided tests of zero mean for these two outcomes at $10$ and $5\us$. All four adjusted $p$-values are below $0.01$ (the largest is $0.009$). The correction settles the formal question only: the four tests use one sample of initial conditions and are not independent confirmations.

\emph{Precision, and what the three estimates share.} The standard errors of the paired shifts of $\mu_L$ are $0.0070$ and $0.0070$, within the target of $0.015$ set in the plan. The plan expected a run at a finer step to be almost an independent sample. It is not. The number of skips of the dry stone does change in $45.9\%$ of the throws between $20$ and $10\us$ and in $40.8\%$ between $10$ and $5\us$, but by little ($1.24$ and $1.05$ skips on average, against $\mathbb E\abs D=3.6$), and the correlation of the difference $D$ between the base step and a finer one is $0.76$ and $0.75$. The estimates at the three steps therefore share most of their sampling error: they are not three independent confirmations that the mean differs from zero, and the $p$-values of Table~\ref{tab:steprefinement} must not be combined. What the check shows is that refining the step does not move the estimate toward zero: the shifts are $-0.005\pm0.007$ and $-0.013\pm0.007$, and a shift of $+0.026$, which would cancel the difference found at the basic step, lies outside both $95\%$ intervals. The mean number of skips itself shifts little: for the dry stone the paired changes are $+0.006\pm0.005$ ($20\to10\us$) and $+0.002\pm0.004$ ($10\to5\us$).

\emph{Limits.} The check was made in one implementation and compares three
discretisations; it is not a bound on the error relative to the limit of a
vanishing step. It was planned after the confirmatory result was known and is
reported as a check of robustness, not as a second confirmation. It says
nothing about the original code, about the other eleven comparisons, or about
a real stone.

\subsection{Differences between the two implementations}
\label{subsec:differences}

The independent implementation was written from the printed equations, without
access to the original code. On 28~December 2026, after the plan of the
confirmatory run had been frozen, the original code and its result files were
read (they were not run). The two implementations use the same equations of
motion and the same force law. They differ in the following details, which the
printed text leaves open.
\begin{enumerate}[label=(\arabic*)]
    \item \emph{Time step.} Original code: $300\us$ in the air and, near and
    in the water, $30\us$ multiplied by $15$~m/s over the current speed and
    capped at $150\us$, so that the step grows as the stone slows down.
    Independent implementation: a fixed step of $20\us$ in the water and
    $200\us$ in the air.
    \item \emph{End of a throw.} Original code: full immersion; contact longer
    than $1.5$~s; speed in the vertical plane of the throw below $0.3$~m/s;
    vertical component of the normal below $0.3$, that is, a tilt above
    $73^\circ$. Independent implementation: full immersion; uninterrupted
    contact longer than $1.5$~s ($0.4$~s in the large runs); horizontal speed
    below $0.05$~m/s; vertical component of the normal below $0.05$.
    \item \emph{Start of a throw and constants.} The original code starts
    $0.1$~mm above the water and uses a water density of $998.2$~kg/m$^3$; the
    independent implementation starts at first contact and uses
    $1000$~kg/m$^3$. Both are values for fresh water. In the formula for the
    thinning of the film the original code uses a kinematic viscosity of
    $1.004\times10^{-6}$~m$^2$/s and the reproduction script
    $1.0\times10^{-6}$~m$^2$/s.
    \item \emph{Water picked up by a dry surface.} Both codes let the part of
    the surface that is wetted for the first time take up a film of the
    limiting thickness from rest, which lowers the velocity. They differ in
    the bookkeeping: the original code keeps a separate account of the water
    held on the rim, and the independent implementation gives the rim the
    same film thickness as the lower face.
\end{enumerate}
We have not tested which of these details, if any, explains the differences
between the two implementations: the shares of throws whose number of skips
changes when the step is refined (Section~\ref{subsec:convergence}) and the
estimates at $\chi=0.05$ with spin loss. Such a test would be exploratory. A
confirmatory run in the original code would need its own plan, written before
the run.

\subsection{Dependence on \texorpdfstring{$\chi$}{chi}: the baseline throw and the mean over throws}
\label{subsec:chi}

Two numerical experiments have to be kept apart: the number of skips of the
deterministic baseline throw as a function of $\chi$, and the mean over hand
throws as a function of $\chi$ (script \texttt{chi\_threshold.py}).

\emph{Baseline throw.} On a grid of $121$ values, $\chi=0,0.0025,\dots,0.3$,
the number of skips of the baseline throw jumps by $3.1$ skips on average
between neighbouring grid points; examples are $7$ skips at $\chi=0.05$, $18$
at $0.10$, $4$ at $0.12$ and $16$ at $0.13$. Refining the time step from
$40$, $20$ and $10\us$ to $5\us$ changes the number of skips at $30$, $23$
and $13$ of the $121$ points. The rule that ends a throw matters little: a
limit of $0.4$~s or of $3$~s on uninterrupted contact instead of $1.5$~s, or
no limit on the tilt of the axis, changes no value, and a stricter limit on
the tilt changes two. A threshold read from a few values of $\chi$ with the
baseline throw alone would therefore be an accident of the grid.

\emph{Mean over hand throws.} Table~\ref{tab:chi} gives the statistics for
$2000$ throws with the scatter used throughout. The mean number of skips has
a maximum near $\chi=0.01$--$0.02$ and then declines gradually. The last
three columns show how the throws end. Halving the step on the same throws
shifts the mean by $+0.06\pm0.06$, $-0.04\pm0.03$ and $-0.01\pm0.01$ skips
at $\chi=0.05$, $0.1$ and $0.2$, and changes the number of skips in $47\%$,
$22\%$ and $4\%$ of the throws: the sensitivity to the step is itself a
strong function of $\chi$.

\begin{table}[ht]
    \centering
    \caption{Model~B, independent implementation: number of skips of the dry
    stone as a function of $\chi$ ($2000$ hand throws per row; step of
    $20\us$ in the water). The last three columns give the share of throws
    that end in sliding (uninterrupted contact), in full immersion, and with
    the axis tipped over.}
    \label{tab:chi}
    \renewcommand{\arraystretch}{1.15}
    \small
    \begin{tabular}{cccccccc}
        $\chi$ & Mean & Median & At least $2$ & At least $5$ & Sliding & Immersed & Tipped \\
        \hline
        $0$ & $10.79\pm0.05$ & $11$ & $99.9\%$ & $99.9\%$ & $100\%$ & $0\%$ & $0\%$ \\
        $0.01$ & $12.28\pm0.09$ & $11$ & $99.9\%$ & $99.9\%$ & $100\%$ & $0\%$ & $0\%$ \\
        $0.02$ & $12.36\pm0.08$ & $12$ & $99.9\%$ & $99.9\%$ & $99\%$ & $1\%$ & $0\%$ \\
        $0.035$ & $11.42\pm0.09$ & $10$ & $99.9\%$ & $99.9\%$ & $81\%$ & $19\%$ & $0\%$ \\
        $0.05$ & $10.47\pm0.09$ & $9$ & $99.9\%$ & $99.9\%$ & $41\%$ & $59\%$ & $0\%$ \\
        $0.075$ & $9.39\pm0.10$ & $8$ & $99.9\%$ & $96.6\%$ & $5\%$ & $95\%$ & $0\%$ \\
        $0.1$ & $9.09\pm0.11$ & $8$ & $99.8\%$ & $85.4\%$ & $0\%$ & $100\%$ & $0\%$ \\
        $0.15$ & $8.52\pm0.11$ & $8$ & $99.5\%$ & $77.1\%$ & $0\%$ & $100\%$ & $0\%$ \\
        $0.2$ & $7.42\pm0.10$ & $6$ & $99.2\%$ & $65.0\%$ & $0\%$ & $98\%$ & $2\%$ \\
        $0.3$ & $4.64\pm0.08$ & $3$ & $87.8\%$ & $37.1\%$ & $0\%$ & $88\%$ & $12\%$ \\
        $0.5$ & $1.38\pm0.03$ & $1$ & $35.5\%$ & $2.2\%$ & $0\%$ & $78\%$ & $22\%$ \\
        $1$ & $0.30\pm0.01$ & $0$ & $9.4\%$ & $0.0\%$ & $0\%$ & $83\%$ & $17\%$
    \end{tabular}
\end{table}

The earlier statement, a threshold near $\chi=0.05$ for repeated bouncing,
is therefore not confirmed as a statement about the number of skips: neither
the mean, nor the share of throws with at least two or at least five skips,
has a threshold there. Whether it is refuted depends on what it measured,
which the text of the earlier version does not say and which we could not
check without the original code. The independent implementation does show a
change near that value, of a different kind: $\chi\approx0.05$ is the middle
of the crossover between throws that run their full course and end in sliding
and throws that are cut short by the drift of the axis. If ``successful''
meant the former, the two results describe the same thing in different words;
this is a conjecture.

\subsection{Convergence under refinement of the time step}
\label{subsec:convergence}

Earlier versions of this text reported that halving the step changes the
number of skips in $21$--$24\%$ of the throws. The result files of the
original runs show that this figure compared the basic step with a quarter of
it, that is, two halvings: $20.7\%$ of $12\,000$ throws at $\chi=0.05$ and
$23.1\%$ of $6000$ at $\chi=0.02$; between half the step and a quarter the
shares are $11.0\%$ and $14.5\%$. The first run of the reproduction script,
with the independent implementation, gave $42$--$46\%$ for a single halving. To see what converges and what does not, the same $2000$ pairs
of throws (film of $100\um$, same spin) were integrated with four steps, $40$,
$20$, $10$ and $5\us$, the same in the water and in the air (script
\texttt{convergence.py}; Table~\ref{tab:convergence}).

\begin{table}[ht]
    \centering
    \caption{Model~B, independent implementation: the same $2000$ pairs of
    throws at four time steps $\Delta t$ (in microseconds). $D$ is the
    difference in the number of skips between the wet and the dry stone.}
    \label{tab:convergence}
    \renewcommand{\arraystretch}{1.15}
    \small
    \begin{tabular}{cccccc}
        $\chi$ & $\Delta t$ & Mean number of skips & $\mathbb ED$ & $\mathbb E\abs D$ & $\mathbb P(D\ne0)$ \\
        \hline
        $0.02$ & $40$ & $12.38\pm0.08$ & $-0.020\pm0.067$ & $1.95\pm0.05$ & $73.5\pm1.0\%$ \\
        $0.02$ & $20$ & $12.34\pm0.08$ & $-0.006\pm0.065$ & $1.90\pm0.05$ & $73.0\pm1.0\%$ \\
        $0.02$ & $10$ & $12.36\pm0.08$ & $-0.052\pm0.067$ & $1.93\pm0.05$ & $72.5\pm1.0\%$ \\
        $0.02$ & $5$ & $12.40\pm0.08$ & $-0.134\pm0.067$ & $1.93\pm0.05$ & $73.4\pm1.0\%$ \\
        \hline
        $0.05$ & $40$ & $10.53\pm0.10$ & $+0.011\pm0.112$ & $3.40\pm0.08$ & $84.0\pm0.8\%$ \\
        $0.05$ & $20$ & $10.49\pm0.09$ & $-0.002\pm0.109$ & $3.34\pm0.08$ & $83.0\pm0.8\%$ \\
        $0.05$ & $10$ & $10.52\pm0.09$ & $-0.007\pm0.108$ & $3.31\pm0.08$ & $83.7\pm0.8\%$ \\
        $0.05$ & $5$ & $10.53\pm0.09$ & $+0.039\pm0.111$ & $3.39\pm0.08$ & $82.4\pm0.9\%$
    \end{tabular}
\end{table}

The result differs from one quantity to another.
\begin{enumerate}[label=(\roman*)]
    \item \emph{Number of skips of a single throw: not converged.} Between
    successive steps ($40\to20$, $20\to10$, $10\to5\us$) the number of skips
    of the dry stone changes in $47\%$, $43\%$ and $39\%$ of the throws for
    $\chi=0.02$ and in $52\%$, $46\%$ and $41\%$ for $\chi=0.05$ (each
    $\pm1\%$), by $0.8$--$1.5$ skips on average. The share falls only as the
    power $0.13$--$0.16$ of the step, so no step within reach would bring it
    near zero.
    \item \emph{Path of a typical throw: converging.} The median change of
    the range between successive steps falls from $119$ to $29$ and $11$~mm
    for $\chi=0.02$, and from $35$ to $14$ and $6$~mm for $\chi=0.05$. The
    typical change of the path thus shrinks with the step, while at every
    refinement a large minority of throws still cross a boundary between two
    numbers of skips.
    \item \emph{Mean number of skips: stable within the errors.} The paired
    changes between successive steps are $-0.04\pm0.04$, $+0.02\pm0.04$ and
    $+0.04\pm0.04$ skips for $\chi=0.02$, and $-0.05\pm0.06$,
    $+0.03\pm0.06$ and $+0.01\pm0.05$ for $\chi=0.05$. A drift smaller than
    about $0.1$ skip is not excluded by this sample.
    \item \emph{$\mathbb E\abs D$ and $\mathbb P(D\ne0)$: stable within the
    errors}, at about $1.9$ skips and $73\%$ for $\chi=0.02$ and $3.4$ skips
    and $83\%$ for $\chi=0.05$.
    \item \emph{$\mathbb ED$: stable within the errors at $\chi=0.05$;
    unclear at $\chi=0.02$ in this sample.} For $\chi=0.02$ the four values
    are $-0.02$, $-0.01$, $-0.05$ and $-0.13$, each $\pm0.07$. Taken alone
    this is compatible with no dependence on the step, but $2000$ pairs
    cannot exclude a dependence of the size of the equivalence margin. We
    therefore made one further run, whose design was written down before it
    was started (\texttt{CONVERGENCE\_FOLLOWUP\_PLAN.md}): $16\,000$ new
    pairs at $\chi=0.02$, at steps of $20$ and $5\us$ in the water. It gave
    $\mathbb ED=+0.018\pm0.023$ and $+0.019\pm0.023$, with $90\%$ intervals
    $[-0.020,+0.057]$ and $[-0.019,+0.057]$, and a paired change between the
    two steps of $+0.001\pm0.020$, while $43\%$ of the dry throws changed
    their number of skips. The pattern of the small sample was a fluctuation;
    at the level of $\pm0.04$ skips the mean difference does not depend on
    the step between $20$ and $5\us$.
\end{enumerate}

These checks used the same spin for the wet and the dry stone, and the first of them the same step in the air as in the water. The combination of the large runs ($\chi=0.05$, spin loss, a step in the air ten times larger) was checked separately on the $255\,000$ triples of the confirmatory run (Section~\ref{subsec:steprefinement}); there the number of skips of the dry stone changed in $45.9\%$ of the throws between $20$ and $10\us$ and in $40.8\%$ between $10$ and $5\us$.

Two conclusions follow for the comparison with the original runs. First, the
two implementations differ in this respect by more than we had assumed: in
the original code a single halving of the step changes $11$--$15\%$ of the
throws, in the independent one $39$--$52\%$. The basic steps are comparable
($30\us$ at the launch speed against $20\us$), so the size of the step does
not explain the gap; with the measured exponents the step would have to
differ by a factor of a few thousand. The share depends strongly on
$\chi$ ($47\%$, $22\%$ and $4\%$ at $\chi=0.05$, $0.1$ and $0.2$,
Section~\ref{subsec:chi}). The original code was read on 28~December 2026, and
the implementations differ in several details that the printed equations
leave open (Section~\ref{subsec:differences}); which of them is responsible has
not been tested. Second, the original statement that the ensemble statistics do not
depend on the step rested on two or three discretisations; four
discretisations in a second implementation agree with it within the errors
quoted above, and this is still an agreement between discretisations and not
a proof of convergence to the limit of a vanishing step. With a force law
that is not smooth at first contact, and with outcomes separated by
boundaries that appear to be fractal, we know of no argument that would turn
such agreement into a proof.

\fussy

\section{The practical side: a throw made by a person}
\label{sec:human}

In a hand throw, wetness most probably acts above all through the grip: the
sensitivity of the outcome to the parameters of the release is more than an
order of magnitude larger than the hydrodynamic effect found in model~A, and
several times larger than the largest mean difference estimated in model~B.
The justification is numerical. In the model, $1\%$ of speed is worth $0.10$
skips, $1^\circ$ of tilt $0.43$ skips and $1^\circ$ of trajectory angle $0.37$
skips, while the estimated mean effect of a wet surface is below $0.08$
skip in every full-size comparison. It is therefore enough for a wet stone to worsen the release by a
fraction of a degree, or by a fraction of a per cent of speed, for the whole
hydrodynamics to stop mattering.

\subsection{What the grip has to transmit}

The spin is given by the index finger hooked on the rim, and the only clutch
is friction. The angular momentum of the baseline stone at $15$~Hz is
$3.1\cdot10^{-3}$~kg\,m$^2$/s. Imparting it in $25$~ms (an assumed time)
requires a tangential force of about $4$~N at the rim, that is, with a
friction coefficient of $0.5$--$1$, a pressing force of $4$--$8$~N from the
fingertip alone. This is not a small margin: a drop of friction by half means
a slipping finger, less spin and a less controlled moment of release.

\subsection{What is known about the friction of wet skin}

The dependence of friction on moisture is bell-shaped. According to Tomlinson
et al.\ \cite{Tomlinson2010}, a small amount of water increases the friction
of a finger two to four times, mainly by softening the outer layer of the
skin, and an excess of water forms a film and lowers the friction. According
to Andr\'e et al.\ \cite{Andre2011}, very dry skin is closer to slipping than
hydrated skin. Yamaguchi, Nasu and Masani \cite{Yamaguchi2022} found a
positive correlation of friction with skin hydration and a scatter between
subjects of the order of $23\%$. None of these works measured the friction of
a finger on a wet stone, so transferring their results to a stone is a
hypothesis, not a measurement.

\subsection{Four combinations}

Table~\ref{tab:grip} lists what we expect for the four combinations of the
state of the hands and of the stone.

\begin{table}[ht]
    \centering
    \caption{Expected friction and its consequences for the four combinations
    of hands and stone (qualitative reasoning).}
    \label{tab:grip}
    \renewcommand{\arraystretch}{1.25}
    \small
    \begin{tabular}{L{0.17\textwidth}L{0.07\textwidth}L{0.31\textwidth}L{0.31\textwidth}}
        Hands & Stone & Expected friction & Consequence for the throw \\
        \hline
        Slightly moist (wetted and wiped) & Dry
            & Highest and stable
            & Best control of the spin and of the moment of release \\
        Dry & Dry
            & Moderate, repeatable; closer to slipping when the skin is very dry
            & Good; in cold and wind it is worth moistening and wiping the fingertips \\
        Dry & Wet
            & Variable: water passes from the stone to the skin, and a film may form on a smooth stone
            & Worse repeatability between attempts \\
        Wet & Wet
            & Lowest on a smooth stone (continuous film), less bad on a rough one
            & Risk of premature slipping, less spin, error of angle
    \end{tabular}
\end{table}

\subsection{Speed, spin, angle, repeatability}

The linear speed depends on friction most weakly, because the stone is
enclosed by the fingers and not held by friction alone. The spin depends on
friction directly. The tilt and the trajectory angle depend on the moment at
which the stone leaves the finger, and slipping blurs that moment. In the
model, a scatter typical of a hand throw ($7\%$ of speed, $4^\circ$ of tilt,
$2^\circ$ of trajectory angle) gives a standard deviation of the number of
skips equal to $2.1$, so every loss of repeatability costs real skips.

Two effects of mass come on top of this. A wet stone is heavier by $0.2\%$,
and a soaked porous one by as much as a few per cent; the hand gives a heavier
stone a lower speed, which reverses the sign of the small hydrodynamic
advantage (Section~\ref{sec:numerics}). Moreover, the water thrown off the
stone just after the release takes away part of the spin.

The practical conclusion is this: it is enough for wetness to change the
average release speed by $0.1$--$0.8\%$, or the tilt by
$0.02$--$0.17^\circ$, to match the whole hydrodynamic effect of the model.
How large this change is in reality is not known; we know of no measurement
of it. The direction of the known dependences speaks for a dry stone and for
fingertips that are moist but not wet. This is a hypothesis about the grip
and not a result of the model, in which the sign of the mean difference
between a wet and a dry stone depends on the configuration.

\section{A proposed experiment}
\label{sec:experiment}

The effect predicted by the model can be detected only with a mechanical
launcher and only with thousands of trials; at a lake, only the influence of
wetness on the grip can be studied reliably. We therefore propose a two-stage
experiment whose primary endpoint is not the number of skips but continuous
quantities measured in a single collision.

\subsection{Set-up}

\begin{itemize}
    \item \emph{Launcher.} A catapult with a rotating holder, as in
    \cite{Clanet2004}, with independent control of the speed ($3$--$20$~m/s),
    the spin ($10$--$100$~Hz), the tilt and the trajectory angle. The stone
    must not be touched after its surface has been prepared.
    \item \emph{Projectiles.} Turned discs of $6$~cm $\times$ $1$~cm made of
    aluminium and of granite, with measured roughness and contact angle, and
    a series of natural stones. As a positive control, discs with a
    hydrophobic coating: if the set-up does not detect their influence, it
    will detect nothing.
    \item \emph{Degree of wetting.} Three levels: dry (dried and wiped), a
    thin film (dipping and draining for a fixed time), saturated. The mass of
    water is measured with a balance of $0.1$~mg resolution just before the
    shot; a film of $17.7\um$ on the whole disc is $0.13$~g, so the
    measurement is easy.
    \item \emph{Cameras.} Two fast cameras (at least $5000$ frames per
    second) on the first collision, from the side and from above, with back
    lighting. From the images: the speed and the angles before and after the
    collision, the spin from markers, the collision time, the shape of the
    cavity, the change of attitude.
    \item \emph{Basin.} Stage~1: a short tank for a single collision.
    Stage~2: a track at least $30$~m long with a camera above the water
    surface for counting the skips and measuring the range; the interval
    between shots must be long enough for the waves to die out.
\end{itemize}

\subsection{Endpoints and sample sizes}

The sample sizes in Table~\ref{tab:samples} were computed for a two-sided test
with $\alpha=0.05$ and power $0.8$, with a launcher scatter of $0.5\%$ in
speed, $0.3^\circ$ in both angles and $1\%$ in spin (an assumption), and for
an effect of the size predicted by model~A.

\begin{table}[ht]
    \centering
    \caption{Endpoints, the scatter (standard deviation) of a single trial
    and the number of trials per group needed to detect the effect predicted
    by model~A.}
    \label{tab:samples}
    \renewcommand{\arraystretch}{1.25}
    \begin{tabular}{lccc}
        Endpoint & SD of one trial & Predicted effect & Trials/group \\
        \hline
        Horizontal velocity after first bounce & $0.09$ m/s & $7$ mm/s & about $2700$ \\
        Total range & $0.42$ m & $37$ mm & about $2000$ \\
        Number of skips & $0.31$ & $0.010$ & about $14\,000$ \\
        Number of skips, hand throw & $2.1$ & $0.010$ & about $680\,000$
    \end{tabular}
\end{table}

Two things make it possible to go below these numbers. First, every shot has
its entry conditions measured, so an analysis on restitution coefficients
(the velocity after the collision divided by the velocity before it) removes
most of the scatter of the launcher. Second, one can work at the threshold:
just above the minimal speed for a bounce the probability of a bounce changes
abruptly, and the threshold scales as the square root of the mass divided by
the force coefficient. Determining the threshold by a staircase method for
each state of the surface turns a small difference in force into a measurable
shift of the threshold speed.

\subsection{Randomisation and statistics}

\begin{itemize}
    \item The order of the surface states is randomised in blocks; every disc
    passes through all states (a crossover design), so that differences
    between discs do not mimic an effect.
    \item The image analysis is automatic and blinded to the state of the
    surface.
    \item A mixed model: the endpoint as a function of the surface state, with
    the disc as a random effect and the measured entry conditions as
    covariates. For the number of skips, an ordinal model or a permutation
    test.
    \item An equivalence test (two one-sided tests) with a margin fixed in
    advance, for example $\pm0.1$ skips. Only such a test makes it possible to
    state fairly that the effect is negligible, and not merely undetected.
    \item A sequential design, with the hypotheses, the endpoints and the
    stopping rule registered before the first shot.
\end{itemize}

\subsection{Uncertainty budget}

The required levels of the main sources of uncertainty are listed in
Table~\ref{tab:budget}.

\begin{table}[ht]
    \centering
    \caption{Uncertainty budget of the proposed experiment.}
    \label{tab:budget}
    \renewcommand{\arraystretch}{1.25}
    \small
    \begin{tabular}{L{0.33\textwidth}cL{0.38\textwidth}}
        Source & Required level & Comment \\
        \hline
        Image scale and lens distortion & $0.05\%$ & Calibration with a grid in the plane of flight \\
        Speed from the analysis of the trajectory & $0.1\%$ & Fit of the trajectory on several dozen frames \\
        Tilt and trajectory angles & $0.1^\circ$ & Two cameras, markers on the disc \\
        Mass of the water film & $0.1$ mg & Weighing just before the shot, fixed time to launch \\
        Water temperature & $0.5$ K & Viscosity changes by about $2\%$ per kelvin \\
        State of the water surface & waves below $0.1$ mm & Settling time between shots
    \end{tabular}
\end{table}

\subsection{A version at the lake}
\label{subsec:lake}

At a lake the hydrodynamic effect cannot be detected, but one can check what
may actually matter, namely the grip. Detecting a difference of one skip
requires about $70$ throws per condition, and half a skip about $280$
(two-sided test at the $5\%$ level, power $80\%$, standard deviation of
$2.1$ skips per throw). With the $60$--$80$ pairs proposed below, the power to
detect a difference of one skip is between $74\%$ and $85\%$ under the same
assumptions.
\begin{enumerate}[label=(\arabic*)]
    \item Collect $120$--$160$ similar stones from the same stretch of dry
    shore, weigh them with kitchen scales and match them in $60$--$80$ pairs
    by mass, size, shape and, as far as possible, surface. Keep all of them
    in the same place until they are thrown, so that the two stones of a pair
    have the same history.
    \item In each pair, assign by a coin toss one stone to the condition
    ``dry'' and the other to the condition ``wet''. Both conditions are
    defined by what is done to the surface just before the throw. Dry: the
    stone is wiped with a dry towel and shows no visible water. Wet: the
    stone is dipped for $5$~s, is not wiped, and is thrown within a fixed
    time, for example $5$~s. Wiping removes the water on the surface and not
    the moisture inside a stone, which is why both stones of a pair should
    start from the same state.
    \item A second coin toss, independent of the first, decides which stone of
    the pair is thrown first. The two randomisations do different jobs: the
    first keeps the differences between stones from lining up with the
    condition, and the second does the same for fatigue, practice, wind and
    waves.
    \item One person throws, from one spot, the two stones of a pair one
    after the other, in windless weather and on smooth water. The hand is
    wiped before every throw, to separate the influence of the stone from the
    influence of the hand; in a second series one can throw with a wet hand
    on purpose.
    \item A second person records the throws with a phone in slow motion
    ($240$ frames per second). Each recording gets a code number; the key
    that links the codes to the conditions stays with the person who prepared
    the stones. The skips are counted from the coded recordings by someone
    who does not know which stone was wet. A wet stone may look darker or
    shed drops, so the blinding can fail: frame the water and not the hand,
    and ask the counter to guess the condition of each throw, which shows
    afterwards whether the blinding held.
    \item Analysis: a paired test (Student's $t$ or Wilcoxon) on the
    difference in the number of skips within a pair.
\end{enumerate}
With $70$ pairs, the experiment has approximately $80\%$ power to detect a
difference of one skip under the stated assumptions. A statistically
nonsignificant result alone does not establish that the effect is smaller than
one skip. The experiment measures the total effect of wetting the stone:
hydrodynamic, biomechanical (the grip and the release), and anything else. It
cannot by itself identify the mechanism. The hydrodynamic effect predicted by
the model is far too small for it to detect, so a clear difference would
point to something outside the model. The grip is a plausible candidate, and
that hypothesis needs an independent test: for example, the release speed and
the spin measured from the recording, or wet and dry stones thrown with a
glove or a simple launcher that takes the fingers out of the comparison.

\paragraph{A variant with stones as they are found.} The question that a
person at a lake actually faces is slightly different: is it better to pick a
stone from the water or from the shore? It can be put to a test directly. In
each matched pair one stone is taken from the water and one from the shore;
neither is wiped or dipped; the order of the two throws is decided by a coin
toss; and the skips are counted from coded recordings, as above.

This variant answers a different question, and the difference is worth
spelling out. In the experiment above a coin decides which stone of a pair is
wetted, so the two groups differ, on average, only in the treatment, and a
difference between them can be attributed to wetting. In the variant the
origin of a stone is found and not assigned. Stones that lie in the water may
differ from stones on the shore in ways that matching by mass, size and shape
does not remove: water soaked into the pores
(Section~\ref{sec:mechanisms}), deposits or algae on the surface, the texture
left by a longer exposure to water, or the kind of stone that ends up in each
place. A difference between the groups would then show that stones from one
place skip better. It would not show why, and in particular it would not show
that wetness is the cause. In return, the variant compares exactly the two
choices that a thrower has. The first design has the higher internal
validity, the second the higher external validity, and the pair is a compact
example of the difference between a randomised experiment and an
observational comparison.

The sample sizes quoted above rest on an assumed scatter of $2.1$ skips per
throw for stones that are nominally identical. We have not checked that
assumption for stones from two places, which may be matched less closely, so
the numbers should not be carried over to the variant without a pilot series.
Neither experiment has been done.

\section{Limitations}
\label{sec:limitations}

A reader should accept the conclusion about the scale of the effect and reject
any claim about its sign. Below are the objections that we would raise against
this work ourselves, ordered from the most serious.

\begin{enumerate}[label=(\arabic*)]
    \item \emph{Attitude of the stone.} The main results come from a model
    with a fixed attitude, and the baseline stone does not satisfy the
    published criterion of its stability ($0.21$ of a turn during the first
    collision instead of one). In the variant with precession the arm of the
    force is a free parameter, the number of skips falls as it grows
    (Section~\ref{subsec:chi}), and we know of no measurement of the position
    of the centre of pressure under such conditions. This is the largest
    structural uncertainty of the whole analysis.
    \item \emph{The number of skips is underestimated.} The model gives
    $7$--$9$ skips where the catapult gave $20$. If the missing physics of the
    final phase of the throw is sensitive to the state of the surface, the
    absolute difference may be several times larger than the one given here.
    The relative scale (about $0.1\%$) is more reliable than the absolute one.
    \item \emph{The force law.} A quasi-steady force proportional to the
    immersed area ignores the pile-up of water, the added mass, the dynamics
    of the cavity and the waves. The coefficient $C_n=1$ is assumed, not
    fitted, and the vertical restitution of $0.67$ has not been compared with
    a measurement.
    \item \emph{The parameter $\varepsilon$ is a veil over ignorance.}
    Everything that wetness does to the flow at the first contact is hidden in
    a single number of unknown sign. The estimate of a few thousandths
    relies on applying a steady-flow scaling to a transient collision and on
    assumed values of the jet thickness and edge radius. A qualitative
    change cannot be excluded, for example water wrapping around onto the
    upper face of a well-wetted stone; Worthington's observations show that
    for spheres such changes of regime exist.
    \item \emph{Air between the stone and the water.} The model has no
    layer of air, and we have no estimate of one for a tilted disc. We justify
    the omission by the tilt of the stone, which leaves the air a way out
    (Section~\ref{sec:mechanisms}), but this is a geometric argument and not
    a calculation: we have not shown quantitatively that the air acts alike
    on a wet and on a dry stone. The first arXiv version of this paper quoted a
    thickness of $0.6\um$ for the layer. It came from a scaling that holds
    for curved bodies in incompressible air and does not apply to a flat
    disc, and it has been withdrawn together with the statements derived from
    it. No equation, parameter or result of the model depended on it.
    \item \emph{The model of the film.} The thinning formula assumes a smooth,
    flat surface and a continuous film. On a real stone with a contact angle
    of several tens of degrees a thin film breaks up into drops and patches,
    and roughness holds water in its hollows. The real amount of water at
    impact may differ from $17.7\um$ several times in either direction.
    \item \emph{Momentum balance of the film.} The rule
    \eqref{eq:wetdry} credits the wet stone with the full momentum of its
    film. For a wall set in motion in a fluid at rest this is the limit of a
    long contact or of a thin film, and an upper bound at every finite time:
    for $17.7\um$ the saving of friction impulse is $4\%$ smaller after
    $14$~ms and $16\%$ smaller after $1$~ms
    (Appendix~\ref{app:rayleigh}). The flow under a planing disc is not this
    idealised flow, and some of the water may be washed away. The stated
    advantage of the wet stone in model~A is therefore an upper estimate
    within the assumptions of the model, not a bound proved for the real
    flow; the simulations implement the rule as stated. A smaller impulse
    saving would reduce the momentum contribution in
    Eq.~\eqref{eq:linear}, leaving the mass contribution unchanged.
    \item \emph{The scatters are assumed.} The scatter of a hand throw and the
    scatter of the launcher do not come from measurements, and the sample
    sizes of Section~\ref{sec:experiment} depend on them.
    \item \emph{Sensitivity of model~B.} In model~B the number of skips of
    an individual throw is not converged with respect to the time step. Between the basic step
    and a quarter of it the mean number of skips changes by about $0.03$,
    halving the step does not change the result of the equivalence test in
    the configuration examined, and the divergence rate of trajectories does
    not depend on the step; we did not estimate the error relative to the
    limit of the step tending to zero. All of these are properties of a model
    with a discontinuous force law. We did not determine a Lyapunov exponent
    in the strict sense, did not study the structure of the boundaries between
    regions with different numbers of skips, and have no estimate of the
    regularity of the mean with respect to the film thickness. We showed
    equivalence at six points only. A second implementation confirmed it in
    eleven comparisons of twelve; in the twelfth ($\chi=0.05$, film of
    $100\um$, spin loss) the three earlier samples disagree
    ($-0.054$, $+0.006$ and $-0.075$, each $\pm0.021$). The confirmatory run ($-0.026\pm0.010$, $255\,000$ pairs) confirmed equivalence at that point in the independent
    implementation and showed a small difference from zero. Equivalence held when the time step was halved and halved again, and so did the negative sign of the difference ($-0.031\pm0.010$ and $-0.039\pm0.010$; Section~\ref{subsec:steprefinement}). The original code has not been rerun at that size.
    The two implementations differ in details that the printed equations
    leave open (Section~\ref{subsec:differences}). The chaoticity of a
    real stone remains a hypothesis.
    \item \emph{Access to the literature.} While the study was prepared,
    the AI tool that searched the literature read only three of the cited
    works directly and in full, all of them in their arXiv versions. The key
    experimental paper \cite{Rosellini2005} reached it as an abstract only,
    and the short note in \emph{Nature} \cite{Clanet2004} and the popular
    article by the same authors \cite{BocquetClanet2006}, on which the
    calibration rests, as automatic summaries of their text. Both authors have
    since read these works in full; this holds for every work of the
    reference list.
    The absence of a search result does not prove that nobody has studied
    wet stones.
    \item \emph{Friction of the fingers.} The practical conclusion transfers
    measurements made on glass, plastics and the leather of a ball to a
    stone. The direction is credible; the size of the effect is unknown.
\end{enumerate}

\subsection{What would defend the conclusion despite these objections}

The conclusion about the scale rests above all on three numbers that do not
depend on the details of the model, although it does not by itself replace a
measurement. For the baseline throw, the limiting film thickness in the idealised model corresponds to about $0.2\%$ of the stone's mass. Capillary forces are about $2000$ times smaller than
hydrodynamic ones. The difference in the state of the surface exists for only
two or three collisions out of a dozen or so. In model~A, increasing the normal force on the dry stone at first contact by
$10\%$ gave a mean wet-minus-dry difference of $-0.042$ skips. Decreasing it
by $10\%$ gave $+0.066$ skips (Table~\ref{tab:variants}). These comparisons
concern the mean. They do not establish how large a force change would be
needed to shift the mean by one skip, and they place no such threshold on
individual throws.

\subsection{Evidential status}

\begin{description}[leftmargin=1.5em, style=nextline]
    \item[Confirmed experimentally (literature)]
    The magic angle of about $20^\circ$, the scaling of the collision time,
    the absence of a bounce for a trajectory angle above $45^\circ$. A wet
    sphere gives a different splash from a dry one. The threshold for cavity
    formation for spheres depends on wettability. Wettability changes the
    detachment of a jet from a rounded edge. The friction of a finger depends
    on moisture like a bell-shaped curve.
    \item[Following from the equations of physics]
    The thinning of a film on a spinning surface and its limiting value. The
    mass and the moment of inertia of the film. The loss of spin when water is
    thrown off. The relation between the loss of horizontal velocity and the
    vertical impulse at a fixed tilt.
    \item[Results of simulations]
    The number of skips and the range, the differences between the wet and
    the dry stone, the derivatives with respect to parameters, the fast
    divergence of trajectories in model~B, frequent changes in individual
    outcomes accompanied by an estimated mean difference below $0.08$ skip
    in every full-size sample of the twelve comparisons of model~B
    (smaller, exploratory samples gave larger and less precise values), the equivalence within $\pm0.1$ skips at the examined points in
    the original runs and at eleven of the twelve in an independent
    implementation, the outcome of the confirmatory run for the twelfth
    ($-0.026\pm0.010$; equivalence confirmed; a small difference from zero detected) and of its repetition at two finer time steps ($-0.031\pm0.010$ and $-0.039\pm0.010$), the sample sizes.
    \item[Order-of-magnitude estimates]
    The surface energy, capillary forces, the adhesion to
    the edge, the tangential force needed to give the spin, soaking.
    \item[Hypotheses to be verified]
    The sign of the correction to the force at the first contact. The
    position of the centre of pressure and the real stability of the
    attitude. Whether the original code reproduces the effect of the spin
    loss at $\chi=0.05$ that the confirmatory run measured in the independent
    implementation. That a
    wet stone worsens the grip and the repeatability of the throw. The transfer of the relative scale of the effect to record throws.
    The chaoticity of a real stone. The equivalence of the two surface states
    outside the model and between the examined points. The regularity of the
    mean number of skips with respect to the film thickness in model~B.
    That the air between the stone and the water acts alike on a wet and on a
    dry stone.
\end{description}

\section{Conclusions}
\label{sec:conclusions}

In the original runs, at every examined point of both variants of the model
and for a film of up to $100\um$ at launch, the $90\%$ confidence interval
for the mean difference in the number of skips between the wet and the dry
stone lies within $\pm0.1$. An independent implementation confirmed this in
eleven comparisons of twelve. A confirmatory run planned in advance, of $255\,000$ pairs in the independent implementation, settled the twelfth: $-0.026\pm0.010$, inside the margin and distinguishable from zero. With the time step halved and halved again, on the same initial conditions, the difference was $-0.031\pm0.010$ and $-0.039\pm0.010$: inside the margin and negative at both steps (Section~\ref{subsec:steprefinement}). The sign of the difference
depends on the variant, on the position of the centre of pressure and on the
convention of comparison. In the precessing model, both wetting and small
changes in initial speed can alter the number of skips in individual throws,
even when the average effect is small.
This is a result of a model that underestimates the number of skips roughly by
a factor of two and has no measured centre of pressure. For a real stone the
equivalence is a hypothesis that is well motivated by the balance of mass and
forces, but it is not confirmed by any measurement.

We close with seven questions and our answers to them.

\begin{enumerate}[label=(\arabic*)]
    \item \emph{Wet or dry, at identical parameters of the throw?}
    The sign is unresolved. Model~A: the wet stone gains $0.010\pm0.001$ skips
    at the same speed and loses $0.009$ at the same momentum. Model~B in the
    convention with spin loss: at $\chi=0.01$ a small advantage of the wet
    stone, about $+0.03$ skip in three samples; at $\chi=0.05$ estimates of
    $-0.054$, $+0.006$ and $-0.075$ (each $\pm0.021$) in three earlier samples
    and $-0.026\pm0.010$ in the confirmatory run; with the same spin the
    differences are indistinguishable from zero. At $\chi=0.05$ the confirmatory
    run suggests that the spin lost with the water accounts for most of the
    difference (contrast with the wet stone of the same spin:
    $-0.027\pm0.010$); a small contribution from the film that remains on the
    stone is compatible with the data. For the other configurations the share
    of the change of spin remains unresolved. \emph{Basis:} simulation; no
    measurement. There are no grounds for naming the sign.
    \item \emph{How large is the difference?}
    In the twelve comparisons of model~B, every estimate from a sample of
    full size ($30\,000$ pairs or more) is below $0.08$ skip in absolute
    value. Smaller exploratory samples gave larger and less precise values
    (up to $-0.19\pm0.09$), and a film of $500\um$, which lies outside the
    range considered, gave $-0.55\pm0.10$. In
    the original runs it is within $\pm0.1$ at every point examined
    (equivalence test, film of up to $100\um$); a second implementation
    confirms eleven comparisons of twelve, and the confirmatory run places the twelfth within the margin as well ($-0.026\pm0.010$). In model~A the difference corresponds to $4$~cm of range in $23$~m. For example, with a $100\um$ film at launch, equal spin at impact and
    $\chi=0.05$, the mean absolute difference was $3.25$ skips, whereas the
    signed mean difference was only $+0.027\pm0.062$ skips in the same $6000$
    pairs. Outside the
    model the size is unknown. \emph{Basis:} simulation with a model that
    underestimates the number of skips; the relative scale is more reliable
    than the absolute one.
    \item \emph{Is it measurable?}
    In principle yes, with a launcher and fast cameras: about $2000$ shots per
    group for the range and $14\,000$ for the number of skips, fewer when the
    restitution and the bounce threshold are measured. \emph{Basis:} sample
    sizes from model~A and an assumed scatter of the launcher.
    \item \emph{Is it noticeable to a person?}
    An effect of the size predicted by the model: no. The scatter of a hand
    throw is about $2$ skips, and detection would require hundreds of
    thousands of throws. Only an influence on the grip may be noticeable.
    \emph{Basis:} simulation and an assumed scatter of the throw.
    \item \emph{Can the answer reverse?}
    Yes. The sign depends on the convention of comparison, on the film
    thickness and the stability of the spin (a thick film is harmful), on
    porosity (a soaked stone is heavier) and on the state of the skin (with
    very dry hands a little moisture helps). \emph{Basis:} simulation and the
    literature on skin friction.
    \item \emph{What should a competitor attempting a record do?}
    A plausible strategy, pending experimental verification, is to use a dry
    stone and fingertips that are slightly moist, but not wet. In the model,
    hydrodynamics takes nothing away for this; whether the grip, the spin and
    the repeatability gain is a hypothesis, and how many skips it would be
    worth is not known. \emph{Basis:} qualitative reasoning; no measurement of the friction
    of a finger on a wet stone.
    \item \emph{How certain are these conclusions?}
    The scale of the mean effect in the model: established at the examined
    points, below a tenth of a skip. The sign: not established in general;
    at one point ($\chi=0.05$, spin loss) the independent implementation gives a small difference, $-0.026\pm0.010$, which has not been tested at that size in the original code. It kept its sign at two finer time steps. The transfer to a real stone and the
    dominance of the grip over hydrodynamics: hypotheses. We give no numerical
    probabilities, because we have no calculation that would lead to them.
    \emph{Basis:} the evidential status in Section~\ref{sec:limitations}.
\end{enumerate}

Given a single throw at a lake, we would not dip the stone. We would wipe it
on a shirt, breathe on our hands so that the fingertips are neither as dry as
paper nor wet, and throw. In the six configurations tested for equivalence, the estimated mean
difference was below a tenth of a skip. For that one throw, we would put more
weight on a secure grip during the few tens of milliseconds in which the index
finger gives the stone its spin. This is our choice under a hypothesis about
the grip that no experiment has tested, not a result of the study.

\appendix
\setcounter{table}{0}
\renewcommand{\thetable}{A.\arabic{table}}
\renewcommand{\theHtable}{A.\arabic{table}}
\section{Friction impulse on a wall that carries a co-moving layer}
\label{app:rayleigh}

This appendix derives Eq.~\eqref{eq:rayleighmain} and states what it does and
does not say about the rule \eqref{eq:wetdry}.

\subsection{Two initial-boundary value problems}
A fluid of density $\rho_w$ and kinematic viscosity $\nu$ fills the half-space
$y>0$. From $t=0$ on, the wall $y=0$ moves in its own plane at the speed $V$.
The velocity $u(y,t)$ of the fluid, parallel to the wall, satisfies
\begin{equation}
    \label{eq:app:heat}
    \partial_t u=\nu\,\partial_{yy}u,\qquad u(0,t)=V,\qquad
    u(y,t)\to0\ \ (y\to\infty).
\end{equation}
In the \emph{dry} problem the fluid starts from rest, $u_{\rm d}(y,0)=0$. In
the \emph{wet} problem a layer of thickness $h$ already moves with the wall:
$u_{\rm w}(y,0)=V$ for $0<y<h$ and $u_{\rm w}(y,0)=0$ for $y>h$. The wall
exerts on the fluid the force $-\rho_w\nu\,\partial_yu(0,t)$ per unit area,
and the friction on the wall is the opposite force. Integrating
\eqref{eq:app:heat} over $y$ shows that the friction impulse per unit area up
to the time $T$ equals the momentum gained by the fluid,
\begin{equation}
    \label{eq:app:impulse}
    I(T)=-\rho_w\nu\int_0^T\partial_yu(0,t)\dint t
    =\rho_w\int_0^\infty\bigl[u(y,T)-u(y,0)\bigr]\dint y.
\end{equation}

\subsection{Solution}
The dry problem is Stokes' first problem,
$u_{\rm d}=V\operatorname{erfc}\bigl(y/(2\sqrt{\nu t})\bigr)$, with the wall
friction $\rho_w\nu V/\sqrt{\pi\nu t}$ and the impulse
$I_{\rm d}(T)=2\rho_wV\sqrt{\nu T/\pi}$. The difference
$w=u_{\rm w}-u_{\rm d}$ satisfies the same equation with $w(0,t)=0$ and
$w(y,0)=V$ on $(0,h)$, so it is given by the heat kernel of the half-line
with a Dirichlet condition,
\begin{equation}
    \label{eq:app:kernel}
    w(y,t)=V\int_0^hG(y,\xi,t)\dint\xi,\qquad
    G(y,\xi,t)=\frac{1}{\sqrt{4\pi\nu t}}
    \Bigl[e^{-(y-\xi)^2/(4\nu t)}-e^{-(y+\xi)^2/(4\nu t)}\Bigr].
\end{equation}
Since $\int_0^\infty G(y,\xi,t)\dint y=\operatorname{erf}\bigl(\xi/(2\sqrt{\nu t})\bigr)$,
Eq.~\eqref{eq:app:impulse} gives
\[
    I_{\rm w}(T)=I_{\rm d}(T)
    +\rho_wV\int_0^h\operatorname{erf}\Bigl(\frac{\xi}{2\sqrt{\nu T}}\Bigr)\dint\xi-\rho_whV,
\]
and therefore
\begin{equation}
    \label{eq:app:result}
    \Delta I(T):=I_{\rm d}(T)-I_{\rm w}(T)
    =\rho_wV\int_0^h\operatorname{erfc}\Bigl(\frac{\xi}{2\sqrt{\nu T}}\Bigr)\dint\xi
    =\rho_whV\,\Phi(a),\qquad a=\frac{h}{2\sqrt{\nu T}},
\end{equation}
with
\begin{equation}
    \label{eq:app:phi}
    \Phi(a)=\frac1a\int_0^a\operatorname{erfc}(s)\dint s
    =\operatorname{erfc}(a)+\frac{1-e^{-a^2}}{a\sqrt\pi}.
\end{equation}
The same result follows from the wall friction itself: differentiating
\eqref{eq:app:kernel} at $y=0$ gives the friction on the wet wall,
$\rho_w\nu V e^{-h^2/(4\nu t)}/\sqrt{\pi\nu t}$, which is the friction on the
dry wall multiplied by $e^{-h^2/(4\nu t)}$; integrating the difference of the
two over $(0,T)$ reproduces \eqref{eq:app:result}. The layer thus shields the
wall almost completely for times short compared with $h^2/(4\nu)$ ($78\us$
for $h=17.7\um$), and the friction approaches that of the dry wall afterwards.

\subsection{Properties}
The function $\Phi$ is the mean of the decreasing function $\operatorname{erfc}$
over $(0,a)$. Hence $0<\Phi(a)<1$ for $a>0$, and $\Phi$ decreases with $a$:
\begin{equation*}
    0<\Delta I(T)<\rho_whV\quad\text{for every finite }T>0 .
\end{equation*}
The sign means that the wall carrying the layer receives the smaller friction
impulse; both sides are momenta per unit area (Pa\,s). Expanding
\eqref{eq:app:phi},
\begin{equation*}
    \Phi(a)=1-\frac{a}{\sqrt\pi}+\frac{a^{3}}{6\sqrt\pi}+O(a^{5}),
    \qquad\text{that is}\qquad
    \frac{\Delta I(T)}{\rho_whV}
    =1-\frac{h}{2\sqrt{\pi\nu T}}+O\bigl((h/\sqrt{\nu T}\,)^{3}\bigr),
\end{equation*}
and $\Phi(a)\sim1/(a\sqrt\pi)$ as $a\to\infty$. The limits are therefore:
$\Delta I\to\rho_whV$ as $T\to\infty$ at fixed $h$; $\Delta I/(\rho_whV)\to1$
as $h\to0^{+}$ at fixed $T$; and $\Delta I\simeq I_{\rm d}(T)\to0$ as
$T\to0^{+}$, when the layer shields the wall entirely. The statement that the
layer reduces the friction impulse by its own momentum is thus exact only in
the limit of a long contact or of a thin layer. For $\nu=10^{-6}$~m$^2$/s,
Table~\ref{tab:app:phi} gives the values; they were computed from
\eqref{eq:app:phi} and checked by quadrature of \eqref{eq:app:result} and by
a finite-difference solution of \eqref{eq:app:heat}, which agreed with the
closed form to within $0.4\%$.

\begin{table}[H]
    \centering
    \caption{The ratios $\Phi=\Delta I/(\rho_whV)$ (friction impulse during
    the contact) and $\Psi$ (the same with the momentum that the retained
    layer still has to receive after the contact, Eq.~\eqref{eq:app:psi}) for
    $\nu=10^{-6}$~m$^2$/s.}
    \label{tab:app:phi}
    \small
    \begin{tabular}{rrrrr}
        $h$ & $T$ & $a$ & $\Phi$ & $\Psi$ \\
        \hline
        $17.7\um$ & $1$~ms & $0.280$ & $0.844$ & $0.856$ \\
        $17.7\um$ & $4$~ms & $0.140$ & $0.921$ & $0.923$ \\
        $17.7\um$ & $14$~ms & $0.075$ & $0.958$ & $0.958$ \\
        $17.7\um$ & $58$~ms & $0.037$ & $0.979$ & $0.979$ \\
        $8.7\um$ & $14$~ms & $0.037$ & $0.979$ & $0.979$ \\
        $1.0\um$ & $14$~ms & $0.004$ & $0.998$ & $0.998$
    \end{tabular}
\end{table}

\subsection{Relation to the rule of the model}
The rule \eqref{eq:wetdry} is a statement about momentum: the dry stone
leaves the water with a film that it did not have, and has to bring it to its
own speed. The friction impulse during the contact is only a part of that
account, because at the time $T$ the retained layer $0<y<h$ does not yet move
at the speed $V$ in either problem, and the wall supplies the missing
momentum afterwards. Counting the impulse during the contact and the momentum
still missing in the layer at the time $T$, the difference between the two
problems is
\begin{equation}
    \label{eq:app:psi}
    \rho_whV-\rho_w\int_h^\infty w(y,T)\dint y=\rho_whV\,\Psi(a),\qquad
    \Psi(a)=1-\frac{2F(a)-F(2a)}{2a},
\end{equation}
where $F(x)=\int_0^x\operatorname{erfc}(s)\dint s$. This is also smaller than $\rho_whV$, because the layer that moves from the
start drags more of the outer fluid along ($w>0$). One has
$\Phi\le\Psi<1$, and $\Psi$ has the same first-order correction as $\Phi$
(Table~\ref{tab:app:phi}). In both forms of the account the rule
\eqref{eq:wetdry} is the limit of a thin layer and overestimates the
advantage of the wet wall at finite times.

\subsection{What this means for the stone}
Three remarks limit the use of these numbers. First, $T$ is not the duration
of the collision for the whole face. A part of the lower face is in contact
with the water for a time between zero and the duration of the collision
($14$~ms in the first collision of the baseline throw, up to $58$~ms in the
last), and the water passes under the stone in about $2R/V=4$~ms; with $T$
between $1$ and $14$~ms and $h=17.7\um$ the factor lies between $0.84$ and
$0.96$, and for thinner films it is closer to one. Second, the Rayleigh
problem is an idealisation: the layer on a planing, spinning, partly immersed
disc at a Reynolds number of about $10^{6}$ is neither planar nor purely
diffusive, and some of the film may be washed away. For the real flow the
rule is therefore an upper \emph{estimate}; it is an upper \emph{bound} only
within the idealised problem. Third, the correction acts on one term of the
momentum budget and must not be applied to the number of skips or to the
results of the simulations: the simulations implement the rule
\eqref{eq:wetdry} as it is stated, and remain a correct representation of
the model so defined. A saving reduced by the factor $\Phi$ would scale the
first term of \eqref{eq:linear}, and with it the advantage of the wet stone
in model~A, from $0.0106$ to between $0.009$ and $0.010$ skip at saturation
(Section~\ref{sec:numerics}). Because the relative correction vanishes with
$h$, the first-order coefficient of \eqref{eq:firstorder} is unchanged. No
conclusion of the paper depends on the difference, since the effect was
already reported as an upper estimate of about a hundredth of a skip, and no
new simulation is needed to support the main claims.

\section*{Acknowledgments}

The authors would like to thank Dr.~Tomasz Ro\.zek, who made them realise that
the problem is in fact a difficult one.

\medskip
\noindent\textbf{Use of generative AI tools.}
The authors used two generative AI tools in preparing and reviewing this
manuscript. The first of them carried out a large part of the work, and we
describe the roles of both in full. The authors used Claude (Anthropic; model
Claude Fable~5.2), with its literature-search and code-execution tools, for
the following purposes:
\begin{enumerate}[label=(\roman*)]
    \item to search the literature, to retrieve bibliographic records and to
    check that every DOI cited here resolves to the intended work; the tool
    read three of the cited works directly and in full, in their arXiv
    versions \cite{Bocquet2003}, \cite{Duez2007}, \cite{Duez2010}, and one directly but in an
    incomplete preprint file \cite{Nagahiro2005}; the others reached it as
    abstracts, as bibliographic records, or as automatic summaries produced
    by a web-fetch tool. The authors' own reading of the sources is a separate
    matter and is described in Section~\ref{sec:literature};
    \item to carry out the order-of-magnitude estimates of
    Section~\ref{sec:mechanisms} and to formulate the mathematical model of
    Section~\ref{sec:model};
    \item to write the simulation code, to run all the numerical computations
    and statistical analyses reported in
    Sections~\ref{sec:wetting}--\ref{sec:experiment}, and to draw the figures;
    \item to draft the text, first as a report in Polish and then as the
    present manuscript in English;
    \item to revise the analysis and manuscript in response to review comments;
    \item to audit the statistics and the numerics after a further review:
    to recompute the corrections for multiple comparisons and the equivalence
    tests, to write an independent implementation of the model from the
    printed equations, to rerun with it the twelve comparisons of model~B, and
    to plan, freeze and execute the confirmatory run of
    Section~\ref{subsec:confirmatory} and the check of its time step of
    Section~\ref{subsec:steprefinement};
    \item to revise the passages on the air between the stone and the water.
    The origin of the scaling quoted in the first arXiv version was traced
    independently by a second model, Claude Opus~5.6, and the passages were
    then rewritten.
\end{enumerate}
The authors also used ChatGPT (OpenAI; model GPT-6.3~Astra) for three rounds of internal critical
review and a final check of the English manuscript. ChatGPT examined the
mathematical arguments, reviewed the simulation code and checked selected
statistics against the reported outputs. It did not independently rerun the
full Monte Carlo simulations. The authors evaluated the comments and decided
which revisions to adopt.

The authors posed the question, specified the scope and the standards of the
study and supervised the work. The authors take full responsibility for the
final content of the publication.

\section*{Declarations}

\noindent\textbf{Research ethics:} Not applicable.

\smallskip
\noindent\textbf{Informed consent:} Not applicable.

\smallskip
\noindent\textbf{Author contributions:} All authors have accepted
responsibility for the entire content of this manuscript and approved its
submission.

\smallskip
\noindent\textbf{Use of Large Language Models, AI and Machine Learning Tools:}
Claude (Anthropic; model Claude Fable~5.2), with its literature-search and
code-execution tools, was used to search the literature, to carry out the
order-of-magnitude estimates, to formulate the mathematical model, to write
the simulation code, to run the numerical computations and statistical
analyses, to draw the figures, to draft and revise the text, and to audit the
statistics and the numerics, including an independent implementation of the
model and the confirmatory run. A second model, Claude Opus~5.6, traced the
origin of one scaling in the literature. ChatGPT (OpenAI; model GPT-6.3~Astra)
was used for three rounds of internal critical review and a final check of
the English manuscript. The full description is given in the Acknowledgments.

\smallskip
\noindent\textbf{Conflict of interest:} The authors state no conflict of interest.

\smallskip
\noindent\textbf{Research funding:} None declared.

\smallskip
\noindent\textbf{Data availability:}
The code of the model, the notebooks that record its runs (the second
notebook holds five of the twenty-four cells that ran in its part of the
work), the result files, the independent implementation with its reproduction
script, and the stored numbers of skips of the confirmatory run and of the
time-step check are available from the authors upon request.

\medskip
\noindent{\footnotesize Both authors have read in full all the works listed
above. Three of them were read by the AI tool directly, in their arXiv
versions, as noted at the entries; what the tool saw of the others is
described in the Acknowledgments.}


\begin{thebibliography}{99}

\bibitem{Bocquet2003}
L.~Bocquet, ``The physics of stone skipping,'' \emph{Am. J. Phys.}, vol.~71, no.~2, pp.~150--155, 2003. \href{https://doi.org/10.1119/1.1519232}{https://doi.org/10.1119/1.1519232} (read by the AI tool in the arXiv version).

\bibitem{Clanet2004}
C.~Clanet, F.~Hersen, and L.~Bocquet, ``Secrets of successful stone-skipping,'' \emph{Nature}, vol.~427, no.~6969, p.~29, 2004. \href{https://doi.org/10.1038/427029a}{https://doi.org/10.1038/427029a}.

\bibitem{Worthington1908}
A. M. Worthington, \emph{A Study of Splashes}, London, U.K.: Longmans, Green and Co., 1908. Project Gutenberg eBook no.~39831. Accessed: Dec.~31, 2026. [Online]. Available: \url{https://www.gutenberg.org/ebooks/39831}.

\bibitem{Duez2007}
C.~Duez, C.~Ybert, C.~Clanet, and L.~Bocquet, ``Making a splash with water repellency,'' \emph{Nat. Phys.}, vol.~3, no.~3, pp.~180--183, 2007. \href{https://doi.org/10.1038/nphys545}{https://doi.org/10.1038/nphys545} (read by the AI tool in the arXiv version).

\bibitem{Tomlinson2010}
S.~E.~Tomlinson, R.~Lewis, X.~Liu, C.~Texier, and M.~J.~Carr\'e, ``Understanding the friction mechanisms between the human finger and flat contacting surfaces in moist conditions,'' \emph{Tribol. Lett.}, vol.~41, no.~1, pp.~283--294, 2011. \href{https://doi.org/10.1007/s11249-010-9709-y}{https://doi.org/10.1007/s11249-010-9709-y}.

\bibitem{Andre2011}
T.~Andr\'e, V.~L\'evesque, V.~Hayward, P.~Lef\`evre, and J.-L.~Thonnard, ``Effect of skin hydration on the dynamics of fingertip gripping contact,'' \emph{J. R. Soc. Interface}, vol.~8, no.~64, pp.~1574--1583, 2011. \href{https://doi.org/10.1098/rsif.2011.0086}{https://doi.org/10.1098/rsif.2011.0086}.

\bibitem{Yamaguchi2022}
T.~Yamaguchi, D.~Nasu, and K.~Masani, ``Effect of grip-enhancing agents on sliding friction between a fingertip and a baseball,'' \emph{Commun. Mater.}, vol.~3, no.~1, 2022, Art.~no.~92. \href{https://doi.org/10.1038/s43246-022-00317-4}{https://doi.org/10.1038/s43246-022-00317-4}.

\bibitem{Rosellini2005}
L.~Rosellini, F.~Hersen, C.~Clanet, and L.~Bocquet, ``Skipping stones,'' \emph{J. Fluid Mech.}, vol.~543, pp.~137--146, 2005. \href{https://doi.org/10.1017/S0022112005006373}{https://doi.org/10.1017/S0022112005006373}.

\bibitem{BocquetClanet2006}
L.~Bocquet and C.~Clanet, ``The mystery of the skipping stone,'' \emph{Phys. World}, vol.~19, no.~2, pp.~29--31, 2006. \href{https://doi.org/10.1088/2058-7058/19/2/36}{https://doi.org/10.1088/2058-7058/19/2/36}.

\bibitem{Guinness}
Guinness World Records. ``Most skips of a skimming stone'' ($88$ skips, Kurt Steiner, 6~September 2013). Accessed: Jan.~2, 2027. [Online]. Available: \url{https://guinnessworldrecords.com/world-records/most-skips-of-a-skimming-stone}.

\bibitem{Nagahiro2005}
S.~Nagahiro and Y.~Hayakawa, ``Theoretical and numerical approach to ``magic angle'' of stone skipping,'' \emph{Phys. Rev. Lett.}, vol.~94, no.~17, 2005, Art.~no.~174501. \href{https://doi.org/10.1103/PhysRevLett.94.174501}{https://doi.org/10.1103/PhysRevLett.94.174501}.

\bibitem{Tang2021}
J.~Tang, K.~Zhao, H.~Chen, and D.~Cao, ``Trajectory and attitude study of a skipping stone,'' \emph{Phys. Fluids}, vol.~33, no.~4, 2021, Art.~no.~043316. \href{https://doi.org/10.1063/5.0040158}{https://doi.org/10.1063/5.0040158}.

\bibitem{Tsai2022}
H.-W.~Tsai, H.-C.~Tsai, W.-F.~Wu, and C.-L.~Lai, ``Experimental results and mathematical formulation of non-spinning stone-skipping process,'' \emph{Sci. Rep.}, vol.~12, no.~1, 2022, Art.~no.~16372. \href{https://doi.org/10.1038/s41598-022-19992-x}{https://doi.org/10.1038/s41598-022-19992-x}.

\bibitem{Palmer2023}
R.~A.~Palmer and F.~T.~Smith, ``The role of body shape and mass in skimming on water,'' \emph{Proc. R. Soc. A}, vol.~479, no.~2269, 2023, Art.~no.~20220311. \href{https://doi.org/10.1098/rspa.2022.0311}{https://doi.org/10.1098/rspa.2022.0311}.

\bibitem{HicksSmith2010}
P.~D.~Hicks and F.~T.~Smith, ``Skimming impacts and rebounds on shallow liquid layers,'' \emph{Proc. R. Soc. A}, vol.~467, no.~2127, pp.~653--674, 2011. \href{https://doi.org/10.1098/rspa.2010.0303}{https://doi.org/10.1098/rspa.2010.0303}.

\bibitem{TruscottPT2014}
T.~T.~Truscott, J.~Belden, and R.~Hurd, ``Water-skipping stones and spheres,'' \emph{Phys. Today}, vol.~67, no.~12, pp.~70--71, 2014. \href{https://doi.org/10.1063/PT.3.2631}{https://doi.org/10.1063/PT.3.2631}.

\bibitem{WorthingtonCole1900}
A.~M.~Worthington and R.~S.~Cole, ``Impact with a liquid surface studied by the aid of instantaneous photography. Paper~II,'' \emph{Philos. Trans. R. Soc. Lond. A}, vol.~194, pp.~175--199, 1900. \href{https://doi.org/10.1098/rsta.1900.0016}{https://doi.org/10.1098/rsta.1900.0016}.

\bibitem{TruscottARFM2014}
T.~T.~Truscott, B.~P.~Epps, and J.~Belden, ``Water entry of projectiles,'' \emph{Annu. Rev. Fluid Mech.}, vol.~46, no.~1, pp.~355--378, 2014. \href{https://doi.org/10.1146/annurev-fluid-011212-140753}{https://doi.org/10.1146/annurev-fluid-011212-140753}.

\bibitem{Korobkin1988}
A.~A.~Korobkin and V.~V.~Pukhnachov, ``Initial stage of water impact,'' \emph{Annu. Rev. Fluid Mech.}, vol.~20, no.~1, pp.~159--185, 1988. \href{https://doi.org/10.1146/annurev.fl.20.010188.001111}{https://doi.org/10.1146/annurev.fl.20.010188.001111}.

\bibitem{Duez2010}
C.~Duez, C.~Ybert, C.~Clanet, and L.~Bocquet, ``Wetting controls separation of inertial flows from solid surfaces,'' \emph{Phys. Rev. Lett.}, vol.~104, no.~8, 2010, Art.~no.~084503. \href{https://doi.org/10.1103/PhysRevLett.104.084503}{https://doi.org/10.1103/PhysRevLett.104.084503} (read by the AI tool in the arXiv version).

\bibitem{HicksPurvis2010}
P.~D.~Hicks and R.~Purvis, ``Air cushioning and bubble entrapment in three-dimensional droplet impacts,'' \emph{J. Fluid Mech.}, vol.~649, pp.~135--163, 2010. \href{https://doi.org/10.1017/S0022112009994009}{https://doi.org/10.1017/S0022112009994009}.

\bibitem{Mandre2009}
S.~Mandre, M.~Mani, and M.~P.~Brenner, ``Precursors to splashing of liquid droplets on a solid surface,'' \emph{Phys. Rev. Lett.}, vol.~102, no.~13, 2009, Art.~no.~134502. \href{https://doi.org/10.1103/PhysRevLett.102.134502}{https://doi.org/10.1103/PhysRevLett.102.134502}.

\bibitem{Hicks2012}
P.~D.~Hicks, E.~V.~Ermanyuk, N.~V.~Gavrilov, and R.~Purvis, ``Air trapping at impact of a rigid sphere onto a liquid,'' \emph{J. Fluid Mech.}, vol.~695, pp.~310--320, 2012. \href{https://doi.org/10.1017/jfm.2012.20}{https://doi.org/10.1017/jfm.2012.20}.

\bibitem{Jain2021}
U.~Jain, P.~Vega-Mart\'inez, and D.~van der Meer, ``Air entrapment and its effect on pressure impulses in the slamming of a flat disc on water,'' \emph{J. Fluid Mech.}, vol.~928, 2021, Art.~no.~A31. \href{https://doi.org/10.1017/jfm.2021.846}{https://doi.org/10.1017/jfm.2021.846}.

\bibitem{Jain2022}
U.~Jain, V.~Novakovi\'c, H.~Bogaert, and D.~van der Meer, ``On wedge-slamming pressures,'' \emph{J. Fluid Mech.}, vol.~934, 2022, Art.~no.~A27. \href{https://doi.org/10.1017/jfm.2021.1129}{https://doi.org/10.1017/jfm.2021.1129}.

\bibitem{Emslie1958}
A.~G.~Emslie, F.~T.~Bonner, and L.~G.~Peck, ``Flow of a viscous liquid on a rotating disk,'' \emph{J. Appl. Phys.}, vol.~29, no.~5, pp.~858--862, 1958. \href{https://doi.org/10.1063/1.1723300}{https://doi.org/10.1063/1.1723300}.

\bibitem{Adams2007}
M.~J.~Adams, B.~J.~Briscoe, and S.~A.~Johnson, ``Friction and lubrication of human skin,'' \emph{Tribol. Lett.}, vol.~26, no.~3, pp.~239--253, 2007. \href{https://doi.org/10.1007/s11249-007-9206-0}{https://doi.org/10.1007/s11249-007-9206-0}.

\bibitem{Derler2011}
S.~Derler and L.-C.~Gerhardt, ``Tribology of skin: review and analysis of experimental results for the friction coefficient of human skin,'' \emph{Tribol. Lett.}, vol.~45, no.~1, pp.~1--27, 2012. \href{https://doi.org/10.1007/s11249-011-9854-y}{https://doi.org/10.1007/s11249-011-9854-y}.

\bibitem{Grebogi1983}
C.~Grebogi, S.~W.~McDonald, E.~Ott, and J.~A.~Yorke, ``Final state sensitivity: an obstruction to predictability,'' \emph{Phys. Lett. A}, vol.~99, no.~9, pp.~415--418, 1983. \href{https://doi.org/10.1016/0375-9601\%2883\%2990945-3}{https://doi.org/10.1016/0375-9601(83)90945-3}.

\bibitem{UPI2015}
UPI. ``Professional stone skipper makes it all the way across lake.'' Sep.~24, 2015. Accessed: Dec.~31, 2026. [Online]. Available: \url{https://www.upi.com/Odd_News/2015/09/24/Professional-stone-skipper-makes-it-all-the-way-across-lake/1291443108552/}.

\end{thebibliography}
\end{document}